\documentclass[11pt]{amsart}
\usepackage{ amsmath, amsthm, amsfonts, hyperref, graphicx, ifpdf}
\usepackage{mathrsfs,epsfig}
\usepackage[dvipsnames,usenames]{color}
\usepackage{mathrsfs}
\usepackage{amssymb}
\usepackage{faktor}
\usepackage{bm}
\usepackage{enumerate}
\usepackage[utf8]{inputenc}
\usepackage{mathtools}
\usepackage{esint}
\usepackage{tikz-cd} 
\usepackage{nicematrix}
\usepackage{comment}
\usepackage{mathtools}
\usepackage{graphicx}
\usepackage{pdfpages}
\usepackage{enumitem}
\DeclarePairedDelimiterX{\norm}[1]{\lVert}{\rVert}{#1}
\hypersetup{
   unicode=false,          
   pdftoolbar=true,        
   pdfmenubar=true,        
   pdffitwindow=false,     
   pdfstartview={},    
   pdftitle={},    
   pdfauthor={},     
   pdfsubject={},   
   pdfcreator={},   
   pdfproducer={}, 
   pdfkeywords={}, 
   pdfnewwindow=true,      
   colorlinks=true,       
   linkcolor=blue,          
   citecolor=blue,        
   filecolor=blue,      
   urlcolor=blue          
}

\newtheorem{theorem}{Theorem}[section]
\newtheorem{cor}[theorem]{Corollary}
\newtheorem{lem}[theorem]{Lemma}
\newtheorem{pro}[theorem]{Proposition}
\newtheorem{remark}[theorem]{Remark}

\theoremstyle{definition}

\newtheorem{proposition}[theorem]{Proposition}
\newtheorem{corollary}[theorem]{Corollary}

\newcommand{\T}[1]{\tilde{#1}}
\newtheorem{definition}[theorem]{Definition}

\newcommand{\av}[1]{\text{Aver}(#1)}
\def\<{\langle}
\def\>{\rangle}
\def\({\left(}
\def\){\right)}

\newtheorem{lemma}[theorem]{Lemma}

\newcommand{\be}{\begin{equation}}
\newcommand{\ene}{\end{equation}}
\newcommand{\br}{\begin{remark}}
\newcommand{\er}{\end{remark}}
\newcommand{\bl}{\begin{lem}}
\newcommand{\el}{\end{lem}}
\newcommand{\bcor}{\begin{cor}}
\newcommand{\ecor}{\end{cor}}
\newcommand{\bpro}{\begin{pro}}
\newcommand{\epro}{\end{pro}}
\newcommand{\ben}{\begin{enumerate}}
\newcommand{\een}{\end{enumerate}}
\newcommand{\bp}{\begin{proof}}
\newcommand{\ep}{\end{proof}}
\newcommand{\bpo}{\begin{pro}}
\newcommand{\epo}{\end{pro}}
\newcommand{\beq}{\begin{equation*}}
\newcommand{\eeq}{\end{equation*}}
\newcommand{\bear}{\begin{eqnarray}}
\newcommand{\eear}{\end{eqnarray}}
\newcommand{\beqar}{\begin{eqnarray*}}
\newcommand{\eeqar}{\end{eqnarray*}}
\newcommand{\bt}{\begin{theorem}}
\newcommand{\et}{\end{theorem}}

\newcommand{\R}{\mathbb{R}}

\numberwithin{equation}{section}

\allowdisplaybreaks

\numberwithin{equation}{section}

\allowdisplaybreaks

\def\XXint#1#2#3{{\setbox0=\hbox{$#1{#2#3}{\int}$}
    \vcenter{\hbox{$#2#3$}}\kern-.5\wd0}}

\makeatletter
\def\@citestyle{\m@th\upshape\mdseries}
\def\citeform#1{{\bfseries#1}}
\def\@cite#1#2{{%
  \@citestyle[\citeform{#1}\if@tempswa, #2\fi]}}
\@ifundefined{cite }{%
  \expandafter\let\csname cite \endcsname\cite
  \edef\cite{\@nx\protect\@xp\@nx\csname cite \endcsname}%
}{}
\makeatother

\begin{document}

\title[Quasi-biharmonic maps on $\mathbb S^4$ - Part I]{Existence of extrinsic quasi-biharmonic maps and conformally extremal metrics - Part I: compactness of almost quasi-biharmonic maps}

\author{Longzhi Lin}
\address[L. Lin]{Mathematics Department\\University of California, Santa Cruz\\1156 High Street\\
Santa Cruz, CA 95064\\USA}
\email{lzlin@ucsc.edu}

\author{Alejandra Ramirez-Luna}
\address[A. Ramirez-Luna]{Department of Mathematics \\ Stony Brook University\\ Stony Brook, NY 11794, USA}
\email{alejandra.luna@stonybrook.edu}

\author{Fulya Tastan}
\address[F. Tastan]{Mathematics Department\\University of California, Santa Cruz\\1156 High Street\\
Santa Cruz, CA 95064\\USA}
\email{ftastan@ucsc.edu}

\date{\today}

\begin{abstract}
In this series of papers, we develop a min-max construction
of nontrivial smooth extrinsic quasi-biharmonic maps from
$\mathbb S^4$ into $\mathbb S^n$ for every $n\geq2$,
or equivalently, nontrivial smooth finite-energy extrinsic
biharmonic maps from $\mathbb R^4$ into $\mathbb S^n$.
Our approach adapts the min-max framework of Colding
and Minicozzi using local biharmonic replacements and
the Schwarz alternating method. It applies in particular
when $n\geq5$, where $\pi_4(\mathbb S^n)=0$ and hence
minimization within a nontrivial homotopy class of maps
from $\mathbb S^4$ is unavailable. Subsequent papers
will develop the min-max construction and its applications
to conformally extremal metrics for eigenvalues of the
Paneitz operator in the conformal class of the round
metric on $\mathbb S^4$.

In the present paper, Part I, we establish a key compactness result (Theorem \ref{compactness_theorem}) for almost quasi-biharmonic maps, where the notion of “almostness” is defined not through the usual perturbed PDEs, but via local biharmonic replacements, in analogy with the almost harmonic maps introduced by Colding and Minicozzi through local harmonic replacements.
\end{abstract}
\maketitle
\tableofcontents

\section {Introduction}
A central theme in the geometric calculus of variations is the construction of nontrivial critical points for energy functionals defined on maps between Riemannian manifolds $(\mathcal{M}, g)$ and $(\mathcal{N},h)$ (throughout, $\mathcal N$ is assumed to be a smooth compact Riemannian manifold without boundary, isometrically embedded in $\mathbb R^{n+1}$). The most classical and prominent example is the case of {\textit{harmonic maps}}, which are critical points $u: \mathcal{M}\to \mathcal{N}$ of the \textit{Dirichlet energy} functional
$$
\mathcal{D}(u):=\int_\mathcal{M} |du|^2\omega_g\,,
$$
where $\omega_g$ is the volume measure induced by the metric $g$ on $\mathcal{M}$ and $|du|^2$ denotes the squared Hilbert-Schmidt norm of the differential $du$. The conformal invariance of $\mathcal{D}(u)$ on two-dimensional Riemannian domains, together with its deep connection to the theory of minimal surfaces, has established the study of harmonic maps from surfaces as a cornerstone of geometric analysis. Since the pioneering work of Eells and Sampson \cite{ES64}, which proved the existence of harmonic maps in each homotopy class when both $\mathcal{M}$ and $\mathcal{N}$ are closed and $\mathcal{N}$ has nonpositive sectional curvature, harmonic map theory has remained foundational. When the target manifold is the sphere $\mathcal{N} = \mathbb{S}^{n}$, the existence and stability questions require different arguments; for related results on equivariant stability, see e.g. Branding-Siffert
\cite{Branding-Siffert-23}. For further details on the theory of harmonic maps, we refer the reader to the monograph of H{\'e}lein (\cite{He02}) and the references therein.

As a natural higher-order generalization of harmonic maps, the \textit{extrinsic} bi-energy functional of a map $u = (u^1, \dots, u^{n+1}) \in W^{2,2}(\mathcal{M}, \mathcal{N})$ is defined by
\begin{equation}\label{eqn:extrinsic-bi-energy}
\mathcal{E}(u)\,:=\,\int_{\mathcal{M}}|\Delta u|^2 \omega_g\,,
\end{equation}
where $\Delta$ denotes the Laplace-Beltrami operator on $\mathcal{M}$. A weakly \textit{extrinsic biharmonic map} $u: \mathcal{M} \to \mathcal{N}\hookrightarrow \mathbb{R}^{n+1}$ is a critical point of $\mathcal{E}(u)$ within the Sobolev space $W^{2,2}(\mathcal{M}, \mathbb{R}^{n+1})$ that takes values in $\mathcal{N}$ almost everywhere. Let $\Phi : \mathcal{N}_\delta \to \mathcal{N}$ denote the nearest-point projection map defined on the tubular neighborhood $\mathcal{N}_\delta := \{y \in \mathbb{R}^{n+1} \mid \operatorname{dist}(y, \mathcal{N}) \leq \delta\}$. For $\delta > 0$ sufficiently small, $\Phi$ is well-defined and of class $C^3$. For any $y \in \mathcal{N}$, we define the orthogonal projections 
$$P(y) := \nabla \Phi(y) : \mathbb{R}^{n+1} \to T_y \mathcal{N}.$$ One can identify these linear transformations with their matrix representations in $\mathcal{M}_{n+1}(\mathbb{R})$. In terms of variations, this means that for all test functions $v \in W^{2,2}_{0}(\mathcal{M}, \mathbb{R}^{n+1}) \cap L^{\infty}(\mathcal{M}, \mathbb{R}^{n+1})$, a weakly extrinsic biharmonic map satisfies the weak Euler-Lagrange equation
\begin{equation} \label{eqn:extrinsic-biharmonic-map-eqn}
    \int_{\mathcal{M}}\Delta u \cdot \Delta(P(u)v) \,\omega_g = 0\,.
\end{equation}
Equivalently, the normal distribution condition
\begin{equation*}
\Delta^{2}u \perp T_{u}\mathcal{N}
\end{equation*}
holds in the distributional sense (see, for example, \cite{CWY99, Str03, Wa2, LR, LaR}).

Similarly, a weakly \textit{intrinsic biharmonic map} $u \in W^{2,2}(\mathcal{M}, \mathcal{N})$ is a critical point of the \textit{intrinsic} bi-energy functional
\begin{equation}
\label{energy} \mathcal{I}(u)\,:=\,\int_{\mathcal{M}}\,|\tau(u)|^2 \omega_g \,=\,\int_{\mathcal{M}}(|\Delta u|^2 - |A(u)(\nabla u, \nabla u)|^2)\, \omega_g\,,
\end{equation}
where $\tau(u) = (\Delta u)^T$ is the tangential component of $\Delta u$, commonly referred to as the \textit{tension field}, and $A(u)$ is the second fundamental form of the embedding of $\mathcal{N} \hookrightarrow \mathbb{R}^{n+1}$. Higher-order analogues, called \textit{poly-energy} functionals, can be defined in a similar fashion, and their critical points are referred to as \textit{polyharmonic maps} (see, e.g., \cite{GS}).

Higher-order geometric variational problems, such as those involving (both extrinsic and intrinsic) biharmonic and polyharmonic maps, have been the subject of extensive study over the past two decades; see, for instance, \cite{DK98, CWY99, Str03, Wang04, LR, Sche08, Stru08, GS, LW09, GN13, LY16, AY17, HJL23, LFG21, FMOR24} for the extrinsic case and \cite{Wang04, Ku08, Mos08, GS, LL21, Branding25} for the intrinsic case. It is worth emphasizing that the extrinsic and intrinsic formulations exhibit distinct analytic and geometric characteristics. The intrinsic variants are often regarded as more geometrically natural, as they are independent of the embedding of the target manifold $\mathcal{N} \hookrightarrow \mathbb{R}^{n+1}$; however, from a variational viewpoint, they are less natural due to the lack of \textit{coercivity} of the intrinsic energies, which makes their analysis considerably more challenging and thus less developed. Conversely, while extrinsic variants are analytically more tractable, they depend explicitly on the isometric embedding of $\mathcal{N}$ into Euclidean space. 

Neither the extrinsic bi-energy $\mathcal{E}(\cdot)$ nor the intrinsic bi-energy $\mathcal{I}(\cdot)$ is conformally invariant in four dimensions, although both are scaling invariant. Nonetheless, there exist conformally invariant (intrinsic or extrinsic) poly-bi-energy functionals defined on even-dimensional manifolds $\mathcal{M}^{2m}$, whose critical points are known as \textit{(intrinsic or extrinsic) conformal-harmonic maps}; see, for example, Bérard \cite{Berard08}, Zhu and the first author \cite{LinZhu2025}, Biquard-Madani \cite{Biquard}, Branding \cite{Branding2025} and Gastel-Nerf \cite{GN13}. These conformally invariant energies possess a particularly rich geometric structure.

In dimension four (i.e., $m=2$), on a closed manifold $\mathcal M$, the conformally invariant \textit{extrinsic bi-energy} functional
is given by
\begin{equation}\label{extrinsicbi-energy-1}
F(u, \mathcal{M}):=\int_\mathcal{M}|\Delta_g u|^2+\frac23 {\rm R}_g|\nabla_g u|^2-2{\rm Ric}_g(\nabla_g u,\nabla_g u)\,,
\end{equation}
where ${\rm R}_g$ and ${\rm Ric}_g$ denote the scalar curvature and Ricci curvature tensor of $(\mathcal{M},g)$, respectively. The critical points of $F(\cdot, \mathcal{M})$ are called \textit{extrinsic conformal-harmonic maps}, as mentioned above, which are closely related to the \textit{Paneitz operator}
\begin{equation}\label{Paneitz-operator}
P_g (\phi):= \Delta^2_g \phi - \text{div}_g \left[\left(\frac{2}{3}{\rm R}_g g -2 {\rm Ric}_g \right)\nabla_g \phi\right],\,\quad \forall \, \phi \in C^\infty(\mathcal{M})\,.
\end{equation}
This operator is conformally covariant: for a conformal metric $\tilde{g} = e^{2w}g$, one has $P_{\tilde{g}} = e^{-4w}P_g$ (see Paneitz \cite{Paneitz1983}). An extrinsic conformal-harmonic map $u: \mathcal{M} \to \mathcal{N}\hookrightarrow \R^{n+1}$ satisfies the fourth-order PDE
\begin{equation}\label{extrinsic-conformal-biharmonic}
    \left(P_g (u)\right)^{T} \,=0\,,
\end{equation}
see e.g. \cite[Appendix B]{LinZhu2025}.

In particular, when $\mathcal{M}=\mathbb{S}^4$, the corresponding extrinsic bi-energy functional reduces to
\begin{equation}
    \mathcal{F}(u) =F(u, \mathbb{S}^4) = \int_{\mathbb{S}^4}|\Delta u|^2+ 2|\nabla u|^2\,,
\end{equation}
and its critical points, namely, the extrinsic conformal-harmonic maps on $\mathbb{S}^4$, are precisely the extrinsic \textit{quasi-biharmonic} maps introduced by Wang \cite{Wa3}. In this case, the Paneitz operator takes the explicit form
$$
P_{g_0} = (-\Delta_{g_0})(-\Delta_{g_0}+2)
$$
where $g_0$ denotes the standard round metric on $\mathbb{S}^4$. Accordingly, a quasi-biharmonic map $u: (\mathbb{S}^4,g_0) \to \mathbb{S}^{n}$ satisfies the fourth-order equation
\begin{align}
    \label{quasi-biharmonic-map}
   \Delta^2 u -2\Delta u  =  \left(u\cdot \Delta^2 u + 2|\nabla u|^2\right) u : = e_{g_0}(u) \,u\,,
\end{align}
where 
\begin{align}\label{density-function}
    e_{g_0}(u):&= u\cdot \Delta^2 u + 2|\nabla u|^2\\
    &= -|\Delta u|^2 - \Delta(|\nabla u|^2) - 2\nabla\Delta u\cdot\nabla u + 2|\nabla u|^2\notag\\
    & = |\Delta u|^2 + 2|\nabla u|^2 - \operatorname{div}\left(\nabla(|\nabla u|^2)+2\,\Delta u\,\nabla u\right)\notag
\end{align} 
denotes the associated \textit{density function}, see e.g. Pérez-Ayala \cite{Perez-Ayal2022}.

\begin{remark}\label{positivity-density-remark-1}
Every smooth nonconstant extrinsic quasi-biharmonic
map $\Phi$ on $\mathbb S^4$ satisfies an energy gap:
\begin{equation}\label{eqn:energy-gap}
 \begin{split}
 \int_{\mathbb S^4}e_{g_0}(\Phi)\,dv_{g_0}
 &=\int_{\mathbb S^4}
   \left(|\Delta_{g_0}\Phi|^2
         +2|\nabla_{g_0}\Phi|^2\right)\,dv_{g_0}\\
 &=\mathcal F(\Phi)
 \geq\epsilon_{\mathbb S^4}>0;
 \end{split}
\end{equation}
see, for example, Wang \cite{Wa3} and
Hornung--Moser \cite[Lemma 2.6]{HM2012}.
\end{remark}
 
Historically, the literature has predominantly addressed the regularity theory of weak solutions to higher-order variational problems, including weakly biharmonic maps, as these formulations yield higher-order elliptic systems exhibiting critical nonlinearity. For results on the regularity of weakly intrinsic biharmonic maps on four-dimensional Euclidean domains, see, for example, Ku \cite{Ku08} for spherical targets and Moser (\cite{Mos06}), Wang (\cite{Wang04}) for general targets. The regularity theory for weakly extrinsic biharmonic maps has been developed by Chang-Wang-Yang \cite{CWY99}, Strzelecki \cite{Str03}, and Wang \cite{Wang04, Wa2} (see also Lamm-Rivi\`{e}re \cite{LR} and Struwe \cite{Stru08}). For weakly polyharmonic maps, we refer to Moser \cite{Mos2010}, Gastel-Scheven \cite{GS} and Lamm-Wang \cite{LW09}.
In contrast, the \textit{uniqueness} and \textit{existence} of the critical points themselves remain much less understood.

A recent advance toward the \textit{uniqueness} of \textit{intrinsic} biharmonic maps is due to Laurain and the first author \cite{LL21}, who proved a form of bi-energy convexity, and hence uniqueness, for maps in $W^{2,2}(\mathbf{B}^4, \mathbb{S}^{n})$ with small bi-energy and prescribed boundary data, where $\mathbf{B}^4 \subset \mathbb{R}^4$ denotes the unit 4-ball. In \cite{LinZhu2025}, the first author and Zhu generalized this bi-energy convexity to (intrinsic) conformal-harmonic maps on a 4-dimensional locally conformally flat manifold. For related results on energy convexity in the \textit{extrinsic} setting, see e.g. Hineman-Huang-Wang \cite{HHW14} and Laurain-Lin \cite[Theorem 2.2]{LL21}. 
\begin{theorem}[\cite{HHW14, LL21}]\label{thm_energy_convexity}
There exists a constant $\varepsilon_0>0$ such that if $u, v\in W^{2,2}(\mathbf{B}^4, \mathbb{S}^{n})$ with $u|_{\partial \mathbf{B}^4}=v|_{\partial \mathbf{B}^4},\partial_\nu u \,|_{\partial \mathbf{B}^4}=\partial_\nu v \, |_{\partial \mathbf{B}^4},$ 
$$\int_{\mathbf{B}^4} | \Delta u |^2 \, dx \leq \varepsilon_0,$$
and $u$ is a weakly extrinsic biharmonic map, then we have the energy convexity
\begin{equation}
\frac{1}{2}\int_{\mathbf{B}^4} |\Delta v- \Delta u|^2\,\leq\,\int_{\mathbf{B}^4} |\Delta v |^2 - |\Delta u|^2\,.
\end{equation}
In particular, $u$ is minimizing in this class of maps. If additionally $v$ is also a weakly extrinsic biharmonic map with $\int_{\mathbf{B}^4} | \Delta v |^2 \, dx \leq \varepsilon_0,$ then $u \equiv v$ in $\mathbf{B}^4$.
\end{theorem}
These results parallel the energy convexity for weakly harmonic maps established by Colding-Minicozzi \cite{CM08}, which plays a central role in min-max constructions utilizing discrete replacements of geometric objects such as minimal spheres and free-boundary minimal disks in manifolds; see, for instance, Colding-Minicozzi \cite{CM08}, Lamm-Lin \cite{LL13}, Lin-Sun-Zhou \cite{LSZ20}, and Laurain-Petrides \cite{LP19}. In the present series of works, Theorem \ref{thm_energy_convexity} provides the analytical foundation for our min-max construction of nontrivial extrinsic biharmonic maps from $\mathbb{R}^4$ into spheres.

Regarding the \textit{existence} theory, when $\mathcal{M}$ is a closed surface and $\pi_2(\mathcal{N}) = 0$, it is a classical result, due to Lemaire \cite{L79}, Sacks-Uhlenbeck \cite[Theorem 5.1]{SU0}, and Schoen-Yau \cite{SY79}, that for any free homotopy class $\alpha \in [\mathcal{M}, \mathcal{N}]$, there exists a smooth harmonic map $u_\alpha : \mathcal{M} \to \mathcal{N}$ minimizing the Dirichlet energy $\mathcal{D}(u)$ within the class $\alpha$. This existence result can also be obtained via the harmonic map heat flow, as shown by Struwe (\cite{Struwe1985, Struwe96}). In dimension four, when $\mathcal{M}$ is closed and $\pi_4(\mathcal{N}) = 0$, the corresponding existence result for smooth extrinsic biharmonic maps minimizing $\mathcal{E}(u)$ in each \textit{non-trivial} free homotopy class $\alpha \in [\mathcal{M}, \mathcal{N}]$ was established by Wang \cite[Theorem B]{Wang07} utilizing the biharmonic map heat flow. It is also worth noting the work of Gastel-Zorn \cite{GZ2012}, who constructed families of \textit{extrinsic} biharmonic maps between spheres possessing certain symmetries. The existence and nonexistence of proper
(i.e., non-harmonic) intrinsic biharmonic maps, including
biharmonic submanifolds, have been analyzed extensively;
see, for instance, Jiang \cite{Jiang86}, Mou \cite{Mou00}, Caddeo-Montaldo-Oniciuc \cite{CMO01, CMO02}, Oniciuc \cite{Oni02}, and Baird-Kamissoko \cite{BK03}. A detailed overview of recent developments in the theory of biharmonic maps can be found in the monograph of Ou and Chen \cite{OuChen2020}. For the higher-order case, namely smooth extrinsic $m$-polyharmonic maps in the critical dimension $2m$ under the topological condition $\pi_{2m}(\mathcal{N}) = 0$, we refer to the recent work of He, Jiang, and the first author \cite{HJL23}, where existence is established via the direct method in the calculus of variations. 

The associated heat flows have also been studied extensively as a tool for establishing the existence of biharmonic and polyharmonic maps within a given homotopy class; see, for example, \cite{Lamm04, Lamm05, Mos05, Gas06, Wang07, HHW14, HLLW16, LL21}, which focus primarily on the existence and regularity of weak solutions to these flows. In particular, for the extrinsic biharmonic map heat flow
in dimension four, blow-up analysis at an energy concentration
point yields nonconstant smooth finite-energy biharmonic
maps on $\mathbb R^4$. By a removable singularity theorem
(see Proposition \ref{removable-singularity}), these maps
compactify to smooth quasi-biharmonic maps on $\mathbb S^4$.

The existence of finite energy extrinsic biharmonic maps on $\mathbb{R}^4$ or quasi-biharmonic maps on $\mathbb{S}^4$ is therefore of particular importance, as such maps characterize the singularity profiles (or ``bubbles'') that arise in the biharmonic map heat flow. Examples of singularity formation and constructions using symmetry are discussed in Liu-Yin \cite{Liu-Yin2015} and Cooper \cite{Cooper2015}.

A basic explicit example is inverse stereographic projection
$\Pi^{-1}:\mathbb R^4\to\mathbb S^4$, whose extrinsic biharmonicity
and energy $64\pi^2$ are computed in
\cite[Appendix B]{Angelsberg2007} by Angelsberg; see also
\cite[Theorem 1.3]{FMOR24}.
Angelsberg also established the existence of smooth finite-energy
extrinsic biharmonic maps of degree $\pm1$ from $\mathbb{R}^4$ into $\mathbb S^4$
in \cite[Theorem 1.1]{Angelsberg2007}.
Composing these maps with a totally geodesic inclusion
$\mathbb S^4\hookrightarrow\mathbb S^n$ gives examples for every
$n\ge4$. In particular, inverse stereographic projection
corresponds to
$$
 \iota(x)=(x,0):\mathbb S^4\hookrightarrow\mathbb S^n ,\qquad \mathcal F(\iota)=64\pi^2.
$$

Gastel-Nerf \cite{GN13} studied minimizing sequences for
conformally invariant higher-order energies in prescribed free
homotopy classes, allowing for concentration and decomposition
into bubbles. Their work provides an approach to the existence based
on nontrivial homotopy classes of the maps. For maps from
$\mathbb S^4$ into $\mathbb S^n$, this approach applies when
$n=2,3,4$, since $\pi_4(\mathbb S^n)\ne0$. For $n\ge5$, however,
every map $\mathbb S^4\to\mathbb S^n$ is null-homotopic, and the
infimum of $\mathcal F$ in the corresponding homotopy class is zero,
attained by constant maps. Thus minimization in such a homotopy class cannot produce a nonconstant minimizer.

The present series of papers develops a min-max theory that uses the
nontrivial topology of families of maps. In particular,
for $n\ge5$, families parametrized by $\overline B^{\,n-4}$
detect the nontrivial group $\pi_n(\mathbb S^n)\cong\mathbb Z$,
even though every slice is null-homotopic.
The resulting nonconstant quasi-biharmonic maps cannot be global
minimizers in their homotopy classes.
This is analogous to the use of nontrivial families of
contractible loops in the variational construction of closed
geodesics on $\mathbb S^2$, see e.g. \cite{Birkhoff1917, CM-08-MCF, CM-book-2011}.

Although our min-max construction may recover previously
known maps, including the examples in \cite{Angelsberg2007}
and \cite{GN13}, it establishes a variational realization
of nontrivial \textit{widths} along suitably tightened min-max
sequences, without imposing symmetry or prescribing the
form of the quasi-biharmonic maps. The compactness Theorem \ref{compactness_theorem} in this paper and the tightening construction in Part~II address the concentration and possible loss of energy in these min-max sequences. Together, they provide a framework for extending this approach to more general compact target
manifolds, once the corresponding replacement, tightening,
and compactness estimates are established.

While the study of harmonic maps in two dimensions and conformal-harmonic maps in four dimensions shares certain analytical features, such as conformal invariance and energy quantization, the higher-order nature of the biharmonic energy introduces significant new structural challenges. For instance, the Dirichlet energy is conformally invariant
in dimension two. More precisely, if $(M^2,g)$ is a
Riemannian surface and $\phi:M^2\to M^2$ is a conformal
diffeomorphism, then
$$
 \int_{\Omega}|d(u\circ\phi)|_g^2\,dv_g
 =
 \int_{\phi(\Omega)}|du|_g^2\,dv_g
$$
for every domain $\Omega\subseteq M^2$ and every map $u$
for which the integrals are defined. This local property, however, generally fails for biharmonic energy functionals on 4-dimensional domains. For the fourth-order energy $F(u, \mathcal{M})$ in  \eqref{extrinsicbi-energy-1}, the conformal invariance involves boundary terms. These terms vanish on closed manifolds and cancel in
differences of energies for maps with matching value and
normal derivative on the boundary. They must be retained
when estimating the energy of an arbitrary map on a domain with boundary such as an annulus. This boundary dependence makes any direct adaptation of local 2D techniques, such as the Colding-Minicozzi min-max construction, highly nontrivial.

Following the min-max framework of Colding and Minicozzi
\cite{CM08}, our goal in Part~II of this series is to apply
Theorem~\ref{compactness_theorem} to establish the following
realization of \textit{width}:
\vskip 3mm
\textit{For every $n\ge2$, $k\ge1$, and nonzero class
$\beta\in\pi_{k+4}(\mathbb S^n)$, the associated width
$W_{\mathcal F}(\beta)>0$ is realized by finitely many
nonconstant smooth extrinsic quasi-biharmonic maps
$v^1,\ldots,v^N:\mathbb S^4\to\mathbb S^n$, in the sense that
$$
   W_{\mathcal F}(\beta)
    =\sum_{i=1}^N\mathcal F(v^i).
$$
In particular, for every $n\ge2$ there exists a nonconstant
smooth extrinsic quasi-biharmonic map from $\mathbb S^4$
into $\mathbb S^n$, whose stereographic projection is
a nonconstant smooth finite-energy extrinsic biharmonic
map from $\mathbb R^4$ into $\mathbb S^n$.}
\vskip 3mm

This construction also has applications to conformal
spectral geometry. By the work of P\'erez-Ayala
\cite{Perez-Ayal2022}, a smooth quasi-biharmonic map
$\Phi:\mathbb S^4\to\mathbb S^n$ whose associated
density $e_{g_0}(\Phi)=\langle\Phi,P_{g_0}\Phi\rangle$
is everywhere positive determines a conformally
extremal metric for a normalized Paneitz eigenvalue
functional in the round conformal class $[g_0]$. In Part~II, we develop this application under the
assumption of everywhere positive density and identify
the corresponding eigenvalue using the spectral index.

The present paper, Part~I, establishes the compactness
theory needed for this min-max construction. Almost
biharmonicity is formulated through local biharmonic
replacements, as in condition (A) of
Theorem~\ref{compactness_theorem}, rather than through
a perturbed biharmonic equation as in
\cite{BL2015,wang2012energy}. Following the harmonic
replacement framework of Colding and Minicozzi, this
formulation allows maps to be improved locally while
controlling the total energy decrease, and is suited
to the Schwarz alternating method used in the min-max
construction. To establish the energy identity, we
also impose condition (C) in
Theorem~\ref{compactness_theorem}, namely, the vanishing
of the integrated radial error. This condition controls
the accumulated Pohozaev error on expanding neck regions
and, together with the non-radial energy estimates,
ensures that no energy is lost there.

In the following, let $\epsilon_{LR}>0$ denote the small bi-energy constant established in the $\epsilon$-regularity Theorem \ref{ELR} (cf. \cite{Wang04}, \cite{LR}, and \cite{LaR}), which ensures the validity of interior estimates for weakly extrinsic biharmonic maps on $B_1 \subset \mathbb{R}^4$ with bi-energy $\mathcal{E}(\cdot)$ in \eqref{eqn:extrinsic-bi-energy} bounded above by $\epsilon_{LR}$. Applying these interior estimates on balls of arbitrarily
large radius shows that every smooth, nonconstant
finite-energy extrinsic biharmonic map from $\mathbb R^4$
into $\mathbb S^n$ has bi-energy greater than
$\epsilon_{LR}$. By stereographic compactification, the
same lower bound holds for $\mathcal F$ on nonconstant
smooth quasi-biharmonic maps from $\mathbb S^4$; see also Remark \ref{positivity-density-remark-1}. To state our main theorem properly, we first recall the definition of bubble convergence for a sequence of $W^{2,2}$ maps.

\begin{definition}[Bubble convergence]
\label{def:bubble_convergence}
We say that a sequence of maps $\{\gamma_j\} \subset W^{2,2}(\mathbb{S}^4, \mathbb{S}^{n})$ bubble converges to a finite collection of $W^{2,2}$ maps $v^0, v^1, \dots, v^m : \mathbb{S}^4 \to \mathbb{S}^{n}$ if the following hold:
\begin{itemize}
    \item[(B1)] The maps $\gamma_j$ converge weakly to $v^0$ in $W^{2,2}(\mathbb{S}^4)$ and there is a finite set $\mathcal{S}_0 = \{x_0^1, \dots, x_0^{k_0}\} \subset \mathbb{S}^4$ such that $\gamma_j$ converge strongly to $v^0$ in $W^{2,2}(K)$ for any compact $K \subset \mathbb{S}^4 \setminus \mathcal{S}_0$.
    \item[(B2)] For each $i \in \{1, \dots, m\}$ there is a point $x_0^{l_i} \in \mathcal{S}_0$ and a sequence of balls $B_{r_{i,j}}(y_{i,j}) \subset \mathbb{S}^4$ with $y_{i,j} \to x_0^{l_i}$ and $r_{i,j} \to 0$ as $j \to \infty$. Furthermore, there are conformal dilations
$D_{i,j}:\mathbb S^4\to\mathbb S^4$ taking the southern
hemisphere to $B_{r_{i,j}}(y_{i,j})$ such that the maps
$\gamma_j\circ D_{i,j}$ converge to $v^i$ as in (B1). Namely, $\gamma_j \circ D_{i,j} \rightharpoonup v^i$ weakly in $W^{2,2}(\mathbb{S}^4)$ and there is a finite set $\mathcal{S}_i \subset \mathbb{S}^4$ so that $\gamma_j \circ D_{i,j}$ converge strongly in $W^{2,2}(K)$ for any compact $K \subset \mathbb{S}^4 \setminus \mathcal{S}_i$.
    \item[(B3)] If $i_1 \neq i_2$, then 
    \begin{equation*}
        \frac{r_{i_1,j}}{r_{i_2,j}} + \frac{r_{i_2,j}}{r_{i_1,j}} + \frac{\operatorname{dist}_{g_0}
    (y_{i_1,j},y_{i_2,j})^2}{r_{i_1,j} r_{i_2,j}} \to \infty \quad \text{as } j \to \infty\,.
    \end{equation*}
    \item[(B4)] We get the energy equality 
    \begin{equation*}
        \lim_{j \to \infty} \mathcal{F}(\gamma_j) = \sum_{k=0}^m \mathcal{F}(v^k)\,.
    \end{equation*}
\end{itemize}
\end{definition}

\begin{theorem}[Compactness of almost-biharmonic maps]\label{compactness_theorem}
    There exists a constant $\epsilon_0 > 0$ satisfying $\epsilon_0 < \epsilon_{LR}$ such that the following holds. Let $\{\gamma_{j}\} \subset C^{0} \cap W^{2,2}(\mathbb{S}^{4}, \mathbb{S}^{n})$ be a sequence of maps with a uniform bi-energy bound
    \begin{align}
    \label{upbne}
        \mathcal{F}(\gamma_{j}) =  \int_{\mathbb{S}^4} \big( |\Delta_{\mathbb{S}^4} \gamma_j|^2 + 2|\nabla_{\mathbb{S}^4} \gamma_j|^2 \big) dv_{\mathbb{S}^4} \leq E_{0}
    \end{align} 
    for some $E_{0} > 0$. 
    
    Assume that the maps $u_{j} := \gamma_j \circ \Pi^{-1}: \mathbb{R}^4 \to \mathbb{S}^{n}$, obtained via inverse stereographic projection $\Pi^{-1}: \mathbb{R}^4 \to \mathbb{S}^4$, satisfy the following conditions: 
    \begin{itemize}
        \item[(A)] (Almost-biharmonicity property) For every finite collection $\mathcal{B} = \{B_{1}, \dots, B_{l}\}$ of pairwise disjoint balls in $\mathbb{R}^{4}$ such that $\mathcal{E}(u_{j}|_{\bigcup_{B_i \in \mathcal{B}} B_i}) \leq \epsilon_{0}$, there exists an $\mathcal{E}$-minimizing biharmonic map $v \in W^{2,2}(\bigcup_{B_i \in \mathcal{B}} \frac{1}{8}B_i, \mathbb{S}^{n})$ satisfying the boundary conditions $v = u_j$, $\partial_{\bm{n}} v = \partial_{\bm{n}} u_j$ on $\bigcup_{B_i \in \mathcal{B}} \partial\big(\frac{1}{8}B_i\big)$ and
    \begin{equation}
        \label{ACHIM}
           \mathcal{E}(u_{j}-v) = \int_{\bigcup_{B_i \in \mathcal{B}} \frac{1}{8}B_i} |\Delta u_{j} - \Delta v|^{2} dx \leq \frac{1}{j}\,.
        \end{equation}
    \item[(A')] (No bi-energy concentration at infinity)
    \begin{equation}\label{nonsinginf}
        \lim_{R \to \infty}\limsup_{j \to \infty} \int_{\mathbb{R}^4\setminus B_R(0)}|\Delta u_j|^2dx=0\,.
    \end{equation}
   \item[(C)] (Vanishing integrated radial error)
$$\mathfrak S(u_j)\to0 \,,$$ where $\mathfrak S$ is defined as in \eqref{eq:integrated-P-quantity}.
    \end{itemize}
Then, after passage to a subsequence, $\{\gamma_j\}$
bubble converges to finitely many smooth quasi-biharmonic
maps $v^0,\ldots,v^m:\mathbb S^4\to\mathbb S^n$,
where $v^i$ is nonconstant for $i\ge1$ and $v^0$
may be constant.
\end{theorem}

\begin{remark}
Condition (C) in Theorem \ref{compactness_theorem} can be replaced by a weaker, one-sided, annulus-dependent condition, see Remark \ref{rmk:weaker-version-of-condition-C}.
\end{remark}

To control the radial energy by the non-radial energy for almost biharmonic maps,
we use the Pohozaev identity, which also plays a central
role in the analysis of Liu-Yin \cite{LY16}. The main
difficulty here is that almost biharmonicity, defined
through local biharmonic replacements, does not provide
a Pohozaev conservation law on an entire expanding
annulus. Small replacement errors may therefore
accumulate over arbitrarily long cylinders, preventing
the usual local comparison estimates from yielding
vanishing radial energy. To address this difficulty,
we introduce condition (C) in Theorem \ref{compactness_theorem}, the vanishing of the integrated radial error. This condition controls the
accumulated Pohozaev error directly and allows us to
prove that no energy is lost in the neck regions. The resulting radial energy comparison (Lemma \ref{lem:radial-integrated-stress} and Theorem \ref{pbnfh-updated}) is a key ingredient in our
compactness Theorem \ref{compactness_theorem} for almost biharmonic maps.

The remainder of the paper is organized as follows. In Section \ref{ALMBICY}, we study the non-radial and radial energy estimates on annuli and identify the radial error that must vanish on an expanding cylinder. These estimates play a crucial role in establishing the energy identity in the limit. Section \ref{weakcompactness} provides the second essential component, establishing the weak compactness result necessary to extract the limit base map. Finally, Section \ref{mainresult} combines these energy estimates with a blow-up analysis around the concentration points to complete the proof of Theorem \ref{compactness_theorem}.

\vskip 3mm
\noindent \textbf{Acknowledgment and AI Statement.} The research of L. Lin was partially supported by a UCSC research grant. This paper is based in part on F. Tastan's PhD thesis research. AI tools were used solely for editorial purposes, including improving the presentation, wording, and readability of the manuscript. All mathematical ideas, arguments, proofs, and results were developed and verified by the authors, who take full responsibility for the mathematical content of the paper.

\section{Preliminaries and Notation}

\subsection{Metric formulas in conformal cylindrical coordinates}
\label{formetrsymb}
For our subsequent analysis, it is convenient to express the Euclidean metric and its associated differential operators on $\mathbb{R}^{4} \setminus \{0\}$ in conformal cylindrical coordinates. We define the global diffeomorphism $X: \mathbb{R} \times \mathbb{S}^{3} \to \mathbb{R}^{4} \setminus \{0\}$ by
\begin{equation*}
    x = X(t, \theta) := e^t \theta\,,
\end{equation*}
where $r = |x|$, $t := \ln r \in \mathbb{R}$, and $\theta := x/|x| \in \mathbb{S}^{3}$ is the angular coordinate. Under this pullback, the Euclidean metric transforms conformally as
\begin{equation*}
    g_{\mathbb{R}^4} = dr^2 + r^2 g_{\mathbb{S}^3} = e^{2t}(dt^2 + g_{\mathbb{S}^3})\,.
\end{equation*}
Its associated volume form is given by 
\begin{equation}
\label{vfR4asc}
    dv_{\mathbb{R}^{4}}=\sqrt{\det g_{\mathbb{R}^4}}\,dtd\theta=e^{4t}\sqrt{\det g_{\mathbb{S}^{3}}}\,dtd\theta=e^{4t}dt\,dv_{\mathbb{S}^{3}}\,,
\end{equation}
where $dv_{\mathbb{S}^{3}}$ denotes the standard volume form on $\mathbb{S}^{3}$. Consequently, for an integrable function $f:\mathbb{R}^{4}\to \mathbb{R}$ and an annular domain $A(a,b) \subset \mathbb{R}^4$, where $0<a<b<\infty$, defined by
\begin{equation}\label{eq:annulus_def}
    A(a,b) := \{ x \in \mathbb{R}^4 \mid a < |x| < b \}\,,
\end{equation}
the integral transforms as
\begin{equation}
\label{integralasc}
    \int_{A(a,b)}f(x)dx=\int_{\ln{a}}^{\ln{b}}\int_{\mathbb{S}^{3}}\T{f}(t,\theta)e^{4t}dv_{\mathbb{S}^{3}}dt\,,
\end{equation}
where $\T{f} := f\circ X$ represents the function evaluated in the cylindrical coordinates.

Before proceeding, we clarify the notational conventions for the tensor norms. For a map $u$ taking values in $\mathbb{R}^{n+1}$, unscripted norms such as $|\nabla u|^2$ and $|\nabla^2 u|^2$ denote the Hilbert-Schmidt norms measured with respect to the Euclidean metric $g_{\mathbb{R}^4}$ on the domain. Conversely, for terms expressed in cylindrical coordinates, norms bearing the subscript $\mathbb{S}^3$ (such as $|\nabla_{\mathbb{S}^3} \T{u}|^2$, $|\nabla^2_{\mathbb{S}^3} \T{u}|^2$, and $|\partial_{t}\nabla_{\mathbb{S}^{3}} \T{u}|^2$) are evaluated with respect to the standard round metric $g_{\mathbb{S}^3}$. In all instances, including partial derivatives in the $t$-direction such as $|\partial_t\T{u}|^{2}$, the standard Euclidean inner product is applied on the target space $\mathbb{R}^{n+1}$.

\begin{proposition}
\label{foralspcoor}
    Let $u \in C^2(\mathbb{R}^4, \mathbb{R}^{n+1})$ and denote $\T{u}(t,\theta) := u(e^t\theta)$. We have the following pointwise identities:
    \begin{align*}
        \Delta u &= e^{-2t}\left(\partial_{t}^{2}\T{u} + 2\partial_{t}\T{u} + \Delta_{\mathbb{S}^{3}}\T{u}\right)\,, \\[1ex]
        |\nabla u|^{2} &= e^{-2t}\left(|\partial_t\T{u}|^{2} + |\nabla_{\mathbb{S}^{3}} \T{u}|^{2}\right)\,, \\[1ex]
        |\nabla^{2}u|^{2} &= e^{-4t}\Big(|\partial^{2}_{t}\T{u} - \partial_{t}\T{u}|^{2} + 2 |\partial_{t}\nabla_{\mathbb{S}^{3}} \T{u} - \nabla_{\mathbb{S}^{3}}\T{u}|^{2} + |\nabla_{\mathbb{S}^{3}}^{2}\T{u} + \partial_{t}\T{u}g_{\mathbb{S}^{3}}|^{2}\Big)\,.
    \end{align*}    
    Consequently, using $dx = e^{4t} dt dv_{\mathbb{S}^3}$, integration over the annulus $A(a,b)$ yields:
    \begin{align*}
        \int_{A(a,b)}|\nabla u|^{2}dx &= \int_{\ln{a}}^{\ln{b}}\int_{\mathbb{S}^{3}}e^{2t}\left(|\partial_t\T{u}|^{2}+|\nabla_{\mathbb{S}^{3}} \T{u}|^{2}\right)dv_{\mathbb{S}^{3}}dt\,, \\[1ex]
        \int_{A(a,b)}|\Delta u|^{2}dx &= \int_{\ln{a}}^{\ln{b}} \int_{\mathbb{S}^{3}} \left| \partial^{2}_{t}\T{u} + 2\partial_{t}\T{u} + \Delta_{\mathbb{S}^{3}}\T{u} \right|^{2}dv_{\mathbb{S}^{3}}dt\,, \\[1ex]
        \int_{A(a,b)}|\nabla^{2} u|^{2}dx &= \int_{\ln{a}}^{\ln{b}}\int_{\mathbb{S}^{3}} \Big(|\partial^{2}_{t}\T{u}-\partial_{t}\T{u}|^{2} + 2 |\partial_{t}\nabla_{\mathbb{S}^{3}} \T{u}-\nabla_{\mathbb{S}^{3}}\T{u}|^{2} \\
        &\qquad \qquad \qquad \quad +|\nabla_{\mathbb{S}^{3}}^{2}\T{u}+\partial_{t}\T{u}g_{\mathbb{S}^{3}}|^{2}\Big)dv_{\mathbb{S}^{3}}dt\,, \\[1ex]
        \int_{A(a,b)}|\nabla u|^{4}dx &= \int_{\ln{a}}^{\ln{b}}\int_{\mathbb{S}^{3}} \left(|\partial_t \T{u}|^{2}+|\nabla_{\mathbb{S}^{3}} \T{u}|^{2} \right )^{2} dv_{\mathbb{S}^{3}}dt \,.
    \end{align*}
\end{proposition}
\begin{proof}
 These identities follow from standard tensorial computations for conformally equivalent metrics and direct application of the coordinate transformation $X$.
\end{proof}

\begin{remark}
\label{foralspcoorcor}
    As an immediate consequence of Proposition \ref{foralspcoor}, we obtain the following integral bounds:
    \begin{align*}
       \int_{A(a,b)}|\nabla^{2} u|^{2}dx &\leq  8
\int_{\ln{a}}^{\ln{b}}\int_{\mathbb{S}^{3}} \bigg( |\nabla_{\mathbb{S}^{3}}\T{u}|^{2}+|\partial_{t}\T{u}|^{2}+|\partial_{t}\nabla_{\mathbb{S}^{3}} \T{u}|^{2}+|\partial^{2}_{t}\T{u}|^{2} 
+|\nabla_{\mathbb{S}^{3}}^{2}\T{u}|^{2}
\bigg)dv_{\mathbb{S}^{3}}dt\,,\\
 \int_{A(a,b)}|\nabla u|^{2}dx &\leq b^{2}\int_{\ln{a}}^{\ln{b}}\int_{\mathbb{S}^{3}}\left(|\partial_t \T{u}|^{2}+|\nabla_{\mathbb{S}^{3}} \T{u}|^{2}\right)dv_{\mathbb{S}^{3}}dt\,.
    \end{align*}
\end{remark}
By local smooth approximation on annuli, these identities
also hold almost everywhere for $u\in W^{2,2}_{\mathrm{loc}}(\mathbb R^4,\mathbb R^{n+1})$, and the corresponding integral identities remain valid.
\begin{proposition}
\label{2.12'}
Suppose that $u \in W^{2,2}_{\mathrm{loc}}(\mathbb{R}^4, \mathbb{R}^{n+1})$ satisfies $\int_{\mathbb{R}^4} (|\nabla^2 u|^2 + |\nabla u|^4) dx \leq C_0<\infty$. Then for any annulus $A(a,b)$, we have
\begin{align*}
 \int_{\ln{a}}^{\ln{b}}\int_{\mathbb{S}^3} \left(|\nabla^2_{\mathbb{S}^{3}} \T{u}|^{2} +
|\partial_{t}\T{u}|^{2}+|\partial^{2}_{t}\T{u}|^{2}+|\nabla_{\mathbb{S}^{3}}\T{u}|^{2}+|\partial_{t}\nabla_{\mathbb{S}^{3}}\T{u}|^{2}\right)dv_{\mathbb{S}^3}dt \leq 11 C_0\,.
\end{align*}
\end{proposition}
\begin{proof}
This is standard but we include a proof here for completeness. Note that
\begin{align*}
    |\partial_t^2 \T{u}|^2 &\leq 2|\partial_t^2 \T{u} - \partial_t \T{u}|^2 + 2|\partial_t \T{u}|^2\,, \\
    |\partial_t \nabla_{\mathbb{S}^3} \T{u}|^2 &\leq 2|\partial_t \nabla_{\mathbb{S}^3} \T{u} - \nabla_{\mathbb{S}^3} \T{u}|^2 + 2|\nabla_{\mathbb{S}^3} \T{u}|^2\,, \\
    |\nabla_{\mathbb{S}^3}^2 \T{u}|^2 &\leq 2|\nabla_{\mathbb{S}^3}^2 \T{u} + \partial_t \T{u} g_{\mathbb{S}^3}|^2 + 6|\partial_t \T{u}|^2\,,
\end{align*}
where we have used $|g_{\mathbb{S}^3}|^2 = 3$ in the last inequality. Therefore
\begin{align}\label{eqn:cyn-to-eucl}
    |\nabla^2_{\mathbb{S}^{3}} \T{u}|^{2} &+ |\partial_{t}\T{u}|^{2} + |\partial^{2}_{t}\T{u}|^{2} + |\nabla_{\mathbb{S}^{3}}\T{u}|^{2} + |\partial_{t}\nabla_{\mathbb{S}^{3}}\T{u}|^{2} \notag\\
    &\leq 2\Big( |\partial_t^2 \T{u} - \partial_t \T{u}|^2 + 2|\partial_t \nabla_{\mathbb{S}^3} \T{u} - \nabla_{\mathbb{S}^3} \T{u}|^2 + |\nabla_{\mathbb{S}^3}^2 \T{u} + \partial_t \T{u} g_{\mathbb{S}^3}|^2 \Big) \\
    &\quad + 9\Big(|\partial_t \T{u}|^2 + |\nabla_{\mathbb{S}^3} \T{u}|^2\Big)\,.\notag
\end{align}
To simplify notations, let $D = [\ln a, \ln b] \times \mathbb{S}^3$. 
By Proposition \ref{foralspcoor}, the first grouped term on the right-hand side of \eqref{eqn:cyn-to-eucl} corresponds to the Euclidean Hessian, yielding:
\begin{align}
\label{eqn:hessian-bound}
    &2 \int_D \Big( |\partial_t^2 \T{u} - \partial_t \T{u}|^2 + 2|\partial_t \nabla_{\mathbb{S}^3} \T{u} - \nabla_{\mathbb{S}^3} \T{u}|^2 + |\nabla_{\mathbb{S}^3}^2 \T{u} + \partial_t \T{u} g_{\mathbb{S}^3}|^2 \Big) dt dv_{\mathbb{S}^3}\\
    =& 2 \int_{A(a,b)} |\nabla^2 u|^2 dx \leq 2C_0\,.\notag
\end{align}

Now, because $dx = e^{4t} dt dv_{\mathbb{S}^3}$ and $|\nabla u(x)|^2 = e^{-2t}(|\partial_t \T{u}|^2 + |\nabla_{\mathbb{S}^3} \T{u}|^2)$, we have:
\begin{align}\label{eqn:hardy-1}
    \int_D \left( |\partial_t \T{u}|^2 + |\nabla_{\mathbb{S}^3} \T{u}|^2 \right) dt dv_{\mathbb{S}^3} &= \int_{A(a,b)} e^{2t} |\nabla u(x)|^2 \frac{dx}{e^{4t}} \notag\\
    &= \int_{A(a,b)} \frac{|\nabla u(x)|^2}{|x|^2} dx\,.
\end{align}
Let $v := \nabla u$. By assumption, $v \in L^4(\mathbb{R}^4)$ and $\nabla v \in L^2(\mathbb{R}^4)$. Let $\eta_R \in C_c^\infty(\mathbb{R}^4)$ be a standard radial cutoff function satisfying $\eta_R = 1$ on $B_R(0)$, $\text{supp}(\eta_R) \subset B_{2R}(0)$, and $|\nabla \eta_R| \leq 2/R$. Defining $v_R := v \eta_R$, standard Hardy's inequality (see e.g., \cite[Equation (1.3.3)]{Mazja1985}) yields
\begin{align*}
    \int_{\mathbb{R}^4} \frac{|v_R|^2}{|x|^2} dx \leq \int_{\mathbb{R}^4} |\nabla v_R|^2 dx\,.
\end{align*}
Note that $\nabla v_R - \nabla v = (\eta_R - 1)\nabla v + v \nabla \eta_R$, and we have
\begin{align*}
    \int_{\mathbb{R}^4} |\nabla v_R - \nabla v|^2 dx \leq 2 \int_{\mathbb{R}^4} |1-\eta_R|^2 |\nabla v|^2 dx + 2 \int_{\mathbb{R}^4} |v \nabla \eta_R|^2 dx\,.
\end{align*}
For the first term, because $\eta_R \equiv 1$ on $B_R(0)$ and $0 \leq \eta_R \leq 1$ everywhere, the integrand is identically zero on $B_R(0)$ and is bounded by $|\nabla v|^2$ on its complement. Thus,
\begin{align*}
    2 \int_{\mathbb{R}^4} |1-\eta_R|^2 |\nabla v|^2 dx \leq 2 \int_{|x| > R} |\nabla v|^2 dx \quad \to 0 \quad {\text{as }} R\to\infty\,.
\end{align*}
For the second term, which is supported on the annulus $A_R := B_{2R} \setminus B_R$, we have
\begin{align*}
    2 \int_{\mathbb{R}^4} |v \nabla \eta_R|^2 dx \leq \frac{8}{R^2} \int_{A_R} |v|^2 dx &\leq \frac{8}{R^2} \left( \int_{A_R} |v|^4 dx \right)^{1/2} |A_R|^{1/2}\\
    &\leq C \left( \int_{A_R} |v|^4 dx \right)^{1/2} \quad \to 0 \quad {\text{as }} R\to\infty\,.
\end{align*}

Consequently, $\nabla v_R \to \nabla v$ strongly in $L^2(\mathbb{R}^4)$. By Fatou's Lemma, we have
\begin{align}
\label{eqn:hardy-bound}
    \int_{A(a,b)} \frac{|\nabla u|^2}{|x|^2} dx \leq \int_{\mathbb{R}^4} \frac{|v|^2}{|x|^2} dx \leq \liminf_{R \to \infty} \int_{\mathbb{R}^4} \frac{|v_R|^2}{|x|^2} dx \leq \int_{\mathbb{R}^4} |\nabla v|^2 dx \leq C_0\,.
\end{align}

Combining \eqref{eqn:hessian-bound}, \eqref{eqn:hardy-1}, and \eqref{eqn:hardy-bound} into \eqref{eqn:cyn-to-eucl} yields the bound $2C_0 + 9C_0 = 11C_0$, completing the proof.
\end{proof}
\begin{remark}\label{eqn:eng-bound-localized}
By a similar argument, if we assume the localized bound $\int_{A(a,b)} (|\nabla^2 u|^2 + |\nabla u|^4) dx \leq C_0<\infty$ for some $0 < a < b < \infty$, then we have
\begin{align*}
 &\int_{\ln{a}}^{\ln{b}}\int_{\mathbb{S}^3} \Big(|\nabla^2_{\mathbb{S}^{3}} \T{u}|^{2} +
|\partial_{t}\T{u}|^{2}+|\partial^{2}_{t}\T{u}|^{2}+|\nabla_{\mathbb{S}^{3}}\T{u}|^{2}+|\partial_{t}\nabla_{\mathbb{S}^{3}}\T{u}|^{2}\Big)dv_{\mathbb{S}^3}dt \\
&\leq 2C_0 + \frac{9\pi}{\sqrt{2}} \frac{\sqrt{b^4 - a^4}}{a^2} \sqrt{C_0}\,.
\end{align*}
This follows by replacing the global Hardy inequality estimate with the pointwise bound $\frac{1}{|x|^2} \leq \frac{1}{a^2}$ on the annulus $A(a,b)$ and applying the Cauchy-Schwarz inequality to \eqref{eqn:hardy-1}.
\end{remark}

\subsection{Extrinsic biharmonic maps on \texorpdfstring{$\mathbb{R}^4$}{R4}.}
In this subsection, we collect several standard results concerning extrinsic biharmonic maps on domains in $\mathbb{R}^4$.
\begin{proposition}
\label{dctc}
    Suppose that $\Omega \subset \mathbb{R}^4$ is a smooth bounded domain, and we have sequences $g_j, v_j$ satisfying
    \begin{align*}
        \norm{g_j-g}_{W^{2,2}(\Omega, \mathbb{R}^{n+1})} &\to 0\,,\\
        \norm{v_j -v}_{W^{2,2}(\Omega, \mathbb{R}^{n+1})} &\to 0\,,
    \end{align*} 
where $v_j, v\in W^{2,2}(\Omega, \mathcal{N})$ and $\mathcal{N}\hookrightarrow \mathbb{R}^{n+1}$ is compact. Let $M = [M_{li}] \in C^{2}(\mathcal{N}_{\delta}, \mathcal{M}_{(n+1)\times (n+1)}(\mathbb{R}))$, where $\mathcal{N}_\delta$ is a tubular neighborhood of $\mathcal{N}$. For any test function $\zeta\in C_{c}^{\infty}(\Omega,\mathbb{R}^{n+1})$, we have
    \begin{align*}
        \lim_{j\to\infty}\int_{\Omega}\Delta g_j\cdot \Delta (M(v_j)\zeta) =
       \int_{\Omega}\Delta g\cdot \Delta (M(v)\zeta)\,.
    \end{align*}
\end{proposition}
\begin{proof}
    The limit follows by expanding the Laplacians via the product and chain rules, and then passing to the limit using H\"older's inequality combined with the critical Sobolev embedding $W^{2,2}(\Omega) \hookrightarrow W^{1,4}(\Omega)$ in dimension four.
\end{proof}
\begin{remark}
    As an immediate consequence of Proposition \ref{dctc}, by applying the result to the orthogonal projection matrix $M = P$ onto the tangent space of $\mathcal{N}$ in the weak formulation \eqref{eqn:extrinsic-biharmonic-map-eqn}, we recover the standard result that the strong $W^{2,2}$ limit of a sequence of weakly extrinsic biharmonic maps is itself a weakly extrinsic biharmonic map.
\end{remark}

The following proposition establishes a correspondence
between extrinsic biharmonic maps on $\mathbb R^4$
satisfying the integrability conditions below and
quasi-biharmonic maps on $\mathbb S^4$. By virtue of this result (cf. \cite[Lemma 3.4]{Wa3}, \cite[Theorem 1.5]{LY16}, and \cite[Lemma 6]{Liu-Yin2015}), such maps satisfy the necessary regularity to be extended across the point at infinity, allowing them to be interpreted as smooth maps on the sphere. 

\begin{proposition}
 \label{removable-singularity}
Let $\mathcal{N}$ be a compact Riemannian manifold isometrically embedded in $\mathbb{R}^{n+1}$. Suppose $u:\mathbb{S}^4 \to \mathcal{N}$ and $\T{u}:\mathbb{R}^4 \to \mathcal{N}$ satisfy $\T{u} = u \circ \Pi^{-1}$ almost everywhere, where $\Pi$ denotes the stereographic projection. Then $u \in W^{2,2}(\mathbb{S}^4, \mathcal{N})$ is a weakly quasi-biharmonic map if and only if $\T{u} \in W^{2,2}_{\mathrm{loc}}(\mathbb{R}^4, \mathcal{N})$ is a weakly extrinsic biharmonic map satisfying $\nabla \T{u} \in L^4(\mathbb{R}^4)$ and $\nabla^2 \T{u} \in L^2(\mathbb{R}^4)$. In particular, we have the identity:
\begin{equation}
\label{upbne1}
 \mathcal{E}(\T u) = \int_{\mathbb{R}^4}|\Delta \T{u}|^2 dx = \int_{\mathbb{S}^4} \left( |\Delta_{\mathbb{S}^4} u|^2 + 2|\nabla_{\mathbb{S}^4} u|^2 \right) dv_{\mathbb{S}^4}\,.
\end{equation}
\end{proposition}
In fact, more generally, we have
\begin{lemma}\label{lem:ambient-conformal-energy}
For any $h\in W^{2,2}(\mathbb S^4,\mathbb R^{n+1})$ and
$f=h\circ\Pi^{-1}$, we have $\nabla f\in L^4(\mathbb R^4)$ and
\begin{equation}\label{eq:ambient-Paneitz-identity}
\mathcal F(h) = \int_{\mathbb{S}^4} \left( |\Delta_{\mathbb{S}^4} h|^2 + 2|\nabla_{\mathbb{S}^4} h|^2 \right) dv_{\mathbb{S}^4} =\int_{\mathbb R^4}|\Delta f|^2\,dx
              =\int_{\mathbb R^4}|\nabla^2 f|^2\,dx\,.
\end{equation}
Moreover, for sphere-valued $h\in W^{2,2}(\mathbb S^4,\mathbb S^n)$, $\mathcal F(h)\leq E_0$ implies $\int_{\mathbb R^4}(|\nabla^2f|^2+|\nabla f|^4)dx \leq2E_0$.
\end{lemma}

Our analysis relies crucially on the following $\epsilon$-regularity estimate for weakly extrinsic biharmonic maps. For earlier foundational regularity results under small-energy assumptions, see \cite[Theorem 2.3]{LaR}, \cite[Theorem A]{Wang04}, and \cite[Theorem 1.5]{LR}.

\begin{theorem}[{\cite[Theorem A.4]{LL21}}]
\label{ELR}
    Let $B_{R_0}$ be the ball of radius $R_0$ centered at the
origin in $\mathbb{R}^4$. There exists a sufficiently small constant $\epsilon_{LR} > 0$, along with constants $\alpha > 0$ and $C > 0$ independent of $u$, such that if $u \in W^{2,2}(B_{R_0}, \mathbb{S}^{n})$ is a weakly extrinsic biharmonic map satisfying
    \begin{equation*}
          \mathcal E(u;B_{R_0})
   :=\int_{B_{R_0}}|\Delta u|^2\,dx\leq\epsilon_{LR},
    \end{equation*}
    then $u$ is smooth in $B_{R_0}$ and
   \begin{align*}
   &\|\nabla^3u\|_{L^{4/3}(B(p,\rho))}
    +\|\nabla^2u\|_{L^2(B(p,\rho))}
    +\|\nabla u\|_{L^4(B(p,\rho))}\\
   &\qquad\leq
    C\left(\frac{\rho}{R_0}\right)^\alpha
    \mathcal E(u;B_{R_0})^{1/4}
\end{align*}
for all $p\in B_{R_0/2}$ and $0<\rho\leq R_0/4$. Moreover, for every $x\in B_{R_0}$ and
$l\in\{1,2,3\}$,
\begin{equation}\label{pwe}
   |\nabla^lu|(x)
   \leq\frac{C_l}{(R_0-|x|)^l}
        \mathcal E(u;B_{R_0})^{1/4}\,,
\end{equation}
for some constants $C_l > 0$.
\end{theorem}

\begin{proof}
These estimates follow directly from the $\epsilon$-regularity argument in \cite[Theorem A.4]{LL21}, with $f=0${\footnote{The following correction to a typo in the stated derivative estimates \cite[Equations (A.5), (A.6)]{LL21} needs to be made: the factor
$\|\Delta u\|_{L^2(B_1)}$ in \cite[Equations (A.5), (A.6)]{LL21} should be replaced by $\|\Delta u\|_{L^2(B_1)}^{1/2}$.
Indeed, the Morrey-type estimate in \cite[Equation (A.12)]{LL21} is
bounded by $C\|\Delta u\|_{L^2(B_1)}$, rather than by
$C\|\Delta u\|_{L^2(B_1)}^2$.}}.
The estimates on arbitrary balls then follow by applying
the unit-ball estimates to $u_{R_0}(x):=u(R_0x)$.
In dimension four,
$$
 \|\Delta u_{R_0}\|_{L^2(B_1)}
 =\|\Delta u\|_{L^2(B_{R_0})},
 \qquad
 \nabla^l u_{R_0}(x)=R_0^l(\nabla^l u)(R_0x),
$$
which gives the asserted scaling factors.
\end{proof}

\section{Biharmonic maps on long cylinders}

The proof of Theorem \ref{compactness_theorem} follows the general framework developed by Colding and Minicozzi in \cite{CM08} for the compactness of \textit{almost} harmonic maps. For foundational results regarding the compactness of harmonic maps with bounded energy, we also refer to Parker-Wolfson \cite{ParkerWolfson1993} and Parker \cite{Parker1996}.

The main results of this section are Propositions
\ref{pbc} and \ref{pbr}, which establish the non-radial
and radial energy comparison properties for biharmonic
maps, respectively. The non-radial comparison follows
from the three-circle estimates of Liu-Yin \cite{LY16},
while the radial comparison uses the Pohozaev identity
together with these non-radial estimates.

\subsection{Non-radial energy comparison property for biharmonic maps}
We first recall several key results from Liu-Yin \cite{LY16}. The authors introduced a class of perturbed biharmonic functions, termed $\eta$-approximate biharmonic functions (see Definition \ref{etaappbif}), and established a three-circle lemma for this class (Theorem \ref{abcc}). Furthermore, they demonstrated that an extrinsic biharmonic map naturally satisfy the equations of an $\eta$-approximate biharmonic function (Lemma \ref{eab}). Applying the three-circle lemma then yields the requisite non-radial decay (see \cite[Lemmas 4.2 and 4.3]{LY16}). In the rest of the paper, let $$A(r_{1},r_{2}) = B_{r_2}\setminus B_{r_1}\subset \mathbb{R}^4$$ be an annular domain.

\begin{definition}[Approximate biharmonic functions]
\label{etaappbif}
    Denote $A := A(r_{1},r_{2})$. A smooth vector-valued function $u: A \to \mathbb{R}^k$ is called an \textit{$\eta$-approximate biharmonic function} if it satisfies the equation
    \begin{equation*}
    \begin{split}
        \Delta^2 u(r,\theta) &= a_{1}\nabla \Delta u + a_2\nabla^2 u + a_{3}\nabla u + a_{4}u \\
        &\quad + \frac{1}{|\partial B_{r}|}\int_{\partial B_{r}} \left( b_{1}\nabla \Delta u + b_{2}\nabla^2 u + b_{3}\nabla u + b_{4}u \right) d\sigma\,,
    \end{split}
    \end{equation*}
    where $d\sigma$ denotes the surface measure on $\partial B_r$. Here, $a_{1},a_{3},b_{1},b_{3}\in C^{\infty}(A, \mathcal{M}_{k \times 4k}(\mathbb{R}))$, $a_{2},b_{2}\in C^{\infty}(A, \mathcal{M}_{k \times 16k}(\mathbb{R}))$, and $a_{4},b_{4}\in C^{\infty}(A,\mathcal M_{k\times k}(\mathbb R))$ are coefficients that satisfy the pointwise bounds
    \begin{equation*}
        |a_{j}(x)| + |b_{j}(x)| \leq \frac{\eta}{|x|^j} \quad \text{on } A\,,
    \end{equation*}
    for $j \in \{1, 2, 3, 4\}$. In this notation, $r=|x|$ and $\theta\in \mathbb{S}^3$ represent the standard spherical coordinates on $\mathbb{R}^4$. 
\end{definition}
\begin{remark}
To be precise, the coefficients $a_i$ act on the derivatives of $u = (u_1, \dots, u_k)$ via explicit tensor contractions. We can decompose these coefficients as
\begin{equation*}
\begin{split}
    a_{i} &= \left(z^i, w^i_{1}, \dots, w^i_{k}\right) \quad \text{for } i \in \{1,3\}\,,\\
    a_{2} &= \left(z^2, h_{1}, \dots, h_{k}\right)\,,
\end{split}
\end{equation*}
where $z^i \in C^{\infty}(A, \mathbb{R}^k)$, $w^i_{j} \in C^{\infty}(A, \mathbb{R}^4)$, and $h_{j} \in C^{\infty}(A, \mathcal{M}_{4\times 4}(\mathbb{R}))$ for each $j = 1, \dots, k$. The action of these coefficients on the derivatives of $u$ is defined pointwise by
\begin{align*}
    a_{1}\nabla \Delta u &:= \left(\sum_{j=1}^{k}\langle w^1_{j}, \nabla \Delta u_{j}\rangle_{\mathbb{R}^4}\right) z^{1}\,, \\
    a_{2}\nabla^{2}u &:= \left(\sum_{j=1}^{k}\langle h_{j}, \nabla^{2} u_{j}\rangle_{\mathcal{M}_{4\times 4}}\right) z^{2}\,, \\
     a_{3}\nabla u &:= \left(\sum_{j=1}^{k}\langle w^{3}_{j}, \nabla u_{j}\rangle_{\mathbb{R}^4}\right) z^{3}\,.
\end{align*} 
The coefficients $b_{1}, b_{2}, b_{3}$ are decomposed and act in the same manner. 

As noted by Liu and Yin \cite{LY16}, the $\eta$-approximate biharmonic equation is scaling invariance: if $u(x)$ is an $\eta$-approximate biharmonic function on the annulus $A(r_{1}, r_{2})$, then the rescaled function $v(x) := u(x/\lambda)$ is an $\eta$-approximate biharmonic function on $A(\lambda r_{1}, \lambda r_{2})$. Furthermore, the condition trivially restricts to any smaller sub-annulus contained within the original domain.
\end{remark}

Next, we recall a standard priori $L^p$ interior estimate for $\eta$-approximate biharmonic functions, established in \cite[Lemma 3.3]{LY16}.

\begin{lemma}[$L^{p}$ estimates, {\cite[Lemma 3.3]{LY16}}]
\label{erab} 
Let $1<p<\infty$ and $0<a<b<c<d$. Suppose that $u$ is a vector-valued $\eta$-approximate biharmonic function on the annulus $A(a,d)$ satisfying the coefficient bound
\begin{equation}
\label{aibi}
    \sum_{i=1}^{4}\left(\norm{a_{i}}_{L^{\infty}} + \norm{b_{i}}_{L^{\infty}}\right) \leq c_0\,.
\end{equation}
Then we have the interior estimate
\begin{equation*}
    \norm{u}_{W^{4,p}(A(b,c))} \leq C(d,p,\alpha,c-b, c_0) \norm{u}_{L^{p}(A(a,d))}\,,
\end{equation*}
where $\alpha := \min\{|d-c|,|b-a|\}$.
\end{lemma}

For a sufficiently large integer $m$, we partition the annulus $A(e^{-3m}, e^{3m})$ into a sequence of exponentially scaled subannuli defined by a fixed scale of $3$. Specifically, we define
\begin{equation*}
    A(e^{-3m}, e^{3m}) = \bigcup_{l=l_0}^{l_1} A_l\,, \quad \text{where} \quad A_l := B_{e^{-3(l-1)}} \setminus B_{e^{-3l}}\,.
\end{equation*}
To ensure this partition exactly covers the primary neck, we have
\begin{align*}
    e^{-3(l_0-1)} = e^{3m} &\implies l_0-1 = -m\,, \\
    e^{-3l_1} = e^{-3m} &\implies l_1 = m\,.
\end{align*}
Over each subannulus $A_l$, we define the localized, weighted $L^2$ functional for a function $f$ as:
\begin{equation}
    F_l(f) := \int_{A_l} \frac{1}{|x|^4} |f|^2 \, dx\,.
\end{equation}

We first recall the Three Circle Lemma for biharmonic functions at this specific scale, followed by its generalization for approximate biharmonic vector valued functions.

\begin{theorem}[Three Circle Lemma for biharmonic functions, {\cite[Theorem 3.1]{LY16}}]
If $f$ is a nonzero biharmonic function defined on $A_{i-1}\cup A_i\cup A_{i+1}$ satisfying the zero-mean condition $\int_{\mathbb{S}^3} f(r,\theta) \, dv_{\mathbb{S}^3} = 0$ for all $r\in[e^{-3i}, e^{-3(i-1)}]$, then the following estimate holds:
\begin{equation}
    2F_i(f) < e^{-3}\big(F_{i-1}(f) + F_{i+1}(f)\big)\,.
\end{equation}
\end{theorem}

\begin{theorem}[{\cite[Theorem 3.4]{LY16}}]
\label{abcc} 
There exists a constant $\eta_{0} > 0$ (that is independent of $m$) such that the following holds. Suppose $f$ is a vector-valued $\eta_{0}$-approximate biharmonic function defined on the annulus $A(e^{-3m},e^{3m})$ satisfying the zero-mean condition
\begin{equation*}
    \int_{\mathbb{S}^3} f(r,\theta) \, dv_{\mathbb{S}^3} = 0
\end{equation*}
for all $r\in [e^{-3l_{1}},e^{-3(l_{0}-1)}]$. Then for any integer $l$ such that $l_{0}<l<l_{1}$, we have:
\begin{enumerate}
    \item If $F_{l+1}(f) \leq e^{-3}F_{l}(f)$, then $F_{l}(f) \leq e^{-3}F_{l-1}(f)$.
    \item If $F_{l-1}(f) \leq e^{-3}F_{l}(f)$, then $F_{l}(f) \leq e^{-3}F_{l+1}(f)$.
    \item Either $F_{l}(f) \leq e^{-3}F_{l-1}(f)$ or $F_{l}(f) \leq e^{-3}F_{l+1}(f)$.
\end{enumerate}
\end{theorem}

Let us define the spherical average of $u$ as
\begin{equation}
\label{u*}
    u^*(x) := \frac{1}{|\partial B_{r}|}\int_{\partial B_{r}}u(y) \, dS(y)\,,
\end{equation}
where $r=|x|$. Pulling this integral back to the unit sphere, we can express it as $u^*(x) = \frac{1}{|\mathbb{S}^3|}\int_{\mathbb{S}^3}u(r\theta) \, dv_{\mathbb{S}^3}(\theta)$. Because the integration is taken over the entire sphere of radius $r$, the resulting function is purely radial, meaning $u^*(x) = u^*(r)$.

We now state two results from \cite{LY16} establishing that for a biharmonic map $u$, the radial deviation $w = u-u^*$ is an approximate biharmonic function, and thus the non-radial derivatives satisfy a pointwise decay estimate.

\begin{lemma}[{\cite[Lemma 4.1]{LY16}}]
\label{eab}
    There exists a sufficiently small constant $\epsilon_{1} > 0$ such that if $u: A(e^{-3m},e^{3m}) \subset \mathbb{R}^4 \to \mathbb{S}^{n}$ is a biharmonic map satisfying the energy bound
    \begin{equation*}
        \int_{A(e^{-3m},e^{3m})} |\Delta u|^{2} dx < \epsilon_{1}\,,
    \end{equation*}
    then the difference $w := u-u^*$ is a vector-valued $\eta_{0}$-approximate biharmonic function on $A(e^{-3(m-1)},e^{3(m-1)}) = \bigcup_{l=l_{0}+1}^{l_{1}-1}A_{l}$, where $\eta_{0}$ is given by Theorem \ref{abcc} and $u^*$ is the spherical average defined in \eqref{u*}.
\end{lemma}

To obtain this formulation from \cite[Lemma 4.1]{LY16}, apply Theorem \ref{ELR} on balls of radius comparable to $|x|$ contained in the original annulus. On the smaller annulus this gives
$$
 |x|^l|\nabla^l u(x)|\leq C\epsilon_1^{1/4},
 \qquad l=1,2,3.
$$
Choosing $\epsilon_1$ sufficiently small, the coefficient estimates in the proof of \cite[Lemma 4.1]{LY16} give the required $\eta_0$-approximate biharmonic equation.

For the following, consider the conformal cylindrical coordinates $t = \ln|x|$ and $\theta = x/|x|$ introduced in Subsection \ref{formetrsymb}. We denote the representation of a map $u$ in these coordinates by 
$$\T{u}(t,\theta) := u(e^t\theta).$$ 

\begin{proposition}[{\cite[Lemmas 4.2 and 4.3]{LY16}}]
\label{pb}
    For integers $m\geq3$, there exists a constant $\epsilon_2>0$, independent of $m$, satisfying $\epsilon_2<\min \{\epsilon_{1}, \epsilon_{LR}\}$ (where $\epsilon_{1}$ and $\epsilon_{LR}$ are the constants given by Lemma \ref{eab} and Theorem \ref{ELR}, respectively) such that if $u: A(e^{-3m},e^{3m})\subset \mathbb{R}^{4} \to \mathbb{S}^{n}$ is a weakly biharmonic map satisfying the small energy bound
    \begin{equation}
    \label{smallenergy}
        \int_{A(e^{-3m},e^{3m})}|\Delta u|^{2}dx \leq \epsilon_2\,,
    \end{equation}
    then for $w := u - u^*$, the cylindrical derivatives satisfy the pointwise decay estimate:
    \begin{equation*}
        |\partial^{p}_{t}\nabla^{q}_{\mathbb{S}^{3}}\T{u}(t,\theta)|^{2} \leq C(\eta_{0}) \big( F_{-m+2}(w) + F_{m-1}(w)\big) \big(e^{-(3m-t)}+e^{-(3m+t)}\big)
    \end{equation*}
    for all $(t,\theta)\in [-3m+6, 3m-6]\times \mathbb{S}^{3}$, and for any non-negative integers $p,q$ such that $p+q\leq 3$ and $q\geq 1$.
\end{proposition}

Now we state a non-radial energy comparison for biharmonic maps on the annual region (i,e., the primary neck region during the blow-up process). The analogue for the harmonic map case is \cite[Proposition B.1]{CM08}. 
\begin{proposition}(Non-radial energy comparison)
\label{pbc}
 For each $k\in\mathbb N$, let $d_k<a_k$. Given any $\delta >0$, there exists an integer $m_0:=m_0(\delta)\geq 3$ such that for any integer $m \geq m_0$, any $k\in \mathbb{Z}^+$, any non-negative integers $p,q$ with $q\geq 1$ and $1\leq p+q \leq 2$, and any map $u \in W^{2,2}_{\mathrm{loc}}(\mathbb{R}^4, \mathbb{S}^{n})$ that is weakly biharmonic on the extended Euclidean annulus $D_k$ corresponding to the cylinder $[d_k - 3m, a_k + 3m] \times \mathbb{S}^3$ and satisfies the uniform small energy bound on $D_k$:
\begin{equation}\label{smallenergy1}
        \int_{D_k} |\Delta u|^2 dx \le \epsilon_2\,,
    \end{equation}
    where $\epsilon_2$ is given by Proposition \ref{pb}, we have
   \begin{align*}
        \int_{-m-\kappa}^{m-\kappa}\int_{\mathbb{S}^3} | \partial^{p}_{t}\nabla^{q}_{\mathbb{S}^3}\T{u}|^{2} dv_{\mathbb{S}^3} dt < \delta \bigg( \int_{-3m-\kappa}^{3m-\kappa}\int_{\mathbb{S}^3}\sum_{1\leq p+q\leq 2}  | \partial^{p}_{t}\nabla^{q}_{\mathbb{S}^3}\T{u}|^{2}dv_{\mathbb{S}^3} dt\bigg)\,,
    \end{align*}
   provided that $[-3m -\kappa,3m-\kappa]\subseteq [d_k - 3m, a_k + 3m]$ and $\T{u}$ is non-constant on $[-3m -\kappa,3m-\kappa]\times \mathbb{S}^3$, where $\kappa \in \mathbb{R}$ is arbitrary. 
\end{proposition}
\begin{remark}
\label{naptrk2} 
 This proposition is also valid (with the same choice of $m_0$, and hence for all $m \geq m_0$, and without the necessity of the small energy bound $\epsilon_2$) if $u$ is a biharmonic function into $\mathbb{R}^{n}$ rather than a biharmonic map into $\mathbb{S}^{n}$.
\end{remark}

\begin{proof}
Fix an arbitrary $\kappa \in \mathbb{R}$ satisfying $\left[-3m-\kappa,3m-\kappa\right] \subseteq \left[d_k-3m,a_k+3m\right]$. Define $u_{\kappa}(x):=u(e^{-\kappa}x)$. Its cylindrical representative satisfies $\T{u_{\kappa}}(\tau,\theta)=\T{u}(\tau-\kappa,\theta)$, where $\tau=t+\kappa$. Then $u_{\kappa}$ is weakly biharmonic on $A(e^{-3m},e^{3m})$ and, by the scaling invariance in dimension four, satisfies

\begin{equation*}
    \int_{A(e^{-3m},e^{3m})}|\Delta u_{\kappa}|^2dx=\int_{A(e^{-3m-\kappa},e^{3m-\kappa})}|\Delta u|^2dx \le \int_{D_k}|\Delta u|^2dx\le \epsilon_2.
\end{equation*}

Then standard regularity theory (see e.g. Theorem \ref{ELR}) guarantees that $u_{\kappa}$ is smooth. Thus, we can apply the pointwise decay estimates of Proposition \ref{pb}. For any $(t,\theta)\in[-3m-\kappa+6, 3m-\kappa-6]\times \mathbb{S}^{3}$, we have:
    \begin{equation*}
        | \partial^{p}_{t}\nabla^{q}_{\mathbb{S}^3}\T{u}(t,\theta)|^{2} \leq C(\eta_{0}) \big( F^{\kappa}_{-m+2}(w) + F^{\kappa}_{m-1}(w)\big) \big(e^{-(3m-(t+\kappa))}+ e^{-(3m+(t+\kappa))}\big)\,,
    \end{equation*}
    where $w = u - u^*$ and for any $l\in\mathbb{Z}$
    \begin{equation*}
        F^{\kappa}_{l}(w):=\int^{-3(l-1)-\kappa}_{-3l-\kappa}\int_{\mathbb{S}^3}|\T{w}(t,\theta)|^2dv_{\mathbb{S}^3}dt.
    \end{equation*}
    By restricting our choice of $m_0$ to $m_0 \geq 3$, we ensure that for all $m \geq m_0$, $[-m-\kappa,m-\kappa]$ is contained within the interior decay region $[-3m-\kappa+6, 3m-\kappa-6]$. Integrating this pointwise bound over $[-m-\kappa, m-\kappa] \times \mathbb{S}^3$ yields:
    \begin{align}
    \label{important} 
        \int_{-m-\kappa}^{m-\kappa}\int_{\mathbb{S}^3} &| \partial^{p}_{t}\nabla^{q}_{\mathbb{S}^3}\T{u}(t,\theta)|^{2} dv_{\mathbb{S}^3} dt \nonumber \\
        &\leq C(\eta_{0})\big( F^{\kappa}_{-m+2}(w) + F^{\kappa}_{m-1}(w)\big) \int_{-m}^{m} \big(e^{-(3m-\tau)}+ e^{-(3m+\tau)}\big) d\tau \nonumber \\
        &= C(\eta_{0})\big( F^{\kappa}_{-m+2}(w) + F^{\kappa}_{m-1}(w)\big) \Big[ e^{-3m+\tau} - e^{-3m-\tau} \Big]^{m}_{-m} \nonumber \\
        &= C(\eta_{0})\big( F^{\kappa}_{-m+2}(w) + F^{\kappa}_{m-1}(w)\big) \Big( e^{-2m} - e^{-4m} - e^{-4m} + e^{-2m} \Big) \nonumber \\
        &\leq 2 C(\eta_{0})\big( F^{\kappa}_{-m+2}(w) + F^{\kappa}_{m-1}(w)\big) e^{-2m}\,.
    \end{align}

    Now recall that $w = u - u^*$. In cylindrical coordinates, the spherical average $\T{u^*}(t)$ is given by:
    \begin{equation*}
        \T{u^*}(t) = \frac{1}{|\mathbb{S}^3|}\int_{\mathbb{S}^3} \T{u}(t,\theta) \, dv_{\mathbb{S}^3}(\theta)\,.
    \end{equation*}
    By construction, $\T{w}(t,\theta) := \T{u}(t,\theta) - \T{u^*}(t)$ has zero mean on every cross-sectional sphere $\mathbb{S}^3$:
    \begin{equation*}
        \int_{\mathbb{S}^3} \T{w}(t,\theta) \, dv_{\mathbb{S}^3}(\theta) = 0\,.
    \end{equation*}
    Because $\T{w}$ has mean zero, we can apply the Poincaré inequality on the closed sphere $\mathbb{S}^3$ to get $\int_{\mathbb{S}^3}|\T{w}|^{2} dv_{\mathbb{S}^3} \leq C \int_{\mathbb{S}^3}|\nabla_{\mathbb{S}^3}\T{w}|^{2} dv_{\mathbb{S}^3}$. Integrating by parts in $\int_{\mathbb{S}^3}|\nabla_{\mathbb{S}^3}\T{w}|^{2} dv_{\mathbb{S}^3}$ and applying the Cauchy-Schwarz inequality to the resulting Laplacian yields:
    \begin{equation*}
        \int_{\mathbb{S}^3}|\T{w}|^{2} dv_{\mathbb{S}^3} \leq C\int_{\mathbb{S}^3}|\Delta_{\mathbb{S}^{3}} \T{w}|^{2} dv_{\mathbb{S}^3}\,.
    \end{equation*}
    Because $\T{u^*}(t)$ is constant on cross-sectional spheres, it is annihilated by the spherical Laplacian, meaning $\Delta_{\mathbb{S}^{3}} \T{w} = \Delta_{\mathbb{S}^{3}} \T{u}$. Thus:
    \begin{equation}
    \label{poincare_w_u}
        \int_{\mathbb{S}^3}|\T{w}|^{2} dv_{\mathbb{S}^3} \leq C \int_{\mathbb{S}^3}|\Delta_{\mathbb{S}^{3}} \T{u}|^{2} dv_{\mathbb{S}^3}\,.
    \end{equation}

    Substituting \eqref{poincare_w_u} into the definition of $F^{\kappa}_l(w)$ gives:
    \begin{equation*}
        F^{\kappa}_{l}(w) = \int_{-3l-\kappa}^{-3(l-1)-\kappa}\int_{\mathbb{S}^3}|\T{w}(t,\theta)|^{2} dv_{\mathbb{S}^3} dt \leq C\int_{-3l-\kappa}^{-3(l-1)-\kappa}\int_{\mathbb{S}^3}|\Delta_{\mathbb{S}^{3}} \T{u}|^{2} dv_{\mathbb{S}^3} dt\,.
    \end{equation*}
    We apply this bound to the two boundary intervals corresponding to $l=-m+2$ and $l=m-1$. Because both intervals $[-3(-m+2)-\kappa, -3(-m+1)-\kappa]$ and $[-3(m-1)-\kappa, -3(m-2)-\kappa]$ are proper sub-intervals of $[-3m-\kappa, 3m-\kappa]$, we have:
    \begin{equation*}
        F^{\kappa}_{-m+2}(w) + F^{\kappa}_{m-1}(w) \leq C \int_{-3m-\kappa}^{3m-\kappa}\int_{\mathbb{S}^3}|\Delta_{\mathbb{S}^{3}} \T{u}|^{2} dv_{\mathbb{S}^3} dt\,.
    \end{equation*}

    Substituting this back into \eqref{important}, we obtain:
    \begin{align*}
        \int_{-m-\kappa}^{m-\kappa}&\int_{\mathbb{S}^3} | \partial^{p}_{t}\nabla^{q}_{\mathbb{S}^3}\T{u}|^{2} dv_{\mathbb{S}^3} dt \nonumber \\ 
        &\leq \hat{C} e^{-2m} \bigg( \int_{-3m-\kappa}^{3m-\kappa}\int_{\mathbb{S}^3}|\Delta_{\mathbb{S}^{3}} \T{u}|^{2} dv_{\mathbb{S}^3} dt\bigg)\\
        &\leq C_1 e^{-2m}  \bigg( \int_{-3m-\kappa}^{3m-\kappa}\int_{\mathbb{S}^3}\Big(|\nabla^{2}_{\mathbb{S}^{3}} \T{u}|^{2} + |\partial_{t}\T{u}|^{2} + |\partial^{2}_{t}\T{u}|^{2} + |\nabla_{\mathbb{S}^{3}}\T{u}|^{2} + |\partial_{t}\nabla_{\mathbb{S}^{3}}\T{u}|^{2} \Big) dv_{\mathbb{S}^3} dt\bigg)\,,
    \end{align*}
    where we used $|\Delta_{\mathbb{S}^3} \T{u}|^2 \leq 3|\nabla_{\mathbb{S}^3}^2 \T{u}|^2$. Finally, because we assumed $\T{u}$ is non-constant on $[-3m-\kappa,3m-\kappa]\times\mathbb{S}^3$, the right-hand total energy is positive. Since the constant $C_1$ is independent of $m$, $k$, and $\kappa$, we can choose $m_0 \ge 3$ sufficiently large such that for all $m \geq m_0$ we have $C_1e^{-2m} < \delta$. This proves the desired estimate for arbitrary $\kappa$.
\end{proof}

\subsection{Radial energy comparison property for biharmonic maps}
In this subsection, we employ a Pohozaev-type argument (see e.g. \cite{LinWang1998, LaR, HM2012, wang2012energy}), following the approach in \cite{LY16}, to establish a comparison property for the radial energy. Throughout this section, we assume that the maps satisfy the uniform global energy bound:
\begin{equation}
    \label{upbne2}
    \int_{\mathbb{R}^4} \big(|\nabla^2 u|^2+|\nabla u|^4\big) \,dx \leq C_{0} < \infty\,.
\end{equation}

\begin{lemma} 
\label{fpradial}
For each $k\in\mathbb N$, let $d_k<a_k$. For any $k, \tilde{m}_1 \in \mathbb{Z}^+$, let $D_k$ be the Euclidean annulus corresponding to the extended cylinder $[d_k-3\tilde{m}_1, a_k+3\tilde{m}_1] \times \mathbb{S}^3$. Then for any map $u \in W^{2,2}_{\mathrm{loc}}(\mathbb{R}^4, \mathbb{S}^{n})$ that is weakly biharmonic on $D_k$, provided that $[-3m-\kappa, 3m-\kappa] \subseteq [d_k-3\tilde{m}_1, a_k+3\tilde{m}_1]$ where $\kappa \in \mathbb{R}$ and $m \in \mathbb{Z}^+$ are arbitrary, the following identity holds:
    \begin{align}
    \label{ODEra}
        \partial_{t}\int_{\mathbb{S}^{3}} \langle \partial_{t}\T{u}, \partial^{2}_{t}\T{u} \rangle dv_{\mathbb{S}^3} &- \int_{\mathbb{S}^{3}} \left( \frac{3}{2}|\partial^{2}_{t}\T{u}|^{2} + 2|\partial_{t}\T{u}|^{2} \right) dv_{\mathbb{S}^3} \nonumber \\
        &= \int_{\mathbb{S}^{3}} \left( |\nabla_{\mathbb{S}^{3}}\partial_{t}\T{u}|^{2} - \frac{1}{2}|\Delta_{\mathbb{S}^{3}}\T{u}|^{2} \right) dv_{\mathbb{S}^3}+ H_0\,,
    \end{align}
   for all $t \in (-3m-\kappa, 3m-\kappa)$. Here the conserved Pohozaev constant $H_0$ is independent of $t, m$ and $\kappa$, defined on any cross-section $t \in (d_k-3\tilde{m}_1, a_k+3\tilde{m}_1)$ by:
    \begin{equation} \label{eq:Pohozaev-H}
        H_0 =H_u(t):= \frac{1}{2}\int_{\{t\} \times \mathbb{S}^3} \left( 2\langle\partial_{t}\T{u}, \partial^{3}_{t}\T{u}\rangle - |\partial^{2}_{t}\T{u}|^{2} + |\Delta_{\mathbb{S}^{3}}\T{u}|^{2} - 2|\nabla_{\mathbb{S}^{3}}\partial_{t}\T{u}|^{2} - 4|\partial_{t}\T{u}|^{2} \right) dv_{\mathbb{S}^3}\,.
    \end{equation}
    In particular, if $u$ satisfies the small energy bound
    \begin{equation}\label{eqn:small-energy-on-D_k}
       \int_{D_k}|\Delta u|^{2}dx \leq \epsilon_{LR}\,, 
    \end{equation} 
   where $\epsilon_{LR}$ is given by Theorem \ref{ELR}, we have
    \begin{equation}
    \label{H_bound_local}
        |H_0| \leq \tilde{C} \|\Delta u\|_{L^{2}(B_{bottom})}\,,
    \end{equation}
where $B_{bottom}$ is the Euclidean annulus corresponding to the sub-cylinder $[d_k-3\tilde{m}_1, d_k] \times \mathbb{S}^3$ and $\tilde{C}>0$ is a universal constant.
\end{lemma}

\begin{proof}
Interior regularity implies that $u$ is smooth on $D_k$. We carry out the computation on the full cylinder corresponding to $D_k$ and then restrict to $(-3m-\kappa,3m-\kappa)$. Set
$$
 L:=\partial_t^2+2\partial_t+\Delta_{\mathbb S^3}.
$$
Then
$$
 (\Delta u)(e^t\theta)=e^{-2t}L\T{u},
 \qquad
 (\Delta^2u)(e^t\theta)=e^{-2t}L(e^{-2t}L\T{u}).
$$
    Note that
    \begin{align*}
        \partial_t(e^{-2t} L \T{u}) &= e^{-2t}(\partial_t - 2) L \T{u}\,, \\
        \partial_t^2(e^{-2t} L \T{u}) &= e^{-2t}(\partial_t - 2)^2 L \T{u} = e^{-2t}(\partial_t^2 - 4\partial_t + 4) L \T{u}\,.
    \end{align*}
    Summing these components gives:
    \begin{align*}
        L(e^{-2t} L \T{u}) &= e^{-2t} \Big( (\partial_t^2 - 4\partial_t + 4) + 2(\partial_t - 2) + \Delta_{\mathbb{S}^3} \Big) L \T{u} \\
        &= e^{-2t} \big( \partial_t^2 - 2\partial_t + \Delta_{\mathbb{S}^3} \big) L \T{u}\,.
    \end{align*}
    Substituting $L \T{u} = \partial_t^2 \T{u} + 2\partial_t \T{u} + \Delta_{\mathbb{S}^3} \T{u}$ and using the fact that $\partial_t$ commutes with $\Delta_{\mathbb{S}^3}$, we have
    \begin{align*}
     (\Delta^2u)(e^t\theta) &=  e^{-4t}   (\partial_t^2 - 2\partial_t + \Delta_{\mathbb{S}^3})(\partial_t^2 \T{u} + 2\partial_t \T{u} + \Delta_{\mathbb{S}^3} \T{u}) \\
        &= e^{-4t} \big(\partial_t^4 \T{u} + 2\partial_t^3 \T{u} + \partial_t^2 \Delta_{\mathbb{S}^3} \T{u} \\
        &\quad - 2\partial_t^3 \T{u} - 4\partial_t^2 \T{u} - 2\partial_t \Delta_{\mathbb{S}^3} \T{u} \\
        &\quad + \Delta_{\mathbb{S}^3} \partial_t^2 \T{u} + 2\Delta_{\mathbb{S}^3} \partial_t \T{u} + \Delta_{\mathbb{S}^3}^2 \T{u}\big)\\
        & = e^{-4t} \big( \partial_t^4 \T{u} - 4\partial_t^2 \T{u} + 2\partial_t^2 \Delta_{\mathbb{S}^3} \T{u} + \Delta_{\mathbb{S}^3}^2 \T{u} \big)\,.
    \end{align*}

Because $u:D_k\to\mathbb S^n$ is an extrinsic biharmonic map, we have $\Delta^2 u \perp T_{u}\mathbb{S}^{n}$. Since $\partial_t\T{u}(t,\theta)\in T_{\T{u}(t,\theta)}\mathbb S^n$, we have $\langle(\Delta^2u)(e^t\theta),\partial_t\T{u}\rangle=0$. That is:
    \begin{equation}\label{eq:Poho-orth}
        \langle \partial_t^4 \T{u} - 4\partial_t^2 \T{u} + 2\partial_t^2 \Delta_{\mathbb{S}^3} \T{u} + \Delta_{\mathbb{S}^3}^2 \T{u}, \partial_t \T{u} \rangle = 0\,.
    \end{equation}
We multiply this identity by $2$ and integrate it over the closed cross-sectional sphere $\mathbb{S}^3$ at an arbitrary fixed $t\in(d_k-3\tilde m_1,a_k+3\tilde m_1)$. We evaluate each of the four terms independently:
 \begin{align*}
        2 \int_{\mathbb{S}^3} \langle \partial_t^4 \T{u}, \partial_t \T{u} \rangle dv_{\mathbb{S}^3} &= \int_{\mathbb{S}^3} \Big( 2\partial_t \langle \partial_t^3 \T{u}, \partial_t \T{u} \rangle - 2\langle \partial_t^3 \T{u}, \partial_t^2 \T{u} \rangle \Big) dv_{\mathbb{S}^3} \\
        &= \int_{\mathbb{S}^3} \Big( 2\partial_t \langle \partial_t^3 \T{u}, \partial_t \T{u} \rangle - \partial_t |\partial_t^2 \T{u}|^2 \Big) dv_{\mathbb{S}^3} \\
        &= \partial_t \int_{\mathbb{S}^3} \Big( 2\langle \partial_t^3 \T{u}, \partial_t \T{u} \rangle - |\partial_t^2 \T{u}|^2 \Big) dv_{\mathbb{S}^3}\,.
    \end{align*}
    \begin{align*}
        -8 \int_{\mathbb{S}^3} \langle \partial_t^2 \T{u}, \partial_t \T{u} \rangle dv_{\mathbb{S}^3} &= -4\partial_t \int_{\mathbb{S}^3} |\partial_t \T{u}|^2 dv_{\mathbb{S}^3}\,.
    \end{align*}
    \begin{align*}
        4 \int_{\mathbb{S}^3} \langle \partial_t^2 \Delta_{\mathbb{S}^3} \T{u}, \partial_t \T{u} \rangle dv_{\mathbb{S}^3} &= 4 \int_{\mathbb{S}^3} \langle \Delta_{\mathbb{S}^3} \partial_t^2 \T{u}, \partial_t \T{u} \rangle dv_{\mathbb{S}^3} \\
        &= -4 \int_{\mathbb{S}^3} \langle \nabla_{\mathbb{S}^3} \partial_t^2 \T{u}, \nabla_{\mathbb{S}^3} \partial_t \T{u} \rangle dv_{\mathbb{S}^3} \\
        &= -2\partial_t \int_{\mathbb{S}^3} |\nabla_{\mathbb{S}^3} \partial_t \T{u}|^2 dv_{\mathbb{S}^3}\,.
    \end{align*}
    \begin{align*}
        2 \int_{\mathbb{S}^3} \langle \Delta_{\mathbb{S}^3}^2 \T{u}, \partial_t \T{u} \rangle dv_{\mathbb{S}^3} &= 2 \int_{\mathbb{S}^3} \langle \Delta_{\mathbb{S}^3} \T{u}, \Delta_{\mathbb{S}^3} \partial_t \T{u} \rangle dv_{\mathbb{S}^3} \\
        &= \partial_t \int_{\mathbb{S}^3} |\Delta_{\mathbb{S}^3} \T{u}|^2 dv_{\mathbb{S}^3}\,.
    \end{align*}
    Summing these four integrals yields the conservation law:
    \begin{equation*}
        \partial_t \int_{\mathbb{S}^3} \Big( 2\langle \partial_t^3 \T{u}, \partial_t \T{u} \rangle - |\partial_t^2 \T{u}|^2 - 4|\partial_t \T{u}|^2 - 2|\nabla_{\mathbb{S}^3} \partial_t \T{u}|^2 + |\Delta_{\mathbb{S}^3} \T{u}|^2 \Big) dv_{\mathbb{S}^3} = 0\,.
    \end{equation*}
Thus, this integral evaluates to a constant for all $t\in(d_k-3\tilde m_1,a_k+3\tilde m_1)$. We define this conserved Pohozaev constant as $2H_0$. Therefore:
    \begin{equation}\label{eqn:conv-law}
        \int_{\mathbb{S}^3} \Big( 2\langle \partial_t^3 \T{u}, \partial_t \T{u} \rangle - |\partial_t^2 \T{u}|^2 - 4|\partial_t \T{u}|^2 - 2|\nabla_{\mathbb{S}^3} \partial_t \T{u}|^2 + |\Delta_{\mathbb{S}^3} \T{u}|^2 \Big) dv_{\mathbb{S}^3} = 2H_0\,.
    \end{equation}
Substituting the identity $2\langle \partial_t^3 \T{u}, \partial_t \T{u} \rangle = 2\partial_t \langle \partial_t^2 \T{u}, \partial_t \T{u} \rangle - 2|\partial_t^2 \T{u}|^2$ back into the integral, the first two terms combine as $2\partial_t \langle \partial_t^2 \T{u}, \partial_t \T{u} \rangle - 3|\partial_t^2 \T{u}|^2$. Rearranging \eqref{eqn:conv-law} yields \eqref{ODEra}. Note that $H_0$ is constant independent of $\kappa$ as well.

Now, a standard geometric argument yields that there exists a constant $c>0$ (specifically $c=\frac{1-e^{-1}}{2}$) such that for any $x$ on any sphere $|x| = e^{d_k-1}$, the ball $B_{c|x|}(x)$ is contained within $A(e^{d_k-2}, e^{d_k}) \subset B_{bottom}$. By the $\epsilon$-regularity Theorem \ref{ELR}, for any such $x$, we have for $l=1,2,3$:
    \begin{equation}
    \label{eqn:smallenergybound-1}
        |\nabla^{l}u|(x)\leq \frac{C_{l}}{|x|^{l}}\norm{\Delta u}_{L^{2}(B_{c|x|}(x))}^{1/2} \leq \frac{C_{l}}{|x|^{l}} \norm{\Delta u}_{L^{2}(B_{bottom})}^{1/2}\,.
    \end{equation} 
    In the following pointwise estimates, all Euclidean derivatives are evaluated at $x=e^t\theta$. Now using Proposition \ref{foralspcoor} and the pointwise decomposition on the slice $\{t\}\times \mathbb{S}^3$:
    \begin{align*}
        |\nabla^2_{\mathbb{S}^{3}} \T{u}|^{2} + |\partial_{t}\T{u}|^{2} + |\partial^{2}_{t}\T{u}|^{2} &+ |\nabla_{\mathbb{S}^{3}}\T{u}|^{2} + |\partial_{t}\nabla_{\mathbb{S}^{3}}\T{u}|^{2} \\
        &\leq 2\Big( |\partial_t^2 \T{u} - \partial_t \T{u}|^2 + 2|\partial_t \nabla_{\mathbb{S}^3} \T{u} - \nabla_{\mathbb{S}^3} \T{u}|^2 + |\nabla_{\mathbb{S}^3}^2 \T{u} + \partial_t \T{u} g_{\mathbb{S}^3}|^2 \Big) \\
        &\quad + 9|\partial_t \T{u}|^2 + 3|\nabla_{\mathbb{S}^3} \T{u}|^2\\
        &\leq 2e^{4t} |\nabla^2 u|^2 + 9 e^{2t}|\nabla u|^2\,.
    \end{align*}
    Similarly, for the third-order terms, we have:
    \begin{align*}
        |\partial_t \T{u}| &\leq e^t |\nabla u|\,, \\
        |\partial_t^3 \T{u}| &\leq e^{3t} |\nabla^3 u| + 3e^{2t} |\nabla^2 u| + e^t |\nabla u|\,,
    \end{align*}
    and thus:
    \begin{align*}
        |\langle \partial_t^3 \T{u}, \partial_t \T{u} \rangle| &\leq |\partial_t^3 \T{u}| |\partial_t \T{u}| \\
        &\leq \Big( e^{3t} |\nabla^3 u| + 3e^{2t} |\nabla^2 u| + e^t |\nabla u| \Big) e^t |\nabla u| \\
        &\leq \frac{1}{2}e^{6t} |\nabla^3 u|^2 + \frac{3}{2}e^{4t} |\nabla^2 u|^2 + 3e^{2t} |\nabla u|^2\,.
    \end{align*}
    Substituting \eqref{eqn:smallenergybound-1} into these pointwise expressions, for any $l=1,2,3$, we have 
    \begin{align*}
    e^{2lt}|\nabla^l u|^2 &\le e^{2lt} C_l^2 |x|^{-2l} \norm{\Delta u}_{L^{2}(B_{bottom})} \\
    &=  C_l^2 \norm{\Delta u}_{L^{2}(B_{bottom})}\,,
    \end{align*}
    because $|x| = e^t = e^{d_k-1}$. Therefore, integrating over the cross-section yields
    \begin{equation}
        |H_0| = |H(d_k-1)| \leq \tilde{C} \norm{\Delta u}_{L^{2}(B_{bottom})}\,.
    \end{equation}
\end{proof}

\begin{remark}\label{rmk:H_0=0}
Suppose that $u$ is weakly extrinsic biharmonic on the Euclidean annulus corresponding to $I_\infty\times\mathbb S^3$, where $I_\infty$ is an open interval unbounded in at least one direction, and $u$ satisfies the global energy bound \eqref{upbne2}, then $H_0=0$.
\end{remark}


\begin{proposition}[Radial Energy Comparison] \label{pbr} 
For each $k\in\mathbb N$, let $d_k<a_k$. Given any $\delta >0$, there exists an integer $m_1:=m_1(\delta)\geq 6$ such that for any integer $m \geq m_1$, any $k\in \mathbb{Z}^+$ and any map $u \in W^{2,2}_{\mathrm{loc}}(\mathbb{R}^4, \mathbb{S}^{n})$ that is weakly biharmonic on the extended Euclidean annulus $D_k$ corresponding to the cylinder $[d_k - 3m, a_k + 3m] \times \mathbb{S}^3$ and satisfies the uniform small energy bound on $D_k$:
\begin{equation}\label{smallenergy2}
        \int_{D_k} |\Delta u|^2 dx \le \epsilon_2\,,
    \end{equation}
    where $\epsilon_2$ is given by Proposition \ref{pb}, we have the radial energy bound: 
    \begin{align}\label{eqn:radial-com} 
        &\int_{-m-\kappa}^{m-\kappa}\int_{\mathbb{S}^{3}} \big( |\partial^{2}_{t}\T{u}|^{2} + |\partial_{t}\T{u}|^{2} \big) dv_{\mathbb{S}^3} dt \\
        &< \delta \bigg( \int_{-3m-\kappa}^{3m-\kappa}\int_{\mathbb{S}^{3}} \sum_{1\leq p+q\leq 2} |\partial^{p}_{t}\nabla^{q}_{\mathbb{S}^3}\T{u}|^{2} dv_{\mathbb{S}^3} dt\bigg)+ 3\tilde{C}m\|\Delta u\|_{L^{2}(B_{bottom} \cup B_{top})}\,,\notag 
    \end{align}
provided that $[-3m -\kappa,3m-\kappa]\subseteq [d_k - 3m, a_k + 3m]$ and $\T{u}$ is non-constant on $[-3m -\kappa,3m-\kappa]\times \mathbb{S}^3$, where $\kappa \in \mathbb{R}$ is arbitrary. Here $B_{bottom}$ and $B_{top}$ are the Euclidean annuli corresponding to the sub-cylinders $[d_k-3m, d_k] \times \mathbb{S}^3$ and $[a_k, a_k+3m] \times \mathbb{S}^3$ respectively, and $\tilde{C}>0$ is the universal constant from Lemma \ref{fpradial}.
\end{proposition}

\begin{remark}\label{naptrk3}
For Euclidean-valued biharmonic functions, the same argument gives the comparison with the error term $3m|H_0|$, without a small-energy assumption. The estimate of $H_0$ in Lemma \ref{fpradial}, however, uses the sphere-valued hypothesis and is not asserted in this generality.
\end{remark}

\begin{proof}
    Fix an arbitrary $\kappa \in \mathbb{R}$ satisfying $$\left[-3m-\kappa,3m-\kappa\right] \subseteq \left[d_k-3m,a_k+3m\right].$$ To simplify notation, let $T_{\kappa}(u):=T(\T{u}|_{[-3m-\kappa,3m-\kappa]})$ denote the total cylindrical energy on the right-hand side of \eqref{eqn:radial-com}. 
Since $u$ is weakly biharmonic on $D_k$, Lemma \ref{fpradial} gives a Pohozaev constant $H_0$, independent of the cross-section $t$, such that
\begin{equation*}
    |H_0|\le\tilde{C}\|\Delta u\|_{L^2(B_{bottom})} \leq \tilde{C}\|\Delta u\|_{L^2(B_{bottom} \cup B_{top})}.
\end{equation*}

Define $v(x):=u(e^{-\kappa}x)$. Then $\T{v}(\tau,\theta)=\T{u}(\tau-\kappa,\theta)$, where $\tau=t+\kappa$. Then $v$ is weakly biharmonic on the Euclidean annulus corresponding to the cylinder $\left[-3m,3m\right]\times\mathbb{S}^3$. Moreover,
\begin{equation*}
    \int_{A(e^{-3m},e^{3m})}|\Delta v|^2dx=\int_{A(e^{-3m-\kappa},e^{3m-\kappa})}|\Delta u|^2dx \le \epsilon_2,
\end{equation*}
and 
\begin{equation*}
T(\T{v}|_{\left[-3m,3m\right]})=T_{\kappa}(u).
\end{equation*}
The Pohozaev constant of $v$ satisfies
\begin{equation*}
    H_v(\tau)=H_u(\tau-\kappa)=H_0.
\end{equation*}
For each $\tau_{0}\in [-2m+1,2m-1]$, let us define the localized radial energy function over a symmetric interval of radius $s$:
\begin{equation*}
    F(s) := \int^{\tau_{0}+s}_{\tau_{0}-s}\int_{\mathbb{S}^{3}} \bigg( \frac{3}{2}|\partial^{2}_{\tau}\T{v}|^{2} + 2|\partial_{\tau}\T{v}|^{2} \bigg) dv_{\mathbb{S}^3} d\tau\,, \quad 0 \leq s \leq 2m - |\tau_{0}|\,.
\end{equation*}
Notice the upper bound $S := 2m - |\tau_0|$ guarantees that the interval $[\tau_0-s, \tau_0+s]$ is contained within $[-2m, 2m]$. Integrating the Pohozaev identity \eqref{ODEra} from $\tau_{0}-s$ to $\tau_{0}+s$, and moving its constant term to the left-hand side, we obtain:
\begin{align*}
    & \bigg(\int_{\{\tau_{0}+s\}\times \mathbb{S}^{3}} - \int_{\{\tau_{0}-s\}\times \mathbb{S}^{3}}\bigg) \langle \partial_{\tau}\T{v}, \partial^{2}_{\tau}\T{v} \rangle dv_{\mathbb{S}^3} - \int^{\tau_{0}+s}_{\tau_{0}-s}\int_{\mathbb{S}^{3}} \bigg(\frac{3}{2}|\partial^{2}_{\tau}\T{v}|^{2} + 2|\partial_{\tau}\T{v}|^{2}\bigg) dv_{\mathbb{S}^3} d\tau - 2s H_0 \\
    &= \int^{\tau_{0}+s}_{\tau_{0}-s}\int_{\mathbb{S}^{3}} \bigg( |\nabla_{\mathbb{S}^{3}}\partial_{\tau}\T{v}|^{2} - \frac{1}{2}|\Delta_{\mathbb{S}^{3}}\T{v}|^{2} \bigg) dv_{\mathbb{S}^3} d\tau\,.
\end{align*}
Isolating $F(s)$ and applying the Cauchy-Schwarz inequality $|\langle \partial_{\tau}\T{v}, \partial^{2}_{\tau}\T{v} \rangle| \leq |\partial_{\tau}\T{v}||\partial^{2}_{\tau}\T{v}|$, followed by Young's inequality $|\partial_{\tau}\T{v}||\partial^{2}_{\tau}\T{v}| \leq \frac{1}{2\sqrt{3}}\big(2|\partial_{\tau}\T{v}|^{2} + \frac{3}{2}|\partial^{2}_{\tau}\T{v}|^{2}\big)$, we have
\begin{align}\label{F(t)}
    F(s) &\leq \frac{1}{2\sqrt{3}} \bigg(\int_{\{\tau_{0}+s\}\times \mathbb{S}^{3}} + \int_{\{\tau_{0}-s\}\times \mathbb{S}^{3}}\bigg) \bigg(2|\partial_{\tau}\T{v}|^{2} + \frac{3}{2}|\partial^{2}_{\tau}\T{v}|^{2}\bigg) dv_{\mathbb{S}^3} \nonumber \\
    &\quad + \int^{\tau_{0}+s}_{\tau_{0}-s}\int_{\mathbb{S}^{3}} \Big( |\Delta_{\mathbb{S}^{3}}\T{v}|^{2} + |\nabla_{\mathbb{S}^{3}}\partial_{\tau}\T{v}|^{2} \Big) dv_{\mathbb{S}^3} d\tau - 2s H_0\,.
\end{align}

Note that the first term on the right-hand side of \eqref{F(t)} is exactly $\frac{1}{2\sqrt{3}} F'(s) \leq \frac{1}{2}F'(s)$. Because the total energy is bounded by $\epsilon_2$, we can use Proposition \ref{pb} to apply pointwise decay bounds to the tangent energy components for $(\tau,\theta)\in [-3m+6, 3m-6]\times \mathbb{S}^3$:
\begin{equation*}
    |\Delta_{\mathbb{S}^{3}}\T{v}|^{2} + |\partial_{\tau}\nabla_{\mathbb{S}^{3}}\T{v}|^{2} \leq C T_{\kappa}(u) \big[ e^{-(3m-\tau)} + e^{-(3m+\tau)} \big]\,.
\end{equation*}
Integrating this bound over $\tau \in [\tau_{0}-s, \tau_{0}+s]$ yields:
\begin{equation*}
    \int^{\tau_{0}+s}_{\tau_{0}-s}\int_{\mathbb{S}^{3}} \Big( |\Delta_{\mathbb{S}^{3}}\T{v}|^{2} + |\partial_{\tau}\nabla_{\mathbb{S}^{3}}\T{v}|^{2} \Big) dv_{\mathbb{S}^3} d\tau \leq C T_{\kappa}(u) \Big( e^{-(3m-\tau_{0})} + e^{-(3m+\tau_{0})} \Big)e^{s}\,.
\end{equation*}
Substituting this into \eqref{F(t)}, multiplying the entire inequality by 2, and using $-4sH_0 \leq 4s|H_0|$, we have
\begin{equation*}
    2F(s) - F'(s) \leq 2C T_{\kappa}(u) \Big( e^{-(3m-\tau_{0})} + e^{-(3m+\tau_{0})} \Big) e^{s} + 4s |H_0|\,.
\end{equation*}
Multiplying by the integrating factor $e^{-2s}$ gives:
\begin{equation*}
    -(e^{-2s}F(s))' \leq 2C T_{\kappa}(u) \Big( e^{-(3m-\tau_{0})} + e^{-(3m+\tau_{0})} \Big) e^{-s} + 4s e^{-2s} |H_0|\,.
\end{equation*}

Now we integrate this ODE from $s=1$ to $S = 2m - |\tau_0|$. Note that since $\tau_0 \in [-2m+1, 2m-1]$, we have $S \geq 1$ and
\begin{equation*}
    \int_1^{S} 4s e^{-2s} ds = \big[ -(2s+1)e^{-2s} \big]_1^S = 3e^{-2} - (2S+1)e^{-2S} < 3e^{-2}\,.
\end{equation*}
Thus:
\begin{equation*}
    e^{-2}F(1) - e^{-2S}F(S) \leq 2C T_{\kappa}(u) \Big( e^{-(3m-\tau_{0})} + e^{-(3m+\tau_{0})} \Big) e^{-1} + 3e^{-2} |H_0|
\end{equation*}
and therefore
\begin{equation}\label{F(1)}
    F(1) \leq e^{2-2S}F(S) + \tilde{C} T_{\kappa}(u) \Big( e^{-(3m-\tau_{0})} + e^{-(3m+\tau_{0})} \Big) + 3|H_0|\,.
\end{equation}
Note that regardless of the sign of $\tau_0$, the interval $[\tau_0-S, \tau_0+S]$ is always a subset of $[-3m, 3m]$, so we have $F(S) \leq 2T_{\kappa}(u)$.

Next we cover the cylinder $[-m,m]\times \mathbb{S}^{3}$ using $m$ adjacent cylinders of height $2$ defined by the centers $\tau^{j}_{0} := -m+(2j-1)$ for $j=1,\dots,m$. Summing the bound \eqref{F(1)} over all $j=1,\dots m$:
\begin{align}\label{raaf}
    \int^{m}_{-m}\int_{\mathbb{S}^{3}} \big(|\partial^{2}_{\tau}\T{v}|^{2} + |\partial_{\tau}\T{v}|^{2}\big) dv_{\mathbb{S}^3} d\tau &\leq \sum_{j=1}^{m} F(1)\Big|_{\tau_0 = \tau_0^j} \nonumber \\
    &\leq 2e^{2} T_{\kappa}(u) \sum_{j=1}^{m} e^{-2(2m-|\tau^{j}_{0}|)} \nonumber \\
    &\quad + \tilde{C} T_{\kappa}(u)  \sum_{j=1}^{m}\Big( e^{-(3m-\tau^{j}_{0})} + e^{-(3m+\tau^{j}_{0})} \Big) \nonumber \\
    &\quad + \sum_{j=1}^{m} 3|H_0|\,.
\end{align}
One can easily evaluate the geometric series $\sum e^{-2(2m-|\tau^{j}_{0}|)} \leq \hat{c} m e^{-2m}$, and the sums $\sum_{j=1}^{m}\Big( e^{-(3m-\tau^{j}_{0})} + e^{-(3m+\tau^{j}_{0})} \Big)$ similarly decay as $2m e^{-2m}$. Most importantly, $\sum_{j=1}^{m} 3|H_0| = 3m|H_0|$. Substituting these decaying bounds back into \eqref{raaf} yields
\begin{equation}\label{radial_pre_bound}
    \int^{m}_{-m}\int_{\mathbb{S}^{3}} \big(|\partial^{2}_{\tau}\T{v}|^{2} + |\partial_{\tau}\T{v}|^{2}\big) dv_{\mathbb{S}^3} d\tau \leq C_2 m e^{-2m} T_{\kappa}(u) + 3m |H_0|\,.
\end{equation}
Now choosing $m_1 \ge 6$ (depending only on $\delta$) such that $C_2 m e^{-2m} < \delta$ for all $m \ge m_1$. Changing back to the variables $t=\tau-\kappa$ and using Lemma \ref{fpradial} completes the proof for arbitrary $\kappa$.
\end{proof}

\section{Almost biharmonic maps on long cylinders}
\label{ALMBICY}

\subsection{Non-radial energy comparison property for almost biharmonic maps} In this subsection, we extend the \textit{non-radial} energy comparison property for biharmonic maps on cylinders, established in Proposition \ref{pbc}, to $\nu$-almost biharmonic maps (see Definition \ref{mualm} below). We note that these maps are not required to satisfy any specific partial differential equation. 

The primary result of this section is Theorem \ref{pbnfh}. The harmonic analogs of Definition \ref{mualm} and Theorem \ref{pbnfh} are established in Definition B.27 and Proposition B.29 of \cite{CM08}. In the harmonic-map setting of \cite{CM08}, comparison between energy and area provides additional control of the radial energy for the relevant almost harmonic maps. In our biharmonic setting, no corresponding comparison is available. Our arguments adapt the framework developed by Colding and Minicozzi in \cite[Section B.3]{CM08}. We proceed in two steps: we first generalize the \textit{non-radial} energy comparison property to $\nu$-almost biharmonic maps on cylinders of fixed height (Lemma \ref{pbfh-non-radial}), and subsequently extend this estimate to cylinders of arbitrary height (Theorem \ref{pbnfh}).

\begin{definition} 
\label{mualm}
    Let $A(e^{r_{1}},e^{r_{2}}) \subset \mathbb{R}^{4}$ be an annulus. Given $\nu >0$, we say that $u\in W^{2,2}(A(e^{r_{1}},e^{r_{2}}),\mathcal{N})$ is a $\nu$-almost biharmonic map if for any finite collection of disjoint closed balls $\mathcal{B}\subset A(e^{r_{1}},e^{r_{2}})$, there exists an $\mathcal{E}$-minimizing extrinsic biharmonic map $v\in W^{2,2}(\frac{1}{8}\mathcal{B},\mathcal{N})$ satisfying the boundary conditions
    \begin{equation*}
        (u-v)\big|_{\partial(\frac{1}{8}\mathcal{B})} = 0 \quad \text{and} \quad \left(\frac{\partial u}{\partial \bm{n}}-\frac{\partial v}{\partial \bm{n}}\right)\bigg|_{\partial(\frac{1}{8}\mathcal{B})} = 0\,,
    \end{equation*}
    such that the following energy bound holds:
    \begin{align*}
        \int_{\frac{1}{8}\mathcal{B}} |\Delta u-\Delta v|^{2} dx \leq & \frac{\nu}{16} \int_{A(e^{r_{1}},e^{r_{2}})} |\Delta u|^2 dx\\
        \leq &\frac{\nu}{2}\int_{r_{1}}^{r_{2}}\int_{\mathbb{S}^3} \Big( |\nabla_{\mathbb{S}^3}^2 \T{u}|^{2} + |\partial^{2}_{t}\T{u}|^{2} + |\partial_{t}\T{u}|^{2} + |\nabla_{\mathbb{S}^3} \T{u}|^{2} + |\partial_{t}\nabla_{\mathbb{S}^3} \T{u}|^{2} \Big) dv_{\mathbb{S}^3} dt\,,
    \end{align*}
    where $\T{u}=u\circ X$, $X$ is the coordinate transformation described in Subsection \ref{formetrsymb}, and $\bm{n}$ is the outward unit normal vector field to the boundaries $\partial(\frac{1}{8}\mathcal{B})$. 
\end{definition}

\begin{proposition}
\label{invtrandilaalbi} 
    We have the following invariance properties:
    \begin{itemize}
        \item The property of $\nu$-almost biharmonicity is invariant under translations and dilations in the target. Specifically, let $u\in W^{2,2}(A(e^{r_{1}},e^{r_{2}}),\mathcal{N})$ be a $\nu$-almost biharmonic map. If we consider $\mathcal{N}$ embedded in some Euclidean space $\mathbb{R}^{k}$, then the map $w\in W^{2,2}(A(e^{r_{1}},e^{r_{2}}),\frac{\mathcal{N}-a}{\alpha})$ defined by 
        \begin{equation*}
            w := \frac{u-a}{\alpha}
        \end{equation*}
        is also a $\nu$-almost biharmonic map, for any scale $\alpha \in \mathbb{R}^{+}$ and translation vector $a \in \mathbb{R}^{k}$.
        
        \item The property of $\nu$-almost biharmonicity is invariant under dilations in the domain. Specifically, let $u\in W^{2,2}(A(e^{r_{1}},e^{r_{2}}),\mathcal{N})$ be a $\nu$-almost biharmonic map. If we define the dilated map $u_{\lambda}(y) := u(\frac{y}{\lambda})$ for $\lambda > 0$, then $u_{\lambda}\in W^{2,2}(A(\lambda e^{r_{1}}, \lambda e^{r_{2}}),\mathcal{N})$ is also a $\nu$-almost biharmonic map.
        
        \item If $u\in W^{2,2}(A(e^{r_{1}},e^{r_{2}}),\mathcal{N})$ is $\nu$-almost biharmonic, then $u$ is trivially also $\tilde{\nu}$-almost biharmonic for any $\tilde{\nu} \geq \nu$. 
    \end{itemize} 
\end{proposition}

\begin{proof}
    The proof follows trivially from the scaling properties of the biharmonic energy and the definitions.
\end{proof}

Throughout this section, we consider the energy threshold $\epsilon_{2}$ given by Proposition \ref{pb} and let $p, q \geq 0$ be constants such that $p+q \leq 2$. Moreover, for the subsequent results in this section, we impose the assumption that the maps $u$ under consideration are globally defined on $\mathbb{R}^4$ and satisfy the uniform energy bound:
\begin{equation}
\label{c0unf}
    \int_{\mathbb{R}^4} \big( |\nabla^2 u|^2 + |\nabla u|^4 \big) dx \leq C_{0} < \infty\,.
\end{equation}

\begin{lemma}(Non-radial energy comparison of fixed height)
\label{pbfh-non-radial}
    Given $\delta >0$, there exists $\mu = \mu(\delta) >0$ such that if $u \in W^{2,2}(A(e^{-3m_0 -\kappa}, e^{3m_0-\kappa}), \mathbb{S}^n)$, where $m_0$ is given by Proposition \ref{pbc} and $\kappa>0$ is arbitrary, is a $\mu$-almost biharmonic map with 
    \begin{align*}
        \int_{A(e^{-3m_0 -\kappa},e^{3m_0-\kappa})}|\Delta u|^{2}dx \leq \epsilon_{2}\,,
    \end{align*}
    then, for any $p, q \geq 0$ such that $p+q \leq 2$ and $q\geq 1$, we have
    \begin{align*}
       & \int_{-m_0 -\kappa}^{m_0 -\kappa}\int_{\mathbb{S}^{3}} | \partial^{p}_{t}\nabla^{q}_{\mathbb{S}^3}\T{u}|^{2}dv_{\mathbb{S}^{3}}dt\\
        \leq &\delta \bigg( \int_{-3m_0 -\kappa}^{3m_0 -\kappa}\int_{\mathbb{S}^3} \Big( |\nabla^2_{\mathbb{S}^{3}} \T{u}|^{2} + |\partial_{t}\T{u}|^{2} + |\partial^{2}_{t}\T{u}|^{2} + |\nabla_{\mathbb{S}^{3}}\T{u}|^{2} + |\partial_{t}\nabla_{\mathbb{S}^{3}}\T{u}|^{2} \Big) dv_{\mathbb{S}^{3}}dt \bigg)\,.
        \end{align*}
\end{lemma}

\begin{proof}
Without loss of generality, we may assume $\kappa=0$. We proceed by contradiction. Suppose the lemma is false. Then there exists a $\delta>0$ and a sequence $u_{j}\in W^{2,2}(A(e^{-3m_0},e^{3m_0}),\mathbb{S}^n)$ of $1/j$-almost biharmonic maps such that:
    \begin{align}
    \label{smallenergyfixedcylinder}
        \int_{A(e^{-3m_0},e^{3m_0})}|\Delta u_{j}|^{2}dx \leq \epsilon_{2}\,, \quad \text{and} \quad \int_{\mathbb{R}^4} \big(|\nabla^{2}u_{j}|^{2}+|\nabla u_{j}|^{4}\big)dx \leq C_{0}\,,
    \end{align}
    where the uniform bound $C_0$ is inherited from \eqref{c0unf}, yet there holds:
    \begin{align}
    \label{im} 
        &\int_{-m_0}^{m_0}\int_{\mathbb{S}^{3}} | \partial^{p}_{t}\nabla^{q}_{\mathbb{S}^3}\T{u}_{j}|^{2} dv_{\mathbb{S}^3} dt \\
        > & \,\delta \bigg( \int_{-3m_0}^{3m_0}\int_{\mathbb{S}^3} \Big(|\nabla^2_{\mathbb{S}^{3}} \T{u}_{j}|^{2} + \dots + |\partial_{t}\nabla_{\mathbb{S}^{3}}\T{u}_{j}|^{2}\Big) dv_{\mathbb{S}^3} dt \bigg). \notag
    \end{align}
    
From \eqref{smallenergyfixedcylinder} and the fact that the target $\mathbb{S}^n$ is compact, the sequence $u_{j}$ is bounded in $W^{2,2}(A(e^{-3m_0},e^{3m_0}), \mathbb{R}^{n+1})$. By Rellich-Kondrachov compactness theorem, a subsequence (still denoted $u_j$) converges weakly in $W^{2,2}$ and strongly in $L^{2}$ to a limit map $u \in W^{2,2}(A(e^{-3m_0},e^{3m_0}),\mathbb{S}^n)$. Lower semicontinuity ensures $u$ satisfies the small energy bound $\epsilon_2$ and the uniform bound $C_0$.

    For any $x \in \text{int}(A(e^{-3m_0},e^{3m_0}))$, let $B_{r_{x}}(x) \subset A(e^{-3m_0},e^{3m_0})$. Because $u_{j}$ is $1/j$-almost biharmonic, there exists a sequence of $\mathcal{E}$-minimizing extrinsic biharmonic maps $v^{x}_{j}\in W^{2,2}(\frac{1}{8}B_{r_{x}}(x),\mathbb{S}^n)$ sharing identical Dirichlet and Neumann boundary data with $u_j$. Using Proposition \ref{2.12'} (with $a= e^{-3m_0}, b= e^{3m_0}$), we have
    \begin{equation*}
        \int_{\frac{1}{8}B_{r_{x}}(x)} |\Delta u_{j}-\Delta v^{x}_{j}|^{2}dx \leq \frac{11 C_0}{2j}\,.
    \end{equation*}
    Because $(u_{j}-v^{x}_{j}) \in W^{2,2}_0(\frac{1}{8}B_{r_{x}}(x))$, standard $L^2$-estimates for the Laplacian (see, e.g., Evans \cite[Section 6.3]{Evans}), combined with the Poincaré inequality, yield:
    \begin{equation}
    \label{boundujvxj}
        \norm{u_{j}-v^{x}_{j}}^2_{W^{2,2}(\frac{1}{8}B_{r_{x}}(x))} \leq C_P \int_{\frac{1}{8}B_{r_{x}}(x)}|\Delta u_{j}-\Delta v^{x}_{j}|^{2}dx \leq \frac{11 C_P C_0}{2j}\,,
    \end{equation}
    for some universal constant $C_P>0$. Thus, $u_{j}$ converges strongly to $v^{x}_{j}$ in $W^{2,2}(\frac{1}{8}B_{r_{x}}(x))$. 

    Because $v^x_j$ is $\mathcal{E}$-minimizing and $u_j$ is a valid competitor sharing the same boundary conditions on $\partial(\frac{1}{8}B_{r_{x}}(x))$, we have
    \begin{align*}
        \int_{\frac{1}{8}B_{r_{x}}(x)}|\Delta v_{j}^x|^2 dx \leq \int_{\frac{1}{8}B_{r_{x}}(x)}|\Delta u_{j}|^2 dx \leq \int_{A(e^{-3m_0},e^{3m_0})}|\Delta u_{j}|^2 dx < \epsilon_2\,.
    \end{align*}
    
    Since $\epsilon_{2}<\epsilon_{LR}$, the $\epsilon$-regularity Theorem \ref{ELR} ensures that $v_j^x$ converges strongly in $C^2 \cap W^{2,2}(\frac{1}{16}B_{r_{x}}(x))$ to a smooth extrinsic biharmonic map $v_x$. Uniqueness of weak limits forces $u = v_x$ in $\frac{1}{16}B_{r_{x}}(x)$, proving $u$ is biharmonic in $\frac{1}{16}B_{r_{x}}(x)$. By standard exhaustion, $u_j \to u$ strongly in $W^{2,2}$ on any compact subset $K \subset A(e^{-3m_0},e^{3m_0})$.

\textbf{Case 1:} If the limit cylindrical energy is positive, i.e., let $$\limsup_{j\to\infty} T(u_{j}|_{[-3m_0,3m_0]}) = E_0 > 0,$$ where $T(u|_{[-3m_0,3m_0]})$ is the total cylindrical energy on the right-hand side of \eqref{eqn:radial-com} as before, the strong local convergence ensures $\T{u}$ is non-constant. Applying Proposition \ref{pbc} to the biharmonic limit $u$ yields:
    \begin{align*}
        \int_{-m_0}^{m_0}\int_{\mathbb{S}^{3}} | \partial^{p}_{t}\nabla^{q}_{\mathbb{S}^3}\T{u}|^{2} < &\delta \bigg( \int_{-3m_0}^{3m_0}\int_{\mathbb{S}^{3}} \Big(|\nabla^{2}_{\mathbb{S}^{3}} \T{u}|^{2} + \dots + |\partial_{t}\nabla_{\mathbb{S}^{3}}\T{u}|^{2}\Big) \bigg).
    \end{align*}
Taking the $\liminf_{j \to \infty}$ of the contradiction hypothesis \eqref{im} yields the reversed inequality:
   \begin{align*}
        \int_{-m_0}^{m_0}\int_{\mathbb{S}^{3}} | \partial^{p}_{t}\nabla^{q}_{\mathbb{S}^3}\T{u}|^{2} \geq &\delta \bigg( \int_{-3m_0}^{3m_0}\int_{\mathbb{S}^{3}} \Big(|\nabla^{2}_{\mathbb{S}^{3}} \T{u}|^{2} + \dots + |\partial_{t}\nabla_{\mathbb{S}^{3}}\T{u}|^{2}\Big) \bigg).
    \end{align*}
 which is an immediate contradiction.
    
\textbf{Case 2:}  Suppose instead the total cylindrical energy vanishes: $$\limsup_{j\to\infty} T(u_{j}|_{[-3m_0,3m_0]}) = 0.$$By Remark \ref{foralspcoorcor}, this forces $\limsup_{j \to \infty} \int_{A(e^{-3m_0},e^{3m_0})} (|\nabla^2 u_j|^2+|\nabla u_j|^2)dx = 0$. Thus, $u_j$ converges strongly to a constant point $q \in \mathbb{S}^n$, and$$d_j := [T(u_{j}|_{[-3m_0,3m_0]})]^{1/2}$$ approaches $0$.

    To perform a geometric blow-up argument, we anchor each map $u_j$ to a base point $x_j \in \text{int}(A(e^{-3m_0},e^{3m_0}))$ whose deviation from the spatial average $\av{u_j}$ is uniformly controlled. The existence of such a point is a direct consequence of the Poincaré inequality. Indeed, if the pointwise deviation satisfied $|\av{u_j} - u_j(x)|^2 > C^2\|\nabla u_j\|_{L^2}^2$ everywhere in the domain, integrating this bound over $A(e^{-3m_0}, e^{3m_0})$ would violate the Poincaré inequality for any chosen constant $C > C_{PI}/\sqrt{|A(e^{-3m_0}, e^{3m_0})|}$, where $C_{PI}$ is the standard Poincaré constant. Hence, we can fix a point $x_j$ satisfying $|\av{u_j} - u_j(x_j)| \leq C\|\nabla u_j\|_{L^2(A(e^{-3m_0},e^{3m_0}))}$. While the constant $C$ depends on the cylinder length $m_0$, this dependence is inconsequential for the subsequent compactness argument, as $m_0$ remains fixed while $j \to \infty$.

Using this base point $x_j$ and the scaling factor $d_j$, by Remark \ref{foralspcoorcor} we have
    \begin{equation}
    \label{ceod1}
        \frac{1}{d_j^2} \int_{A(e^{-3m_0},e^{3m_0})} \big| \av{u_j} - u_j(x_j) \big|^2 dx \leq e^{6m_0} |A(e^{-3m_0}, e^{3m_0})| C^2\,,
    \end{equation}
    and simultaneously, by the standard Poincaré inequality:
    \begin{equation}
    \label{ceod2}
        \frac{1}{d_j^2} \int_{A(e^{-3m_0},e^{3m_0})} |u_j - \av{u_j}|^2 dx \leq e^{6m_0} C_{PI}^2\,.
    \end{equation}
    
 We now blow up the sequence by defining $w_j : A(e^{-3m_0},e^{3m_0}) \to M_j$ as:
    \begin{equation}
    \label{defwj}
        w_j := \frac{u_j - u_j(x_j)}{k d_j}\,, \quad \text{where} \quad M_j := \frac{\mathbb{S}^n - u_j(x_j)}{k d_j}\,.
    \end{equation}
    for some $k>0$. By construction, the total cylindrical energy is $T(w_j|_{[-3m_0,3m_0]}) = 1/k^2$. Using Remark \ref{foralspcoorcor} and choosing $k$ sufficiently large guarantee the local energies satisfy $\int |\nabla^2 w_j|^2 dx < \epsilon_2/2$ and $\int |\nabla w_j|^4 dx < \epsilon_2/2$. Using \eqref{ceod1} and \eqref{ceod2}, the $L^2$ norm of $w_j$ is uniformly bounded, establishing $w_j$ as a bounded sequence in $W^{2,2}(A(e^{-3m_0},e^{3m_0}), \mathbb{R}^{n+1})$.

    For any finite collection of disjoint closed balls $\mathcal{B}\subset A(e^{-3m_0},e^{3m_0})$, because $u_j$ is $1/j$-almost biharmonic, let $v_j$ be the associated local minimizers on $\frac{1}{8}\mathcal{B}$. The rescaled minimizers $g_j := \frac{v_j - u_j(x_j)}{k d_j} : \frac{1}{8}\mathcal{B} \to M_j$ corresponding to $w_j$ preserve the boundary conditions and remain energy minimizing. Now using the definition of $1/j$-almost biharmonicity of $u_j$, we estimate
    \begin{equation*}
        \int_{\frac{1}{8}\mathcal{B}} |\Delta w_{j}-\Delta g_{j}|^{2}dx \leq \frac{1}{k^2 d_j^2} \left( \frac{d_j^2}{2j} \right) = \frac{1}{2j} \left( \frac{1}{k^2} \right) = \frac{1}{2j} T(w_j|_{[-3m_0,3m_0]})\,.
    \end{equation*}
    Thus, $w_j$ is a $1/j$-almost biharmonic map into $M_j$. It converges weakly (and strongly on compact subdomains) to a limit map $w \in W^{2,2}(A(e^{-3m_0},e^{3m_0}), \mathbb{R}^{n+1})$, by the same argument above extracting the limit biharmonic map $u$ on $A(e^{-3m_0},e^{3m_0})$.

    As $j \to \infty$, $u_j(x_j) \to q \in \mathbb{S}^n$. To prove that the limit map $w$ takes values in the tangent space $T_q \mathbb{S}^n$, we introduce a smooth local defining function $F: \mathbb{R}^{n+1} \to \mathbb{R}$ for the sphere near $q$ (for example, $F(y) = |y|^2 - 1$). By definition, the sphere is the level set $F^{-1}(0)$, and the kernel of its differential $dF_q$ exactly characterizes the tangent space: $v \in T_q \mathbb{S}^n \iff dF_q(v) = 0$.

    Because $u_j(x)$ and $u_j(x_j)$ both lie on the sphere, we trivially have $F(u_j(x)) = F(u_j(x_j)) = 0$. Taylor expanding $F$ around $u_j(x_j)$ yields:
    \begin{equation*}
        0 = F(u_j(x)) - F(u_j(x_j)) = dF_{u_j(x_j)}\big(u_j(x) - u_j(x_j)\big) + O\big(|u_j(x) - u_j(x_j)|^2\big)\,.
    \end{equation*}
    Dividing this equation by the scaling factor $k d_j$ gives:
    \begin{equation*}
        0 = dF_{u_j(x_j)}(w_j(x)) + k d_j \cdot O(|w_j(x)|^2)\,.
    \end{equation*}
    As $j \to \infty$, we have $d_j \to 0$, $u_j(x_j) \to q$, and $w_j(x) \to w(x)$ almost everywhere. The equation smoothly passes to the limit, leaving exactly $dF_q(w(x)) = 0$. Therefore, $w(x)$ lies in the flat tangent space $T_q \mathbb{S}^n \cong \mathbb{R}^n$.

Because $g_j$ is an extrinsic biharmonic map into $M_j$, it satisfies the weak Euler-Lagrange equation for any test function $\zeta \in C_c^\infty$:
    \begin{equation*}
        \int \Delta g_j \cdot \Delta \big( P^{M_j}(g_j)\zeta \big) dx = 0\,.
    \end{equation*}
    Because $M_j$ is generated by a uniform scaling and translation of $\mathbb{S}^n$, the orthogonal projections onto the respective tangent spaces coincide: $P^{M_j}(g_j) \equiv P^{\mathbb{S}^n}(v_j)$. Substituting this geometric identity yields:
    \begin{equation*}
        \int \Delta g_j \cdot \Delta \big( P^{\mathbb{S}^n}(v_j)\zeta \big) dx = 0\,.
    \end{equation*}
    Since $g_j \to w$ and $v_j \to q$ strongly in local $W^{2,2}$ topology, we can apply Proposition \ref{dctc} to pass the weak formulation to the limit:
    \begin{equation*}
        \int \Delta w \cdot \Delta \big( P^{\mathbb{S}^n}(q)\zeta \big) dx = 0\,.
    \end{equation*}
    As established, the limit map $w$ takes values in the flat tangent space $T_q\mathbb{S}^n \cong \mathbb{R}^n$. Therefore, the constant projection matrix $P^{\mathbb{S}^n}(q)$ acts as the identity projection on the image of $w$, confirming that $w$ is a biharmonic function ($\Delta^2 w = 0$).

Because the contradiction hypothesis \eqref{im} for $u_j$ is quadratic in the derivatives of the map, the scaling $w_j = \frac{1}{k d_j}(u_j - u_j(x_j))$ factors out from every term as $\frac{1}{k^2 d_j^2}$. Thus, multiplying the inequality \eqref{im} by $\frac{1}{k^2 d_j^2}$ ensures the rescaled map $w_j$ satisfies the same relation:
    \begin{align*}
        \text{LHS}(w_j) > \delta T(w_j|_{[-3m_0,3m_0]})  = \frac{\delta}{k^2}.
    \end{align*}
    Taking the strong limit $w_j \to w$, we obtain:
    \begin{equation}\label{eqn:lower-bdd}
        \text{LHS}(w) \geq \frac{\delta}{k^2}.
     \end{equation} 
    Because $\delta/k^2 > 0$, the limit map $w$ is non-trivial. 

    However, because $w$ is a vector-valued biharmonic function into $\mathbb{R}^n$, the energy comparison properties (Proposition \ref{pbc}) apply to $w$ independently of its energy upper bound (see Remarks \ref{naptrk2} and \ref{naptrk3}), which yields:
    \begin{align*}
        \text{LHS}(w) < \delta T(w|_{[-3m_0,3m_0]})   \leq \frac{\delta}{k^2}.
    \end{align*}
    This contradicts \eqref{eqn:lower-bdd}, completing the proof.
\end{proof}

Now, we extend the previous lemma to cylinders of arbitrary length. Recall that the parameter $m$ is dictated by Proposition \ref{pbc}, $\epsilon_{2}$ is given by Proposition \ref{pb}, and we have the uniform energy bound \eqref{c0unf}.

\begin{theorem}(Non-radial energy comparison of non-fixed height)
\label{pbnfh}
    Given $\delta >0$, let $m_0=m_0(\delta)$ and $\mu=\mu(\delta)$ be as in Proposition \ref{pbc} and Lemma \ref{pbfh-non-radial} respectively. Then for any positive integer $l$ and any $\nu>0$, if $u \in W^{2,2}(A(e^{-(l+3)m_0},e^{3m_0}), \mathbb{S}^{n})$ is a $\nu$-almost biharmonic map satisfying the small energy bound 
    \begin{equation*}
        \int_{A(e^{-(l+3)m_0},e^{3m_0})}|\Delta u|^{2}dx \leq \epsilon_{2}\,,
    \end{equation*}
    then for any $p, q\geq 0$ such that $p+q \leq 2$ and $q\geq 1$, we have the energy estimate:
    \begin{align*}
       & \int_{-lm_0}^{0}\int_{\mathbb{S}^{3}} |\partial^{p}_{t}\nabla^{q}_{\mathbb{S}^{3}}\T{u}|^{2}dv_{\mathbb{S}^{3}} dt\\
        \leq &\left(\frac{6\nu}{\mu} + 6\delta\right)  \bigg( \int_{-(l+3)m_0}^{3m_0}\int_{\mathbb{S}^3} \Big( |\nabla^{2}_{\mathbb{S}^{3}} \T{u}|^{2}+|\partial_{t}\T{u}|^{2}+|\partial^{2}_{t}\T{u}|^{2}+|\nabla_{\mathbb{S}^{3}}\T{u}|^{2}+|\partial_{t}\nabla_{\mathbb{S}^{3}}\T{u}|^{2} \Big) dv_{\mathbb{S}^{3}} dt\bigg).
    \end{align*}
\end{theorem}
\begin{remark}
    \label{dilatremark}
    By the scaling invariance of the bi-energy in four dimensions (which corresponds to translation invariance $t \mapsto t+Z$ in the cylindrical domain), we have that for any $Z\in \R$ fixed, if $u \in W^{2,2}(A(e^{-(l+3)m_0+Z},e^{3m_0+Z}), \mathbb{S}^{n})$ is a $\nu$-almost biharmonic map satisfying the small energy bound 
    \begin{equation*}
        \int_{A(e^{-(l+3)m_0+Z},e^{3m_0+Z})}|\Delta u|^{2}dx \leq \epsilon_{2}\,,
    \end{equation*}
    then for any $p, q\geq 0$ such that $p+q \leq 2$ and $q\geq 1$, we have the energy estimate:
    \begin{align*}
       & \int_{-lm_0+Z}^{Z}\int_{\mathbb{S}^{3}} |\partial^{p}_{t}\nabla^{q}_{\mathbb{S}^{3}}\T{u}|^{2}dv_{\mathbb{S}^{3}} dt\\
        \leq &\left(\frac{6\nu}{\mu} + 6\delta\right) \bigg( \int_{-(l+3)m_0+Z}^{3m_0+Z}\int_{\mathbb{S}^3} \Big( |\nabla^{2}_{\mathbb{S}^{3}} \T{u}|^{2}+|\partial_{t}\T{u}|^{2}+|\partial^{2}_{t}\T{u}|^{2}+|\nabla_{\mathbb{S}^{3}}\T{u}|^{2}+|\partial_{t}\nabla_{\mathbb{S}^{3}}\T{u}|^{2} \Big) dv_{\mathbb{S}^{3}} dt\bigg).
    \end{align*}  
\end{remark}
\begin{proof}
    For each integer $i=-(l+3), -(l+2), \dots, 2$, we define the subcylinder of fixed height $m_0$ by 
    \begin{equation*}
        C^{i} := [im_0, (i+1)m_0] \times \mathbb{S}^3\,.
    \end{equation*}
    The union of these $C^{i}$'s partitions the total cylinder $[-(l+3)m_0, 3m_0] \times \mathbb{S}^3$ into essentially disjoint blocks. Since the total height is $3m_0 - (-(l+3)m_0) = (l+6)m_0$, there are exactly $l+6$ such blocks. 
    
    For each integer $j=0, 1, \dots, l$, we define the larger overlapping cylinders of height $6m_0$:
    \begin{equation*}
        C(j) := [-(j+3)m_0, (3-j)m_0] \times \mathbb{S}^3\,.
    \end{equation*}
    Notice that each block $C^{i}$ of height $m_0$ is contained in at most six different $C(j)$ cylinders (indeed, the inclusion $C^i \subset C(j)$ requires $-(j+3) \leq i$ and $i+1 \leq 3-j$, which restricts to $-i-3 \leq j \leq 2-i$, allowing at most 6 consecutive values for $j$).

    Let $\mu$ be the threshold given by Lemma \ref{pbfh-non-radial}. Following the strategy of Colding-Minicozzi \cite{CM08}, we say that a cylinder $C(j)$ is \textbf{good} if the restriction of $u$ to the corresponding annulus $A(e^{-(j+3)m_0}, e^{(3-j)m_0})$ is $\mu$-almost biharmonic. Otherwise, we say $C(j)$ is \textbf{bad}.

    On each good $C(j)$, we may directly apply the shifted Lemma \ref{pbfh-non-radial} (with $\kappa = jm_0$). 
    Letting $T(u|_{I})$ denote the total cylindrical energy over an interval $I$, we obtain:
    \begin{equation*}
        \int_{-jm_0-m_0}^{-jm_0+m_0}\int_{\mathbb{S}^{3}}|\partial^{p}_{t}\nabla^{q}_{\mathbb{S}^{3}}\T{u}|^{2}dv_{\mathbb{S}^{3}}dt \leq \delta T(u|_{C(j)}) .
    \end{equation*}
    Summing this inequality over all good indices $j$, and exploiting the bounded overlap of the cylinders by partitioning $T(u|_{C(j)})$ into its constituent blocks $C^i$:
    \begin{align}
    \label{goodcylene} 
        & \sum_{j \text{ good}} \int_{-jm_0-m_0}^{-jm_0+m_0}\int_{\mathbb{S}^{3}}|\partial^{p}_{t}\nabla^{q}_{\mathbb{S}^{3}}\T{u}|^{2}dv_{\mathbb{S}^{3}}dt \leq \delta \sum_{j \text{ good}} T(u|_{C(j)}) \notag\\
        &= \delta \sum_{j \text{ good}} \bigg( \sum_{i} T(u|_{C(j)\cap C^{i}}) \bigg) \notag\\
        &\leq \delta \sum_{i} \bigg( \sum_{j \text{ good}} T(u|_{C(j)\cap C^{i}}) \bigg) .
    \end{align}
    Because any given block $C^{i}$ is contained in at most 6 different $C(j)$ cylinders, the inner sum duplicates the energy of $C^i$ at most 6 times. Thus:
    \begin{align}
        \label{goodcyboundfinal} 
        \sum_{j \text{ good}} \int_{-jm_0-m_0}^{-jm_0+m_0}\int_{\mathbb{S}^{3}}|\partial^{p}_{t}\nabla^{q}_{\mathbb{S}^{3}}\T{u}|^{2}dv_{\mathbb{S}^{3}}dt &\leq 6\delta T(u|_{[-(l+3)m_0,3m_0]}).
    \end{align}

    Next we claim that the total energy on the bad cylinders is bounded globally:
    \begin{equation*}
        \sum_{j \text{ bad}} T(u|_{C(j)}) \leq \frac{6\nu}{\mu} T(u|_{[-(l+3)m_0,3m_0]})\,.
    \end{equation*}
    If $C(j)$ is bad, $u$ is not $\mu$-almost biharmonic on that annulus. By negating Definition \ref{mualm}, there must exist a finite collection of disjoint closed balls $\beta_{j}$ inside the annulus such that for any $\mathcal{E}$-minimizing extrinsic biharmonic map $v: \frac{1}{8}\beta_{j} \to \mathbb{S}^n$ matching the boundary data $u-v = 0$ and $\frac{\partial u}{\partial \bm{n}} - \frac{\partial v}{\partial \bm{n}} = 0$ on $\partial(\frac{1}{8}\beta_{j})$, we have
    \begin{equation}
    \label{conbadcy}
        \int_{\frac{1}{8}\beta_{j}} |\Delta u-\Delta v|^{2}dx \geq a_{j} > \frac{\mu}{2} T(u|_{C(j)})
    \end{equation}
    for some $a_j > 0$. 
    
    Notice that two cylinders $C(j)$ and $C(k)$ intersect if and only if their centers are closer than their height $6m_0$, meaning $|j-k| \le 5$. Therefore, we can partition the indices of the bad cylinders into $6$ subcollections $\Gamma_{1}, \dots, \Gamma_{6}$ (e.g., based on $j \pmod 6$) such that the cylinders within any single subcollection are pairwise disjoint in the domain. 
    
    By the pigeonhole principle, at least one of these collections, say $\Gamma$, must satisfy
    \begin{equation}
    \label{aj}
        \sum_{j\in \Gamma} a_{j} \geq \frac{1}{6} \sum_{j \text{ bad}} a_{j} > \frac{\mu}{12}\sum_{j \text{ bad}} T(u|_{C(j)})\,.
    \end{equation}
        
    Because the cylinders within $\Gamma$ are disjoint, the union $\bigcup_{j\in \Gamma} \beta_{j}$ forms a collection of disjoint closed balls in the total annulus $A(e^{-(l+3)m_0},e^{3m_0})$. Since $u$ is assumed to be $\nu$-almost biharmonic on $A(e^{-(l+3)m_0},e^{3m_0})$, there exists an $\mathcal{E}$-minimizer $v$ defined on $\bigcup_{j\in \Gamma} \frac{1}{8}\beta_{j}$ matching the boundary data such that:
    \begin{equation*}
        \int_{\bigcup_{j\in \Gamma} \frac{1}{8}\beta_{j}} |\Delta u-\Delta v|^{2}dx \leq \frac{\nu}{2} T(u|_{[-(l+3)m_0,3m_0]})\,.
    \end{equation*}
    However, splitting the integral over the disjoint sub-balls and applying \eqref{conbadcy} and \eqref{aj} yields:
    \begin{equation*}
        \int_{\bigcup_{j\in \Gamma} \frac{1}{8}\beta_{j}} |\Delta u-\Delta v|^{2}dx = \sum_{j\in \Gamma} \int_{\frac{1}{8}\beta_{j}} |\Delta u-\Delta v|^{2}dx \geq \sum_{j\in \Gamma} a_{j} > \frac{\mu}{12}\sum_{j \text{ bad}} T(u|_{C(j)})\,.
    \end{equation*}
    Combining these inequalities bounds the total energy on the bad cylinders:
    \begin{equation}
    \label{badcylbound}
        \sum_{j \text{ bad}} T(u|_{C(j)}) < \frac{6\nu}{\mu} T(u|_{[-(l+3)m_0,3m_0]})\,.
    \end{equation}
    Consequently, we have:
    \begin{equation*}
        \sum_{j \text{ bad}} \int_{-jm_0-m_0}^{-jm_0+m_0}\int_{\mathbb{S}^{3}} |\partial^{p}_{t}\nabla^{q}_{\mathbb{S}^{3}}\T{u}|^{2}dv_{\mathbb{S}^{3}}dt \leq \sum_{j \text{ bad}} T(u|_{C(j)}) \leq \frac{6\nu}{\mu} T(u|_{[-(l+3)m_0,3m_0]})\,.
    \end{equation*}

    Now note that the interval $[-lm_0,0]$ is covered by the union of the center subcylinders: $[-lm_0,0] \subset \bigcup_{j=0}^{l} [-jm_0-m_0, -jm_0+m_0]$. 
    Summing the estimates from the good cylinders \eqref{goodcyboundfinal} and the bad cylinders \eqref{badcylbound}, we deduce:
    \begin{align*}
        \int_{-lm_0}^{0}\int_{\mathbb{S}^{3}} |\partial^{p}_{t}\nabla^{q}_{\mathbb{S}^{3}}\T{u}|^{2}dv_{\mathbb{S}^{3}}dt &\leq \sum_{j=0}^{l} \int_{-jm_0-m_0}^{-jm_0+m_0}\int_{\mathbb{S}^{3}} |\partial^{p}_{t}\nabla^{q}_{\mathbb{S}^{3}}\T{u}|^{2}dv_{\mathbb{S}^{3}}dt \\
        &\leq \left(\frac{6\nu}{\mu} + 6\delta\right) T(u|_{[-(l+3)m_0,3m_0]}) .
    \end{align*}
This completes the proof.
\end{proof}

An immediate consequence of Theorem \ref{pbnfh} is the vanishing non-radial energy on the arbitrarily long cylinders during the blow-up process.
\begin{corollary}[Vanishing non-radial energy on cylinders of arbitrary height]
\label{cor:angular-no-neck}
For each $k\in \mathbb{N}$, let $d_k<a_k$, $m_k\geq1$ and $m_k\to\infty$ as $k\to \infty$. Set
$$
 I_k=[d_k,a_k],\qquad
 J_k=[d_k-m_k,a_k+m_k],\qquad
 \widetilde D_k=[d_k-2m_k,a_k+2m_k],
$$
and define the Euclidean annuli
\begin{align*}
 D_k&:=B_{e^{a_k+2m_k}}(y_k)
       \setminus\overline{B_{e^{d_k-2m_k}}(y_k)},\\
 A_k&:=B_{e^{a_k}}(y_k)
       \setminus\overline{B_{e^{d_k}}(y_k)}\,,
\end{align*}
where $y_k \in \mathbb{R}^4$ is their common Euclidean center, and
$\widetilde D_k\times\mathbb S^3$ and $I_k\times\mathbb S^3$
are the cylinders corresponding to $D_k$ and $A_k$, respectively,
under $x=y_k+e^t\theta$.

Let $w_k\in W^{2,2}_{\mathrm{loc}}(\mathbb R^4,\mathbb S^n)$
satisfy the global energy bound \eqref{c0unf} uniformly in $k$:
$$
 \int_{\mathbb R^4}
 \bigl(|\nabla^2w_k|^2+|\nabla w_k|^4\bigr)\,dx\leq C_0.
$$
Suppose $w_k$ is $\nu_k$-almost biharmonic on $D_k$ in the sense
of Definition~\ref{mualm}, where $\nu_k\to0$, and
$$
 \int_{D_k}|\Delta w_k|^2\,dx\leq\epsilon_2\,,
$$
where $\epsilon_2$ is given by Proposition \ref{pb}. Then
\begin{align}\label{eq:angular-vanishing}
 A(w_k^{y_k}|_{J_k})
 =\int_{J_k\times\mathbb S^3}
 \bigl(&|\nabla_{\mathbb S^3}^2w_k^{y_k}|^2
       +|\nabla_{\mathbb S^3}w_k^{y_k}|^2\notag\\
       &+|\nabla_{\mathbb S^3}\partial_tw_k^{y_k}|^2\bigr)
       \,dv_{\mathbb S^3}\,dt
 \longrightarrow0.
\end{align}
where $w_k^{y_k}(t,\theta):=w_k(y_k+e^t\theta).$
\end{corollary}

\begin{proof}
  Translate the Euclidean coordinates by $y_k$ we may assume $y_k=0$. Fix any $\delta>0$ and the corresponding $m_0=m_0(\delta)$ and $\mu=\mu(\delta)$ as in Theorem \ref{pbnfh}. For sufficiently large $k$, we have $m_k\geq 4m_0$. By Remark \ref{dilatremark}, choosing $Z= a_k+m_k$ and $l=\lceil \frac{a_k-d_k+2m_k}{m_0} \rceil$ so that $J_k \subset [-lm_0+Z, Z]$ and $[-(l+3)m_0+Z, 3m_0+Z]\subset \widetilde D_k$, we have
    $$
    \int_{J_k\times\mathbb S^3}
 \left(|\nabla_{\mathbb S^3}^2 w_k|^2+|\nabla_{\mathbb S^3}w_k|^2
 +|\nabla_{\mathbb S^3}\partial_t w_k|^2\right)dv_{\mathbb{S}^{3}} dt
   \leq C \left(\frac{6\nu_k}{\mu} + 6\delta\right) C_0\,.$$
where use Proposition \ref{2.12'} in the last inequality. Taking the upper limit in $k$ and then letting $\delta\downarrow0$ complete the proof.
\end{proof}

\subsection{Radial energy comparison property for almost biharmonic maps}
Colding and Minicozzi's min-max construction of harmonic $\mathbb S^2$ \cite{CM08} relies on a comparison between energy and area (or the \textit{almost-conformality} near maximal slices), which define the same geometric invariant (the width), to rule out energy loss in neck regions and establish energy identity during the blow-up process. However, an analogous comparison is not available in our current biharmonic setting. If we follow the strategy of the previous subsection and apply Proposition~\ref{pbr} on cylinders of fixed length to get a radial energy comparison, the resulting estimate may not suffice to prove that no radial energy is lost in the neck region. Indeed, the error term
$\|\Delta u\|_{L^{2}(B_{bottom}\cup B_{top})}^{2}$ in
\eqref{eqn:radial-com} arises from the estimate of the Pohozaev constant $H_0$ in \eqref{H_bound_local}. Although this error tends to zero along the blow-up sequence, applying the comparison repeatedly on a cylinder of length $L$ introduces a factor of order $L/m$, where $m$ is the fixed length scale in Proposition~\ref{pbr}. Without a quantitative relation between the decay of the error and the growth of $L$, the resulting bound need not tend to zero. Thus this argument alone does not exclude energy loss on expanding neck regions. Instead, we use the following weak Pohozaev distribution \eqref{eq:radstress-weak-H} and its integrated error to compare the radial energy with the non-radial energy, serving as a natural substitute for the almost-conformality condition in the harmonic setting.

\subsubsection{Weak Pohozaev distribution and integrated radial error}
Throughout this subsection, let $u\in W^{2,2}_{\mathrm{loc}}(\mathbb R^4,\mathbb S^n)$ satisfy \eqref{c0unf}. For $\varphi\in C_c^\infty(\mathbb R)$, define
\begin{align}
 \langle H_u,\varphi\rangle
 :=\int_{\mathbb R\times\mathbb S^3}
 \biggl(&-\frac32\varphi|\partial^{2}_{t}u|^2
 -\varphi'\langle \partial_{t}u,\partial^{2}_{t}u\rangle
 +\frac12\varphi|\Delta_{\mathbb{S}^{3}}u|^2\notag\\
 &-\varphi|\nabla_{\mathbb{S}^{3}}\partial_{t}u|^2-2\varphi|\partial_{t}u|^2\biggr)dv_{\mathbb{S}^3}dt.
 \label{eq:radstress-weak-H}
\end{align}
Here $u(t,\theta)$ denotes $u(e^t\theta)$. Remark \ref{eqn:eng-bound-localized} makes this well defined. If $u$ is smooth on $\mathbb R^4$, the integration-by-parts in the term containing $\partial^{3}_{t}u$ and using
$\int\varphi\langle \partial_tu, \partial_t^3u\rangle
=-\int\varphi'\langle\partial_tu,\partial_t^2u\rangle-\int\varphi|\partial_t^2u|^2$, show that this is the Pohozaev distribution associated with
\begin{equation}\label{eq:Pohozaev-H-new}
 H_u(t)= \frac{1}{2}\int_{\{t\} \times \mathbb{S}^3} \left( 2\langle\partial_{t}u, \partial^{3}_{t}u\rangle - |\partial^{2}_{t}u|^{2} + |\Delta_{\mathbb{S}^{3}}u|^{2} - 2|\nabla_{\mathbb{S}^{3}}\partial_{t}u|^{2} - 4|\partial_{t}u|^{2} \right) dv_{\mathbb{S}^3}\,.
\end{equation}
which is exactly the Pohozaev function $H_u(t)$ defined in \eqref{eq:Pohozaev-H}. In fact, alternative to \eqref{H_bound_local}, one can prove
\begin{equation}\label{eqn:H_0-est}
    |H_0|\le C T(u|_{[d_k-2,d_k-1]})
\end{equation} 
using this formulation without the small energy assumption \eqref{eqn:small-energy-on-D_k}. To see this, choose a nonnegative smooth function $\varphi$ supported in $(d_k-2,d_k-1)$, with $\int_{\mathbb R} \varphi dt = 1$ and a universal constant $C>0$ s.t. $|\varphi|+|\varphi'| \leq C$. Integrating \eqref{eqn:conv-law} against $\varphi$ and integrating the third derivative once by parts,
gives
\begin{align}\label{eq:weak-Pohozaev}
 \langle H_u,\varphi\rangle=\int_{\mathbb R \times\mathbb S^3}
 \biggl(&-\frac32\varphi|\partial_t^2u|^2
 -\varphi'\langle\partial_tu,\partial_t^2u\rangle
 +\frac12\varphi|\Delta_{\mathbb S^3}u|^2\notag\\
 &-\varphi|\nabla_{\mathbb S^3}\partial_tu|^2
 -2\varphi|\partial_tu|^2\biggr) dv_{\mathbb{S}^3}dt
 =H_0\int_{\mathbb R} \varphi dt = H_0.
\end{align}
Applying the Cauchy-Schwarz inequality, together with $|\Delta_{\mathbb S^3}u|^2\le3|\nabla^2_{\mathbb S^3}u|^2$,
bounds the left hand side by $ C T(u|_{[d_k-2,d_k-1]})$ which is the asserted bound.

For a smooth compactly supported vector field $X$ on $\mathbb R^4$, set
\begin{align}
 \mathcal P(u;X)=\int_{\mathbb R^4}\biggl(
 &-\frac12|\Delta u|^2\operatorname{div}X
 +2\bigl\langle\Delta u,
          \partial_iX^\alpha\partial_{i\alpha}u\bigr\rangle
 \notag\\
 &+\bigl\langle\Delta u,\partial_\alpha u\bigr\rangle
                  \Delta X^\alpha\biggr)\,dx.
 \label{eq:radstress-P-definition}
\end{align}
Here we use the convention that repeated indices are summed. Let $\mathscr A$ consist of all $\chi\in C^\infty(\mathbb R)$ that are constant near $-\infty$, zero near $+\infty$, and satisfy
$$
 \|\chi'\|_\infty+\|\chi''\|_\infty\leq1.
$$
Note that there is no bound on $\|\chi\|_\infty$. For any $\chi \in \mathscr A$ and any $y\in\mathbb R^4$ set
$$
 X_{y,\chi}(x)=\chi(\log|x-y|)(x-y),\qquad X_{y,\chi}(y)=0.
$$
This is a smooth compactly supported vector field through $y$ in $\mathbb R^4$ because it is a constant multiple of $x-y$ near $y$ and vanishes for $|x-y|$ large. A direct calculation gives
\begin{equation}\label{eq:radial-P-Pohozaev}
 \mathcal P(u;X_{y,\chi})=-\langle H_{u^y},\chi'\rangle, \qquad \text{where} \quad u^y(t,\theta)=u(y+e^t\theta).
\end{equation}
To see this, we first verify \eqref{eq:radial-P-Pohozaev} for smooth maps $u \in C_c^\infty(\mathbb R^4,\mathbb R^{n+1})$ and then approximation gives it for maps in $W^{2,2}_{\mathrm{loc}}(\mathbb{R}^4, \mathbb{S}^{n})$ satisfying \eqref{upbne2}. Set $\Psi_s(x)=x+sX(x)$ and
$u_s=u\circ\Psi_s$, we have
$\frac{d}{ds}\big|_{s=0}u_s=X^\alpha\partial_\alpha u$ and hence
$$
 \frac{d}{ds}\Big|_{s=0}\Delta u_s
 =\Delta\bigl(X^\alpha\partial_\alpha u\bigr)
 =X\cdot\nabla\Delta u+2\partial_iX^\alpha\partial_{i\alpha}u
 +\Delta X^\alpha\partial_\alpha u .
$$
Therefore
$$
 \frac{d}{ds}\Big|_{s=0}\frac12\int_{\mathbb R^4}|\Delta u_s|^2dx
 =\int_{\mathbb R^4}\Bigl(\tfrac12X\cdot\nabla|\Delta u|^2
 +2\langle\Delta u,\partial_iX^\alpha\partial_{i\alpha}u\rangle
 +\langle\Delta u,\partial_\alpha u\rangle\Delta X^\alpha\Bigr)dx,
$$
and integration by parts in the first term turns
$\frac12\int X\cdot\nabla|\Delta u|^2$ into
$-\frac12\int|\Delta u|^2\operatorname{div}X$. Thus
$\mathcal P(u;X)=\frac{d}{ds}\big|_{s=0}\frac12\int|\Delta u_s|^2dx$. Note that if $u$ is extrinsic biharmonic on $\mathbb R^4$, then $\mathcal P(u;X)=0$.

Now, after replacing $u$ by $x\mapsto u(y+x)$, without loss of generality we can take $y=0$, and write $t=\log|x|$, $\theta=x/|x|$, $a=\partial_t^2 u$, $b=\partial_t u$,
$c=\Delta_{\mathbb S^3} u$ and $\varphi=\chi'$. For $X(x)=  X_{0,\chi}(x)=\chi(\log|x|)(x) = \chi(t)x$, since
$\Psi_s(x)=(1+s\chi(t))x$ by definition, in cylindrical coordinates $\Psi_s$ is the reparametrization $(t,\theta)\mapsto(t+\log(1+s\chi(t)),\theta)$, whose
$s$-derivative at $s=0$ is $\chi(t)\partial_t$. By Proposition~\ref{foralspcoor},
$\int_{\mathbb R^4}|\Delta v|^2dx=\int_{\mathbb R\times\mathbb S^3}|Lv|^2dv_{\mathbb{S}^3}dt$ with
$L=\partial_t^2+2\partial_t+\Delta_{\mathbb S^3}$, so with $v=u_s$ and
$\dot f:=\chi\,\partial_t u = \frac{d}{ds}\big|_{s=0}u_s$, we have
$$
 \mathcal P(u;X_{0,\chi})
 =\int_{\mathbb R\times\mathbb S^3}\langle L u,L\dot f\rangle dv_{\mathbb{S}^3}dt,
 \qquad
 L\dot f=\chi\,\partial_t(L u)+2\varphi\,a+(\varphi'+2\varphi)\,b .
$$
Expanding
$L u=a+2b+c$ and using $\int\chi\langle L u,\partial_t(L u)\rangle
=\frac12\int\chi\,\partial_t|L u|^2=-\frac12\int\varphi|L u|^2 = -\frac12\int\varphi|a+2b+c|^2$, we have
\begin{align*}
    &\int_{\mathbb R\times\mathbb S^3}\langle L u,L\dot f\rangle dv_{\mathbb{S}^3}dt \\
    =& \int_{\mathbb R\times\mathbb S^3}  \left(\tfrac32\varphi\,|a|^2+ (2\varphi+2\varphi')|b|^2
 -\tfrac12\varphi\,|c|^2+(4\varphi+\varphi')\langle a,b\rangle+
 \varphi\langle a,c\rangle+ \varphi'\langle b,c\rangle \right)dv_{\mathbb{S}^3}dt
\end{align*}
Now $4\varphi\langle a,b\rangle=2\varphi\,\partial_t|b|^2$ and thus $\int 4\varphi\langle a,b\rangle = -\int 2\varphi'|b|^2$; integrating by parts on $\mathbb S^3$ and in $t$, we also have
$$
 \int\varphi\langle a,c\rangle
 =\int\varphi'\langle\nabla_{\mathbb S^3}b,\nabla_{\mathbb S^3}u\rangle
 +\int\varphi|\nabla_{\mathbb S^3}b|^2,
 \qquad
 \int\varphi'\langle b,c\rangle
 =-\int\varphi'\langle\nabla_{\mathbb S^3}b,\nabla_{\mathbb S^3} u\rangle,
$$
so the last two mixed terms cancel except for $\int\varphi|\nabla_{\mathbb S^3}b|^2$. Therefore,
\begin{equation}\label{eq:P-U-phi}
 \mathcal P(u;X_{0,\chi})
 =\int_{\mathbb R\times\mathbb S^3}\Bigl(\tfrac32\varphi|a|^2+2\varphi|b|^2-\tfrac12\varphi|c|^2
 +\varphi'\langle a,b\rangle+\varphi|\nabla_{\mathbb S^3}b|^2\Bigr)dv_{\mathbb{S}^3}dt,
\end{equation}
which is exactly $-\langle H_u,\varphi\rangle$ as given by
\eqref{eq:weak-Pohozaev}. This proves \eqref{eq:radial-P-Pohozaev}. Note that only the compactly supported derivatives of $\chi$ are involved in \eqref{eq:P-U-phi}.

For every $\chi\in C_c^\infty(\mathbb R)$ with $ \|\chi'\|_\infty+\|\chi''\|_\infty\leq1$ (which clearly also belongs to $\mathscr A$), the definition of
distributional differentiation gives
\begin{equation}\label{eq:P-distribution-alternative}
 \mathcal P(u;X_{y,\chi})
 =-\langle H_{u^y},\chi'\rangle
 =\langle H_{u^y}',\chi\rangle.
\end{equation}
For a smooth biharmonic map $u$ on $\mathbb R^4$, differentiation of \eqref{eq:Pohozaev-H-new}, integration by parts over $\mathbb{S}^3$ and using \eqref{eq:Poho-orth} yield
$$
 H_{u^y}'(t)=\int_{\mathbb S^3}\left\langle
 \partial_t u^y,\bigl[(\partial_t^2+\Delta_{\mathbb S^3})^2
                           -4\partial_t^2\bigr] u^y \right\rangle=0,
$$
Therefore, $H_{u^y}(t) \equiv H_0$ is constant. To see that $H_0 =0$, taking $d_k=R+2$ in \eqref{eqn:H_0-est} gives
$$
 |H_0|
 \le C T(u^y|_{[R,R+1]})
 \le C T(u^y|_{[R,\infty)})
 \longrightarrow0
 \qquad\text{as }R\to\infty,
$$
since $T(u^y|_{\mathbb R})<\infty$ by Proposition \ref{2.12'}; see also Remark \ref{rmk:H_0=0}. Thus, $\mathcal P$, when tested against $\chi\in C_c^\infty(\mathbb R)$, measures the failure of the Pohozaev conservation law ($H'=0$). Allowing test functions $\chi\in \mathscr A$ additionally detects the integrated value of $H$. For example, taking $\chi(t)=-\int_t^\infty\varphi(s)\,ds$ for any compactly supported $\varphi$ with $\|\varphi\|_\infty+\|\varphi'\|_\infty\leq1$ yields $\mathcal P(u;X_{y,\chi})
 =-\langle H_{u^y},\varphi\rangle$.

Note that the definition of $\mathcal{P}$ uses a larger class $\mathscr A$ of test functions than $C_c^\infty(\mathbb R)$. A function $\chi\in\mathscr A$ need not be compactly supported on
$\mathbb R$, however, the expression
$$
 -\langle H_{u^y},\chi'\rangle
$$
is always well-defined, since $\chi'\in C_c^\infty(\mathbb R)$. Now we define
\begin{equation}\label{eq:integrated-P-quantity}
 \mathfrak S(u):=
 \sup_{y\in\mathbb R^4,\,\chi\in\mathscr A}
 |\mathcal P(u;X_{y,\chi})|\,,
\end{equation}
which is finite by \eqref{c0unf}. Setting $\varphi=\chi'$ (e.g. choosing the primitive $\chi(t)=-\int_t^\infty\varphi(s)\,ds$) gives the equivalent definition
\begin{equation}\label{eq:integrated-P-quantity-alt}
 \mathfrak S(u)
 =
 \sup_{\substack{
       y\in\mathbb R^4,\ \varphi\in C_c^\infty(\mathbb R)\\
       \|\varphi\|_\infty+\|\varphi'\|_\infty\le1}}
       |\langle H_{u^y},\varphi\rangle|.
\end{equation}
Therefore $\mathfrak S(u)$ controls the integrated Pohozaev
quantity (or the accumulation of the Pohozaev errors over arbitrarily long cylinders) against test functions whose supports may have
arbitrarily large length. In particular, $\mathfrak S(u_j)\to0$ as $j\to \infty$ is stronger than requiring either $H_{u_j^y}\to0$ or $H_{u_j^y}'\to0$ in the sense of distributions against fixed compactly supported test functions and fixed center $y$.

With these notations in place, we have the following radial energy comparison on an arbitrarily long cylinder.

\begin{lemma}[Radial comparison on a cylinder of arbitrary height]
\label{lem:radial-integrated-stress}
Let $u\in W^{2,2}_{\mathrm{loc}}(\mathbb R^4,\mathbb S^n)$ satisfy \eqref{c0unf}, fix $y\in\mathbb R^4$, and write
$u^y(t,\theta)=u(y+e^t\theta)$. Let $d<a$ and $m\ge1$. Choose $\varphi \in C^\infty_0((d-m,a+m))$ such that $0\le\varphi\le1, \varphi \equiv 1$ on $[d,a]$ and $\|\varphi'\|_\infty\le C/m$. Then
\begin{align}\label{eq:radial-direct-arbitrary-height}
& \int_{[d,a]\times\mathbb S^3}
\left(\frac32|\partial_t^2u^y|^2+2|\partial_t u^y|^2\right)dv_{\mathbb{S}^3}dt \notag\\
 \le & \frac C m T(u^y|_{[d-m,a+m]})
 +\frac12\int_{[d-m,a+m]\times\mathbb S^3}|\Delta_{\mathbb S^3}u^y|^2 dv_{\mathbb{S}^3}dt
 +\bigl(-\langle H_{u^y},\varphi\rangle\bigr)_+\notag\\
 \le & \frac{CC_0}{m}
 +\frac12\int_{[d-m,a+m]\times\mathbb S^3}|\Delta_{\mathbb S^3}u^y|^2
 +C\mathfrak S(u^y).
\end{align}
Here $b_+=\max\{b,0\}$, $C_0$ is the constant in \eqref{c0unf},
and $C$ is a universal constant, independent of $y$, $m$, and $a-d$.

\end{lemma}
\begin{proof}
Rearrange \eqref{eq:radstress-weak-H}, we have
\begin{align*}
 &\int_{[d-m,a+m]\times\mathbb S^3}\varphi\left(\tfrac32|\partial_t^2 u^y|^2+2|\partial_t u^y|^2\right)dv_{\mathbb{S}^3}dt\\
 =&-\langle H_{u^y},\varphi\rangle-\int_{[d-m,a+m]\times\mathbb S^3} \left(\varphi'\langle\partial_t u^y,\partial_t^2 u^y\rangle
 -\tfrac12\varphi|\Delta_{\mathbb S^3} u^y|^2
 +\varphi|\nabla_{\mathbb S^3}\partial_t u^y|^2\right)dv_{\mathbb{S}^3}dt\\
 \leq &\bigl(-\langle H_{u^y},\varphi\rangle\bigr)_++ \frac C m T(u^y|_{[d-m,a+m]})
 +\tfrac12\int_{[d-m,a+m]\times\mathbb S^3} |\Delta_{\mathbb S^3}u^y|^2 dv_{\mathbb{S}^3}dt
\end{align*}
In the last inequality we discarded the nonpositive term $-\varphi|\nabla_{\mathbb S^3}\partial_t u^y|^2$ and used Cauchy-Schwarz inequality to estimate the mixed radial term $\varphi'\langle\partial_t u^y,\partial_t^2 u^y\rangle$.
Since $0\le\varphi\le1$ and $\varphi\equiv1$ on $[d,a]$, this proves the first inequality. For the second inequality, set
$\chi(t)=-\int_t^\infty\varphi(s)\,ds$, which is constant for $t$ below the
support of $\varphi$, vanishes above it. Moreover,
$$
 \|\chi'\|_\infty+\|\chi''\|_\infty
 =\|\varphi\|_\infty+\|\varphi'\|_\infty
 \le1+C/m\le1+C.
$$
Thus $\chi/(1+C)\in\mathscr A$, and
\eqref{eq:radial-P-Pohozaev} implies
$$
 \bigl(-\langle H_{u^y},\varphi\rangle\bigr)_+
 \le |\mathcal P(u;X_{y,\chi})|
 \le(1+C)\mathfrak S(u).
$$
Finally, Proposition~\ref{2.12'} and \eqref{c0unf} imply
$T( u^y|_{[d-m,a+m]})\le CC_0$, completing the proof.
\end{proof}

\subsection{Energy comparison for almost biharmonic maps} Now we are ready to state the energy comparison for almost biharmonic maps on an arbitrarily long cylinder.

\begin{theorem}[Energy comparison of non-fixed height]
\label{pbnfh-updated}
Let $w_k, I_k,J_k,\widetilde D_k$ and $A_k,D_k$ as in Corollary~\ref{cor:angular-no-neck}. Choose smooth cutoff functions $\varphi_k$ as in
Lemma~\ref{lem:radial-integrated-stress} for $I_k\subset J_k$.
Assume in addition that
\begin{equation}\label{eq:neckwise-one-sided-stress}
\limsup_k \bigl(-\langle H_{w_k^{y_k}},\varphi_k\rangle\bigr)_+ \leq 0.
\end{equation}
In particular, this holds if $\mathfrak S(w_k)\to0$. Then
\begin{equation}\label{eqn:pbfh_bound}
 T(w_k^{y_k}|_{I_k})\longrightarrow0,
 \qquad
 \int_{A_k}|\Delta w_k|^2\,dx\longrightarrow0.
\end{equation}
\end{theorem}

\begin{proof}
Corollary~\ref{cor:angular-no-neck} gives
\begin{equation}\label{eq:vanishing-non-radial}
 \int_{J_k\times\mathbb S^3}
 \left(
 |\nabla_{\mathbb S^3}^2w_k^{y_k}|^2
 +|\nabla_{\mathbb S^3}w_k^{y_k}|^2
 +|\nabla_{\mathbb S^3}\partial_tw_k^{y_k}|^2
 \right)\,dv_{\mathbb S^3}\,dt
 \longrightarrow0\,,
\end{equation}
hence we also have $\int_{J_k\times\mathbb S^3}
 |\Delta_{\mathbb S^3}w_k^{y_k}|^2
 \,dv_{\mathbb S^3}\,dt\longrightarrow0.$ Lemma \ref{lem:radial-integrated-stress}, Proposition~\ref{2.12'} and the global energy bound \eqref{c0unf} yield
\begin{equation}\label{eq:vanishing-radial}
 \int_{I_k\times\mathbb S^3}
 \left(
 |\partial_t^2w_k^{y_k}|^2+|\partial_tw_k^{y_k}|^2
 \right)\,dv_{\mathbb S^3}\,dt
 \longrightarrow0.
\end{equation}
Here we used $m_k\to\infty$ and
\eqref{eq:neckwise-one-sided-stress}.

Combining \eqref{eq:vanishing-non-radial} and
\eqref{eq:vanishing-radial}, using $I_k\subset J_k$, proves
$T(w_k^{y_k}|_{I_k})\to0$. Finally, using Remark \ref{foralspcoorcor} we have
\begin{align*}
 \int_{A_k}|\Delta w_k|^2\,dx
 &\leq C T(w_k^{y_k}|_{I_k})\longrightarrow0.
\end{align*}
This completes the proof.
\end{proof}

\begin{remark}\label{rmk:weaker-version-of-condition-C}
The additional condition $\mathfrak S(w_k)\to0$ is an integrated condition over the entire annulus, analogous to the \textit{almost-conformality} condition on the near-maximal slices in the sweepout used in Colding--Minicozzi's min-max construction \cite{CM08} of harmonic maps $\mathbb{S}^2$. Condition \eqref{eq:neckwise-one-sided-stress}  is a weaker, one-sided, annulus-dependent version of the condition (C): $\mathfrak S(w_k)\to0$ assumed in Theorem \ref{compactness_theorem}. The primitive $\chi_k=-\int_t^\infty\varphi_k$, which belongs to $\mathscr A$ up to multiplication by a universal constant, may have amplitude $\|\chi_k\|_\infty=\int\varphi_k$ comparable with the length of the expanding cylinder. This is why \eqref{eq:integrated-P-quantity} imposes bounds on $\chi_k'$ and $\chi_k''$, but not on $\chi_k$ itself.
\end{remark}

\section{Weak compactness of almost biharmonic maps}
\label{weakcompactness}
This section is devoted to establishing the weak compactness of almost biharmonic maps satisfying conditions (A) - (C) in Theorem \ref{compactness_theorem}. We first formalize the definition of almost biharmonicity to exactly match condition (A). 
\begin{definition}
\label{almqabide}
    Suppose $u_{j}\in W^{2,2}_{\mathrm{loc}}(\mathbb{R}^{4}, \mathbb{S}^{n})$ is a sequence of maps with $\int_{\mathbb{R}^4}|\Delta u_{j}|^2 dx \leq E_{0}<\infty$. We say that the sequence $\{u_{j}\}$ is \textit{$\epsilon_{0}$-almost biharmonic} when the following condition $(B_{0})$ is satisfied:
\begin{itemize}
    \item[$(B_{0})$] If $\mathcal{B}$ is any finite collection of disjoint balls in $\mathbb{R}^4$ with $\int_{\bigcup_{B \in \mathcal{B}} B }|\Delta u_{j}|^2 dx <\epsilon_{0}$, then there exists an $\mathcal{E}$-minimizing biharmonic map $v_j \in W^{2,2}( \bigcup_{B \in \mathcal{B}} \big(\frac{1}{8}B\big) ,\mathbb{S}^{n})$ such that $v_j=u_j$ and $\partial_{\bm{n}} v_j = \partial_{\bm{n}} u_j$ on $\bigcup_{B \in \mathcal{B}} \partial\big(\frac{1}{8}B\big)$ with
\begin{align*}
     \int_{\bigcup_{B \in \mathcal{B}} \big(\frac{1}{8}B \big)}|\Delta u_{j}-\Delta v_j|^2 dx \leq \frac{1}{j}\,.
    \end{align*}
\end{itemize}
   \end{definition}

\begin{remark}
    Notice that condition (A) in Theorem \ref{compactness_theorem} states that the projected maps $u_{j}:= w_{j}\circ \Pi^{-1}$, where $\Pi^{-1}$ is the inverse stereographic projection from $\mathbb{R}^4$ to $\mathbb{S}^4$, form an $\epsilon_{0}$-almost biharmonic sequence on $\mathbb{R}^4$. The global energy bound required in Definition \ref{almqabide} holds with the same $E_0$, by the identity \eqref{upbne1}.
\end{remark}

Fix a threshold $\epsilon_0 < \epsilon_{LR}$, where $\epsilon_{LR}$ is as in Theorem~\ref{ELR}. The following lemma serves as the biharmonic analogue of \cite[Lemma B.23]{CM08}.

\begin{lemma}(Weak Compactness)
\label{1step} 
    If $u_{j}\in W^{2,2}_{\mathrm{loc}}(\mathbb{R}^{4}, \mathbb{S}^{n})$ is an $\epsilon_{0}$-almost biharmonic sequence satisfying the uniform global energy bound $\int_{\mathbb{R}^4}|\Delta u_{j}|^2 dx \leq E_{0}<\infty$, then there exists a subsequence (still denoted by $u_j$), a finite singular set $\mathcal{S} = \{x_{1},\dots, x_{N}\}\subset \mathbb{R}^4$, and a biharmonic map $u\in C^{\infty}(\mathbb{R}^4,\mathbb{S}^{n}) \cap W^{2,2}_{\mathrm{loc}}(\mathbb{R}^{4}, \mathbb{S}^{n})$ satisfying $\int_{\mathbb{R}^4}|\Delta u|^2 dx \leq E_{0}$. The sequence $u_{j}$ converges to $u$ weakly in $W^{2,2}_{\mathrm{loc}}(\mathbb{R}^{4}, \mathbb{R}^{n+1})$, and the convergence is strong in $W^{2,2}(K)$ for any compact subset $K\subset \mathbb{R}^{4}\setminus \mathcal{S}$.

    Furthermore, the sequence of Radon measures $\mu_{j} := |\Delta u_{j}|^{2} dx$ converges in the weak-* sense to a limit Radon measure $\nu$ on $\mathbb{R}^4$ with total mass $\nu(\mathbb{R}^4)\leq E_{0}$. The singular set $\mathcal{S}$ consists exactly of the points where the measure $\nu$ concentrates mass of at least $\epsilon_0$; specifically, $\nu(\{x_{i}\})\geq \epsilon_{0}$ for each $x_i \in \mathcal{S}$, and $\nu(\{x\}) = 0$ for all $x \notin \mathcal{S}$.
\end{lemma}

\begin{proof}
  The uniform global energy bound $\int_{\mathbb{R}^4} |\Delta u_j|^2 dx \le E_0$ combined with the compactness of the target manifold $\mathbb{S}^{n}$ ensures that the sequence $\{u_j\}$ is uniformly bounded in $W^{2,2}_{\mathrm{loc}}(\mathbb{R}^4, \mathbb{R}^{n+1})$. Applying a standard diagonal exhaustion argument alongside Rellich-Kondrachov compactness, we can extract a subsequence converging weakly in $W^{2,2}_{\mathrm{loc}}$ and pointwise almost everywhere to a limit map $u \in W^{2,2}_{\mathrm{loc}}(\mathbb{R}^4, \mathbb{S}^{n})$. The weak lower semicontinuity of the $L^2$ norm then yields the global energy bound:
    \begin{align}
    \label{ub}
        \int_{\mathbb{R}^4}|\Delta u|^2 dx \leq E_{0}\,.
    \end{align}

    Define the sequence of Radon measures $\mu_{j} := |\Delta u_{j}|^2 dx$. Since $\mu_{j}(\mathbb{R}^4)\leq E_{0}$ for all $j$, the weak-* compactness of Radon measures implies that, up to a further subsequence, $\mu_{j} \rightharpoonup \nu$ as Radon measures, meaning for all $f\in C_{c}^{0}(\mathbb{R}^4)$:
\begin{align*}
    \lim_{j\to\infty}\int_{\mathbb{R}^4}f|\Delta u_{j}|^2 dx =\int_{\mathbb{R}^4}f d\nu\,. 
\end{align*}

    Because the global energy bound holds uniformly for all $j$, it immediately follows that $\limsup_{j\to \infty}\int_{\mathbb{R}^4}|\Delta u_{j}|^2 dx \leq E_{0}$. Consider a standard cut-off function $f\in C_{c}^{0}(\mathbb{R}^4)$ satisfying $0\leq f\leq 1$ and $f \equiv 1$ on $B_{R}(0)$. We estimate:
\begin{align*}
   \limsup_{j\to \infty}\int_{\mathbb{R}^4}|\Delta u_{j}|^2 dx \geq  \lim_{j\to \infty}\int_{\mathbb{R}^4}f|\Delta u_{j}|^2 dx =\int_{\mathbb{R}^4}f d\nu \geq \int_{B_{R}(0)}f d\nu = \nu(B_{R}(0))\,.
\end{align*}
    Taking the limit as $R\to \infty$ yields $E_{0} \geq \nu(\mathbb{R}^4)$.

    We classify $x \in \mathbb{R}^4$ as a singular point if $ \displaystyle \nu(\{x\}) = \lim_{r\to 0}\nu(B_{r}(x)) \geq \epsilon_{0}$. The singular set can contain at most $\lfloor E_{0}/\epsilon_{0}\rfloor$ points $\{x_1, \dots, x_N\}$.

    If $x$ is not a singular point, then $\lim_{r\to 0}\nu(B_{r}(x))<\epsilon_{0}$, meaning there exists $s_{x}>0$ such that $\nu(B_{s_{x}}(x))<\epsilon_{0}$. For any $r_x<s_x$, consider a cut-off function $f\in C^{0}_{c}(\mathbb{R}^4)$ with $0\leq f\leq 1$, $f \equiv 1$ on $B_{r_{x}}(x)$, and $f \equiv 0$ on $\mathbb{R}^4 \setminus B_{s_{x}}(x)$. Then:
\begin{align*}
    \limsup_{j\to\infty}\mu_{j}(B_{r_{x}}(x)) \leq \lim_{j\to\infty}\int_{\mathbb{R}^4} f|\Delta u_{j}|^2 dx = \int_{B_{s_x}(x)} f d\nu \leq \nu(B_{s_{x}}(x)) < \epsilon_{0}\,. 
\end{align*}
    Thus, there exists an index $J_{x}$ such that for all $j\geq J_{x}$, we have 
\begin{align}
\label{ujbr}
    \int_{B_{r_{x}}(x)} |\Delta u_{j}|^2 dx < \epsilon_{0}\,.
\end{align}
    Denoting $B_{r_{x}}(x)$ simply as $B$, the $\epsilon_{0}$-almost biharmonic condition provides an $\mathcal{E}$-minimizing biharmonic map $v_j \in W^{2,2}( \frac{1}{8}B ,\mathbb{S}^{n})$ matching the boundary data of $u_j$ on $\partial(\frac{1}{8}B)$ such that
\begin{align*}
     \int_{\frac{1}{8}B}|\Delta u_{j}-\Delta v_j|^2 dx \leq \frac{1}{j}\,.
\end{align*}
    Arguing as in the proof of Lemma \ref{pbfh-non-radial}, we can extract a subsequence of $\{v_j\}$ converging strongly in $C^2\cap W^{2,2}(\frac{1}{16}B, \mathbb{S}^{n})$ to a smooth extrinsic biharmonic map $v_x$. 
  
    Since $u_j \to u$ weakly and $u_j \to v_x$ strongly in $W^{2,2}(\frac{1}{16}B)$, uniqueness of limits guarantees $u|_{\frac{1}{16}B} = v_{x}$. We conclude $u_{j} \to u$ strongly in $W^{2,2}(\frac{1}{16}B,\mathbb{S}^{n})$ and $u \in C^{\infty}(\frac{1}{16}B, \mathbb{S}^{n})$ is extrinsic biharmonic.

    Because any compact subset $K\subset \mathbb{R}^{4}\setminus \{x_{1},\dots,x_{N}\}$ can be covered by a finite number of such balls, a diagonal argument ensures $u_{j} \to u$ strongly in $W^{2,2}(K,\mathbb{S}^{n})$, therefore $u\in C^{\infty}(\mathbb{R}^4\setminus \{x_{1}, \dots, x_{N}\},\mathbb{S}^{n})$. Using the global uniform energy bound \eqref{ub}, the removable singularity theorem applies (see e.g. \cite[Theorem 1.5]{LY16}), so $u$ extends to a global smooth biharmonic map on $\mathbb{R}^4$.
\end{proof}

\begin{remark}\label{rmk:energy-eqa}
 For any ball $B_r(y)$ such that its boundary $\partial B_r(y)$ avoids the singular set $\mathcal{S}$, the measure satisfies $\nu(\partial B_r(y)) = 0$ and $\nu(B_{r}(y))=\lim_{j\to\infty}\mu_{j}(B_{r}(y))$. At each singular point $x_i \in \mathcal{S}$, the concentrated mass is given by:
    \begin{equation}\label{eqn:concentraed-mass}
        \nu(\{x_{i}\})=\lim_{r\to 0}\lim_{j\to\infty}\int_{B_{r}(x_{i})}|\Delta u_{j}|^2 dx\,.
    \end{equation}
   The total mass of the limit measure decomposes exactly into the energy of the limit map and the concentrated point masses:
    \begin{equation}\label{eqn:energy-perserved-2}
        \nu(\mathbb{R}^4) = \lim_{R\to\infty}\lim_{j\to\infty} \int_{B_{R}(0)}|\Delta u_{j}|^2 dx =\int_{\mathbb{R}^4}|\Delta u|^2 dx +  \sum_{i=1}^N \nu(\{x_i\})\,.
    \end{equation}
    Finally, the total energy of the sequence accounts for the limit measure and the energy dissipating to spatial infinity:
    \begin{equation}\label{eqn:energy-perserved}
        \lim_{j\to \infty} \int_{\mathbb{R}^4} |\Delta u_j|^2 dx = \nu(\mathbb{R}^4) + \lim_{R\to\infty}\lim_{j\to\infty}\int_{\mathbb{R}^4\setminus B_{R}(0)}|\Delta u_{j}|^2 dx \,. 
    \end{equation}
\end{remark}

Before proceeding to the proof of Theorem \ref{compactness_theorem}, we show that the non-concentration condition (A') at infinity can always be satisfied by normalizing the
sequence by conformal dilations in the fixed stereographic chart. The following proposition gives condition (A') of Theorem \ref{compactness_theorem} for the normalized sequence and preserves both conditions (A) and (C).

\begin{proposition}
\label{non-concentration-at-infinity}
Fix a stereographic projection $\Pi:\mathbb S^4\setminus\{N\}\to\mathbb R^4$ where $N$ denotes the north pole.
Let $\{w_{j}\} \subset W^{2,2}(\mathbb{S}^4, \mathbb{S}^{n})$ be a sequence satisfying the uniform bi-energy bound $\mathcal{F}(w_{j}) \leq E_{0}$, and set $u_j=w_j\circ\Pi^{-1}$.
For every sequence $\delta_j>0$ with $\delta_j\to0$, there exist $\lambda_j\ge1$ such that, with
\begin{equation}\label{eq:fixed-chart-conformal-normalization}
 \begin{gathered}
 D_\lambda=\Pi^{-1}\circ(x\mapsto\lambda x)\circ\Pi,
 \\
 \widehat w_j=w_j\circ D_{\lambda_j},
 \qquad
 \widehat u_j(x)=u_j(\lambda_jx),
 \end{gathered}
\end{equation}
where $D_\lambda(N)=N$, one has
\begin{equation}\label{eq:normalized-energy-and-tail}
 \mathcal F(\widehat w_j)=\mathcal F(w_j),
 \qquad
 \int_{\mathbb R^4\setminus B_1}|\Delta\widehat u_j|^2\,dx
 \le\delta_j.
\end{equation}
In particular, $\widehat u_j$ satisfies (A') of Theorem \ref{compactness_theorem}. If $u_j$ satisfies condition (A) of Theorem \ref{compactness_theorem},
then $\widehat u_j$ satisfies condition (A) with the same threshold $\epsilon_0$ and the same error $1/j$. Moreover,
\begin{equation}\label{eq:dilation-invariance}
 \mathfrak S(\widehat u_j)=\mathfrak S(u_j),
\end{equation}
so condition (C) of Theorem \ref{compactness_theorem} is also preserved.
\end{proposition}
\begin{proof}
The map $D_\lambda$ extends to a smooth conformal diffeomorphism of
$\mathbb S^4$ fixing $N$. By Lemma~\ref{lem:ambient-conformal-energy}
and scaling invariance of $\mathcal E$ in $\mathbb R^4$, we have
$$
 \mathcal F(\widehat w_j)=\mathcal E(\widehat u_j)
 =\mathcal E(u_j)=\mathcal F(w_j)\le E_0.
$$
Since each $u_j$ has finite bi-energy, choose $\lambda_j\ge1$ such that
$$
  \int_{\mathbb R^4\setminus B_1(0)}
       |\Delta\widehat u_j|^2\,dx = \int_{\mathbb R^4\setminus B_{\lambda_j}(0)}
       |\Delta u_j|^2\,dx\le\delta_j\,.
$$
Therefore, $\widehat u_j$ satisfies \textup{(A')}.

To verify that condition (A) is preserved for $\widehat u_j$ assuming it holds for $u_j$, let $\mathcal B$ be an
admissible finite family of pairwise disjoint balls for
$\widehat u_j$. The balls in
$\lambda_j\mathcal B=\{\lambda_jB:B\in\mathcal B\}$ are pairwise disjoint, and
$$
 \int_{\cup_{B\in\mathcal B}\lambda_jB}|\Delta u_j|^2\,dx
 =\int_{\cup_{B\in\mathcal B}B}|\Delta\widehat u_j|^2\,dx
 <\epsilon_0.
$$
Apply condition (A) to $\lambda_j\mathcal B$, obtaining an $\mathcal{E}$-minimizing biharmonic map
$v_j$ on $\bigcup_{B\in\mathcal B}\frac18(\lambda_jB)$ corresponding to $u_j$, and set
$\widehat v_j(x)=v_j(\lambda_jx)$, which is the corresponding $\mathcal{E}$-minimizing biharmonic map of $\widehat u_j$ on $\bigcup_{B\in\mathcal B}\frac18B$. Thus,
$$
 \int_{\cup_{B\in\mathcal B}\frac18B}
       |\Delta\widehat u_j-\Delta\widehat v_j|^2\,dx
 =\int_{\cup_{B\in\mathcal B}\frac18(\lambda_jB)}
       |\Delta u_j-\Delta v_j|^2\,dx
 \le 1/j.
$$

To verify condition (C) for $\widehat u_j$, note that
$$
 \widehat u_j^y(t,\theta)
 =u_j^{\lambda_jy}(t+\log\lambda_j,\theta),
$$
where
$$
 u_j^y(t,\theta)=u_j(y+e^t\theta),
 \qquad
 \widehat u_j^y(t,\theta)=\widehat u_j(y+e^t\theta).
$$
For $\chi\in\mathscr A$, set
$\chi_{\lambda_j}(t)=\chi(t-\log\lambda_j)$. Translation preserves
all the defining conditions of $\mathscr A$, so
$\chi_{\lambda_j}\in\mathscr A$. A change of variables in
\eqref{eq:weak-Pohozaev}, together with
\eqref{eq:radial-P-Pohozaev}, yields
\begin{equation}\label{eq:dilation-radial-identity}
 \mathcal P(\widehat u_j;X_{y,\chi})
 =\mathcal P(u_j;X_{\lambda_jy,\chi_{\lambda_j}}).
\end{equation}
Since $(y,\chi)\mapsto(\lambda_jy,\chi_{\lambda_j})$ is a bijection of
$\mathbb R^4\times\mathscr A$, taking suprema in
\eqref{eq:dilation-radial-identity} proves
\eqref{eq:dilation-invariance}. In particular, condition (C) holds
for $\widehat u_j$ if it holds for $u_j$.
\end{proof}

\begin{remark}\label{no-conc-inf}
Proposition~\ref{non-concentration-at-infinity} allows us to assume
condition (A') in Theorem~\ref{compactness_theorem} when studying
compactness of almost biharmonic maps up to conformal reparametrization,
and when choosing the min-max sequence in the subsequent min-max construction in Part II of this series of papers. When normalization is needed, we apply the compactness Theorem~\ref{compactness_theorem} to $\widehat w_j$; this normalized sequence may have a different weak limit and concentration set.

After passing to a subsequence on which the total energies converge
and relabeling $\widehat u_j$ as $u_j$, we have
\begin{equation}\label{nonsinginf-1}
 \lim_{R\to\infty}\limsup_{j\to\infty}
 \int_{\mathbb R^4\setminus B_R}|\Delta u_j|^2\,dx=0.
\end{equation}
Taking a further subsequence such that
$|\Delta u_j|^2\,dx\rightharpoonup\nu$ as Radon measures, it follows
from \eqref{eqn:energy-perserved} that
$$
 \lim_{j\to\infty}\int_{\mathbb R^4}|\Delta u_j|^2\,dx
 =\nu(\mathbb R^4).
$$
Here $\nu$ is the limiting energy measure of the normalized sequence
and includes its concentrated energies.
\end{remark}

\section{Compactness of almost biharmonic maps}
\label{mainresult}
This section is devoted to the proof of Theorem \ref{compactness_theorem}, which establishes the compactness of almost biharmonic maps satisfying conditions (A), (A') and (C), which virtually follows the strategy of the proof of \cite[Proposition 2.2.]{CM08}. Our notion of compactness is in the sense of classic bubble tree convergence, see \cite{ParkerWolfson1993, Parker1996, CM08}.

\begin{proof}(of Theorem \ref{compactness_theorem})
We let $\epsilon_0 < \epsilon_{LR}$ be as in Lemma \ref{1step}, $\epsilon_2$ given by Proposition \ref{pb}. Let $\epsilon_{3}>0$ be a constant such that 
    \begin{equation}
    \label{e3}
        0< \epsilon_{3} < \frac{1}{10} \min \left \{\epsilon_{0},\epsilon_2\right\}.
    \end{equation}
    
\textbf{Step 1: Initial weak compactness.} Applying Lemma \ref{1step} to the sequence $\{u_j\}$, there exist a finite collection of points $\mathcal{S}_0 := \{x^{(0)}_{1},\dots, x^{(0)}_{N}\} \subset \mathbb{R}^4$, a subsequence (still denoted by $\{u_{j}\}$), and a limit biharmonic map $v_{0}\in W^{2,2}(\mathbb{R}^{4}, \mathbb{S}^{n})$ such that $u_{j}\to v_{0}$ weakly in $W^{2,2}_{\mathrm{loc}}(\mathbb{R}^4, \mathbb{S}^{n})$. Furthermore, for any compact subset $K\subset \mathbb{R}^{4}\setminus \mathcal{S}_0$, the convergence $u_{j}\to v_{0}$ is strong in $W^{2,2}(K, \mathbb{S}^{n})$. Finally, the energy measures $|\Delta u_{j}|^{2} dx$ converge weakly in the sense of Radon measures to a limit measure $\nu_{0}$ satisfying $\epsilon_{0}\leq \nu_{0}(\{x_{i}\})$ and by condition (A') we have $ \lim_{j\to \infty}\mathcal E(u_j) = \nu_{0}(\mathbb{R}^{4})\leq E_{0}$. By condition (A') of Theorem \ref{compactness_theorem} and \eqref{eqn:energy-perserved}, we have
  \begin{equation}\label{eqn:energy-equal}
        \lim_{j\to \infty} \int_{\mathbb{R}^4} |\Delta u_j|^2 dx = \nu(\mathbb{R}^4)\,.
    \end{equation}

\textbf{Step 2: Normalization at a singular point.} Notice that using \eqref{eqn:energy-perserved-2} and \eqref{eqn:energy-equal}, we have
\begin{equation}\label{eqn:energy-equal-2}
    \lim_{j\to \infty} \int_{\mathbb{R}^4}|\Delta u_{j}|^2 dx = \int_{\mathbb{R}^4}|\Delta v_{0}|^2 dx + \sum_{x \in \mathcal{S}_0} \nu_{0}(\{x\})\,.
\end{equation}

Suppose that $x\in \mathcal{S}_0$ is a singular point identified from the initial compactness in \textbf{Step 1}. Choose $\rho>0$ such that $x$ is the only singularity in $\overline B_{2\rho}(x)$ and 
\begin{equation}
\label{ev0}
    \int_{B_{\rho}(x)}|\Delta v_{0}|^{2} dx <\frac{\epsilon_{3}}{3}\,.
\end{equation}
For each $j$, let $r_{j}>0$ be the smallest radius such that 
\begin{equation}
\label{bu1}
    \inf_{y\in \overline B_{\rho-r_{j}}(x)}\int_{B_{\rho}(x)\setminus B_{r_{j}}(y)}|\Delta u_{j}|^{2} dx =\epsilon_{3}\,,
\end{equation}
and choose some $y_j\in B_{\rho-r_{j}}(x)$ achieving this infimum:
\begin{equation}
\label{yj}
 \int_{B_{\rho}(x)\setminus B_{r_{j}}(y_{j})}|\Delta u_{j}|^{2} dx = \epsilon_{3}\,.
\end{equation}
Because the sequence $\{u_j\}$ converges strongly to $v_0$ on compact subsets of $B_{\rho}(x)\setminus \{x\}$, it immediately follows that $y_j \to x$ and $r_j \to 0$.

Define the affine map $\psi_{j}: \mathbb{R}^{4} \to \mathbb{R}^{4}$ by the composition of a translation from $y_{j}$ to the origin and a dilation by the factor $\frac{1}{r_j}$, so that:
\begin{equation*}
    \psi_{j}(B_{r_{j}}(y_{j})) = B_{1}(0)\,.
\end{equation*}
Consider the rescaled sequence $\tilde{u}_{j}:\mathbb{R}^{4}\to \mathbb{S}^{n}$ given by $\tilde{u}_{j}:=u_{j}\circ \psi^{-1}_{j}$, that is $\tilde{u}_{j}(z) = u_j(y_j+r_j z)$. Because $\tilde{u}_{j}$ is obtained from $u_{j}$ via domain translation and dilation, the translation and scaling invariance ensures the global energy bound $E_0$, conditions (A) and (C) are still satisfied by $\tilde{u}_{j}$.

Applying Lemma \ref{1step} to the sequence $\{\tilde{u}_j\}$, there exist a finite collection of singular points $\mathcal{S}_1 := \{x^{(1)}_{1},\dots, x^{(1)}_{L}\} \subset \mathbb{R}^4$, a subsequence (still denoted by $\{\tilde{u}_{j}\}$), and a limit biharmonic map $v_{1}\in W^{2,2}(\mathbb{R}^{4}, \mathbb{S}^{n})$ such that $\tilde{u}_{j}\to v_{1}$ weakly in $W^{2,2}_{\mathrm{loc}}(\mathbb{R}^4, \mathbb{S}^{n})$. Furthermore, for any compact subset $K\subset \mathbb{R}^{4}\setminus \mathcal{S}_1$, the convergence $\tilde{u}_{j}\to v_{1}$ is strong in $W^{2,2}(K, \mathbb{S}^{n})$. Finally, the energy measures $|\Delta \tilde{u}_{j}|^{2} dx$ converge weakly in the sense of Radon measures to a limit measure $\nu_{1}$ satisfying $\epsilon_{0}\leq \nu_{1}(\{x^{(1)}_{i}\})$ and $\nu_{1}(\mathbb{R}^{4})\leq E_{0}$.

We require the following claim to prove that the energy concentration decreases by a definite amount at the new singular points in \textbf{Step 3}. \\
\textit{Claim: The total limit bi-energy of the rescaled sequence is bounded by the concentrated energy at the original singular point:}
\begin{equation}
\label{p1}
    \nu_{1}(\mathbb{R}^4) = \lim_{R\to\infty}\lim_{j\to\infty}\int_{B_{R}(0)}|\Delta \tilde{u}_{j}|^2 dx \leq \nu_{0}(\{x\})\,.
\end{equation}

This claim demonstrates that during the blow-up process, the concentrated energy taken from the singular point $x$ must distribute among the following:
\begin{itemize}
    \item It can manifest in the bi-energy of the new biharmonic bubble $v_{1}$.
    \item It can concentrate on the new singular points $x^{(1)}_i \in \mathcal{S}_1$.
    \item It can escape to infinity (the neck region). 
\end{itemize}

\textit{Proof of Claim:} The first equality in \eqref{p1} is given precisely by \eqref{eqn:energy-perserved-2}. 
For convenience, let us denote $\tilde{A}^{j}:= \psi_{j}(A)$ for any set $A\subset \mathbb{R}^{4}$. To prove the second inequality in \eqref{p1}, let $R>0$ be fixed (chosen large enough such that $\partial B_{R}(0)$ contains no singular points). Since $r_{j}\to 0$ and $y_j\to x$, for any $m \ge m_2$ (where $m_2$ is chosen large enough so that $B_{\frac{\rho}{2^{m_2}}}(x)$ contains no singular points other than $x$), there exists an index $j_{m}$ such that:
\begin{equation*}
    B_{r_j R}(y_j) = \psi^{-1}_{j}(B_{R}(0)) \subset B_{\frac{\rho}{2^{m}}}(x), \hspace{1cm} \forall j\geq j_{m}\,.
\end{equation*}
Applying the map $\psi_j$ implies:
\begin{equation*}
    B_{R}(0)\subset \tilde{B}^{j}_{\frac{\rho}{2^{m}}}(x), \hspace{1cm} \forall j\geq j_{m}\,.
\end{equation*}
Then, by the scaling invariance of the extrinsic bi-energy in four dimensions, for all $j\geq j_{m}$ we have:
\begin{equation*}
    \int_{B_{R}(0)}|\Delta \tilde{u}_{j}|^{2} dx \leq  \int_{\tilde{B}^{j}_{\frac{\rho}{2^{m}}}(x)}|\Delta \tilde{u}_{j}|^{2} dx =\int_{B_{\frac{\rho}{2^{m}}}(x)}|\Delta u_{j}|^{2} dx\,.
\end{equation*}
Taking the limit as $j \to \infty$ on both sides yields:
\begin{equation*}
    \lim_{j\to \infty}\int_{B_{R}(0)}|\Delta \tilde{u}_{j}|^{2} dx \leq  \lim_{j\to\infty}\int_{B_{\frac{\rho}{2^{m}}}(x)}|\Delta u_{j}|^{2} dx = \nu_{0}(B_{\frac{\rho}{2^{m}}}(x))\,.
\end{equation*}
Notice that the left-hand side is independent of $m$. Taking the limit as $m\to\infty$ on both sides:
\begin{equation*}
    \lim_{j\to \infty}\int_{B_{R}(0)}|\Delta \tilde{u}_{j}|^{2} dx \leq \lim_{m\to \infty}\nu_{0}(B_{\frac{\rho}{2^{m}}}(x))=\nu_{0}(\{x\})\,.
\end{equation*}
Because this bound holds for any sufficiently large $R$, and the right-hand side is independent of $R$, taking the limit as $R \to \infty$ establishes the claim:
\begin{equation*}
   \lim_{R\to\infty} \lim_{j\to \infty}\int_{B_{R}(0)}|\Delta \tilde{u}_{j}|^{2} dx \leq \nu_{0}(\{x\})\,.
\end{equation*}

\textbf{Step 3: Definite reduction of concentrated energy at new singular points.} We want to prove that at any $y\in \mathcal{S}_1 := \{x^{(1)}_{1},\dots, x^{(1)}_{L}\}$,
\begin{equation}
\label{res}
    \nu_{1}(\{y\}) \leq \nu_{0}(\{x\}) - \frac{\epsilon_{3}}{3}\,.
\end{equation}
This establishes that the concentration of energy at the new singular points drops by a definite amount of at least $\epsilon_3/3$ from the original concentrated energy $\nu_{0}(\{x\})$. We prove this by contradiction. Suppose there exists a $y\in \mathcal{S}_1 := \{x^{(1)}_{1},\dots, x^{(1)}_{L}\}$ such that 
\begin{equation}
\label{contra}
    \nu_{1}(\{y\}) > \nu_{0}(\{x\}) - \frac{\epsilon_{3}}{3}\,.
\end{equation}
If this occurs, we deduce the following three sequential properties. 
     
    First, $\mathcal{S}_1 \subset \mathbb{R}^4$ contains only the single element $y$ and if $v_{0}$ is non-trivial or $\mathcal{S}_0$ contains more than one singular point, then $\tilde{u}_j$ must have energy concentration at infinity. Indeed, suppose $v_{0}$ is non-trivial or $\mathcal{S}_0$ contains a singular point other than $x$. Let $R>0$ be chosen such that $\partial B_{R}(0)$ contains no singular points, and fix $r>0$ such that $\partial B_{r}(x)$ contains no singular points. Because $r_j \to 0$ and $y_j \to x$, there exists $j(r)$ such that for all $j\geq j(r)$, we have 
    \begin{equation*}
        \psi_{j}^{-1}(B_{R}(0)) = B_{Rr_{j}}(y_{j}) \subset B_{r}(x) \implies B_{R}(0)\subset \tilde{B}_{r}^{j}(x)\,.
    \end{equation*} 
    Consequently, taking the complement yields $(\tilde{B}^{j}_{r}(x))^{\complement} \subset (B_{R}(0))^{\complement}$. Integrating over these domains yields:
    \begin{align*}
         \lim_{j\to\infty}\int_{\mathbb{R}^4\setminus B_{R}(0)}|\Delta \tilde{u}_{j}|^{2} dx  &\geq  \lim_{j\to\infty}\int_{(\tilde{B}^{j}_{r}(x))^{\complement}}|\Delta \tilde{u}_{j}|^{2} dx = \lim_{j\to\infty}\int_{(B_{r}(x))^{\complement}}|\Delta u_{j}|^{2} dx \\
         &=\lim_{j\to\infty}\int_{\mathbb{R}^4}|\Delta u_{j}|^{2} dx - \lim_{j\to\infty}\int_{B_{r}(x)}|\Delta u_{j}|^{2} dx\,.
    \end{align*}
    Taking $\lim_{r\to 0}$ and applying \eqref{eqn:energy-equal-2}:
    \begin{align*}
         \lim_{j\to\infty}\int_{\mathbb{R}^4\setminus B_{R}(0)}|\Delta \tilde{u}_{j}|^{2} dx \geq &\lim_{j\to\infty}\int_{\mathbb{R}^4}|\Delta u_{j}|^{2} dx - \nu_{0}(\{x\}) \\
          = & \int_{\mathbb{R}^4}|\Delta v_{0}|^2 dx+ \sum_{w\in \mathcal{S}_0, w\neq x}\nu_{0}(\{w\})\,.
    \end{align*}
    Taking $\lim_{R\to\infty}$, we obtain:
    \begin{align*}
       \lim_{R\to\infty}  \lim_{j\to\infty}\int_{\mathbb{R}^4\setminus B_{R}(0)}|\Delta \tilde{u}_{j}|^{2} dx \geq  \int_{\mathbb{R}^4}|\Delta v_{0}|^2 dx + \sum_{w\in \mathcal{S}_0, w\neq x}\nu_{0}(\{w\}) \geq \epsilon_{0}\,.
    \end{align*}
    This confirms the energy concentration at infinity for $\tilde{u}_j$. 

    Now, proceeding by contradiction, let us suppose there is another singular point $z\neq y$ with $z\in \mathcal{S}_1$. Let $R_{0}$ be large enough such that $B_{R_{0}}(0)$ contains all singular points, and choose $r>0$ small enough such that $B_{r}(y)\subset B_{R_{0}}(0)$ and $B_{r}(z)\subset B_{R_{0}}(0)$ contain only $y$ and $z$ as singular points, respectively. Then, using \eqref{p1}, we have
    \begin{align*}
      \nu_{0}(\{x\}) &\geq \lim_{R\to\infty}\lim_{j\to\infty}\int_{B_{R}(0)}|\Delta \tilde{u}_{j}|^2 dx \geq \lim_{j\to\infty}\int_{B_{R_{0}}(0)}|\Delta \tilde{u}_{j}|^2 dx \\
      &\geq \lim_{j\to\infty} \int_{B_{r}(y)}|\Delta \tilde{u}_{j}|^2 dx + \lim_{j\to\infty}\int_{B_{r}(z)}|\Delta \tilde{u}_{j}|^2 dx\,.
    \end{align*}
    Taking $\lim_{r\to 0}$ and applying Lemma \ref{1step}:
    \begin{align*}
         \nu_{0}(\{x\}) \geq \nu_{1}(\{y\}) + \nu_{1}(\{z\}) > \nu_{0}(\{x\}) - \frac{\epsilon_{3}}{3} + \nu_{1}(\{z\})\,,
    \end{align*}
    where we used \eqref{contra} in the inequality. Subtracting $\nu_{0}(\{x\})$ from both sides yields:
    \begin{equation*}
         \nu_{1}(\{z\}) < \frac{\epsilon_{3}}{3} < \epsilon_{0}\,, 
    \end{equation*}
    where the final bound follows from \eqref{e3}. This directly contradicts the fact that $z$ is a singular point (which requires $\nu_1(\{z\}) \ge \epsilon_0$), proving that $\mathcal{S}_1 = \{y\}$.

    Second, the new base map $v_{1}$ is trivial (constant). Using Proposition \ref{removable-singularity} and Remark \ref{positivity-density-remark-1}, it suffices to prove that the bi-energy of $v_{1}$ is smaller than $\epsilon_{0}$. Using \eqref{eqn:energy-perserved-2} for the rescaled sequence, we have:
    \begin{align*}
         \int_{\mathbb{R}^{4}}|\Delta v_{1}|^{2} dx &= \lim_{R\to\infty}\lim_{j\to\infty}\int_{B_{R}(0)}|\Delta \tilde{u}_{j}|^2 dx - \nu_{1}(\{y\}) \\
         &\leq \nu_{0}(\{x\}) - \left(\nu_{0}(\{x\}) - \frac{\epsilon_{3}}{3}\right) = \frac{\epsilon_{3}}{3} < \epsilon_{0}\,,
    \end{align*}
    where we used the upper bound \eqref{p1} and the contradiction hypothesis \eqref{contra}.  
    
    Third, at most $\frac{\epsilon_{3}}{3}$ of the energy $\nu_{0}(\{x\})$ escapes to infinity. From the two previously established properties and  \eqref{eqn:energy-equal-2}, we deduce that $$\lim_{R\to\infty}\lim_{j\to\infty}\int_{B_{R}(0)}|\Delta \tilde{u}_{j}|^2 dx = \nu_{1}(\{y\}).$$ Therefore, the energy escaping to infinity is bounded by:
    \begin{align*}
      \nu_{0}(\{x\}) - \lim_{R\to\infty}\lim_{j\to\infty}\int_{B_{R}(0)}|\Delta \tilde{u}_{j}|^2 dx &= \nu_{0}(\{x\}) - \nu_{1}(\{y\})\\
      &< \nu_{0}(\{x\}) - \left( \nu_{0}(\{x\}) - \frac{\epsilon_{3}}{3} \right) = \frac{\epsilon_{3}}{3}\,,
    \end{align*}
    where we again used the contradiction hypothesis \eqref{contra}.

If \eqref{contra} holds, then by the definition of the limit measure $\nu_0(\{x\})$, we have:
\begin{equation*}
   \lim_{r\to 0 }\lim_{j\to\infty} \int_{B_{r}(x)}|\Delta u_{j}|^2 dx - \nu_{1}(\{y\}) < \frac{\epsilon_{3}}{3}\,.
\end{equation*}
Thus, for any $\epsilon>0$, there exists an $r>0$ sufficiently small (with $\rho>r$) such that 
\begin{equation}
  \label{66} \lim_{j\to\infty} \int_{B_{r}(x)} |\Delta u_{j}|^{2} dx - \nu_{1}(\{y\}) < \frac{\epsilon_{3}}{3} + \epsilon\,.
\end{equation}

On the other hand, since $y$ is a singular point for the rescaled sequence:
\begin{equation*}
  \nu_{1}(\{y\}) = \lim_{s\to 0}\lim_{j\to\infty}\int_{B_{s}(y)}|\Delta \tilde{u}_{j}|^2 dx \leq  \lim_{j\to\infty}\int_{B_{s}(y)}|\Delta \tilde{u}_{j}|^2 dx  = \lim_{j\to\infty}\int_{B_{r_{j}s}(r_{j}y+y_{j})}|\Delta u_{j}|^2 dx
\end{equation*}
for any sufficiently small $s>0$. Substituting this bound into \eqref{66}, we obtain that for any small $s>0$:
\begin{equation*}
   \lim_{j\to\infty} \int_{B_{r}(x)} |\Delta u_{j}|^{2} dx - \lim_{j\to\infty}\int_{B_{r_{j}s}(r_{j}y+y_{j})}|\Delta u_{j}|^2 dx < \frac{\epsilon_{3}}{3} + \epsilon\,.
\end{equation*}
Because $B_{r_j s}(r_j y + y_j) \subset B_r(x)$ for large $j$, this combines to
\begin{equation}
\label{annulus-inner}
    \lim_{j\to\infty} \int_{B_{r}(x) \setminus B_{r_j s}(r_j y + y_j)} |\Delta u_{j}|^{2} dx < \frac{\epsilon_{3}}{3} + \epsilon\,.
\end{equation}

Moreover, because $u_{j}\to v_{0}$ strongly on compact sets avoiding $x$, using \eqref{ev0} we have
\begin{equation}
\label{annulus-outer}
\lim_{j\to\infty }\int_{B_{\rho}(x)\setminus B_{r}(x)}|\Delta u_{j}|^{2} dx = \int_{B_{\rho}(x)\setminus B_{r}(x)}|\Delta v_{0}|^{2} dx < \frac{\epsilon_{3}}{3}\,.
\end{equation}

Summing the disjoint integrals \eqref{annulus-inner} and \eqref{annulus-outer} yields:
\begin{equation*}
   \lim_{j\to\infty }\int_{B_{\rho}(x)\setminus B_{r_{j}s}(r_{j}y+y_{j})}|\Delta u_{j}|^{2} dx < \frac{2\epsilon_{3}}{3} + \epsilon\,.
\end{equation*}
Taking the limit as $\epsilon \to 0$ we get
\begin{equation*}
 \lim_{j\to\infty }\int_{B_{\rho}(x)\setminus B_{r_{j}s}(r_{j}y+y_{j})}|\Delta u_{j}|^{2} dx \leq \frac{2\epsilon_{3}}{3}\,.
\end{equation*}
Consequently, for $j$ sufficiently large, we obtain the bound:
\begin{equation*}
 \int_{B_{\rho}(x)\setminus B_{r_{j}s}(r_{j}y+y_{j})}|\Delta u_{j}|^{2} dx \leq \frac{5\epsilon_{3}}{6}\,.
\end{equation*}
Assuming $s \leq 1$, we have the inclusion $B_{\rho}(x)\setminus B_{r_{j}}(r_{j}y+y_{j}) \subset B_{\rho}(x)\setminus B_{r_{j}s}(r_{j}y+y_{j})$, which implies:
\begin{equation*}
 \int_{B_{\rho}(x)\setminus B_{r_{j}}(r_{j}y+y_{j})}|\Delta u_{j}|^{2} dx \leq  \int_{B_{\rho}(x)\setminus B_{r_{j}s}(r_{j}y+y_{j})}|\Delta u_{j}|^{2} dx \leq \frac{5\epsilon_{3}}{6}\,.
\end{equation*}

Finally, because $r_{j}\to 0$ and $y_j\to x$, the scaled and translated center $r_{j}y+y_{j}\to x$. Therefore, for $j$ sufficiently large, $r_{j}y+y_{j}\in B_{\rho-r_{j}}(x)$. 
Evaluating the infimum condition \eqref{bu1} at this specific point yields:
\begin{equation*}
 \epsilon_{3} \leq \int_{B_{\rho}(x)\setminus B_{r_{j}}(r_{j}y+y_{j})}|\Delta u_{j}|^{2} dx \leq \frac{5\epsilon_{3}}{6} < \epsilon_{3}\,,
\end{equation*}
which is a clear contradiction. Therefore, the hypothesis \eqref{contra} must be false, establishing the energy reduction \eqref{res}.
\end{proof}

\textbf{Step 4: No energy loss in the neck regions.}
By the Claim in \textbf{Step 2}, all energy is either accounted for in the limit or survives to a later stage, except for potential loss escaping to $\infty$ from $\nu_{0}(\{x\})$. In this step, we exclude this possibility by establishing the identity:
\begin{align}
\label{noloss}
  \nu_{0}(\{x\}) - \nu_{1}(\mathbb{R}^4) =  \nu_{0}(\{x\}) - \lim_{R\to\infty}\lim_{j\to\infty}\int_{B_{R}(0)}|\Delta \tilde{u}_{j}|^{2} dx=0\,,
\end{align}
where $\tilde u_j(z)=u_j(y_j+r_jz)$ is as in \textbf{Step 2}. Suppose for contradiction that \eqref{noloss} fails. Then there exists some $\hat{\delta}>0$ such that  
\begin{align}
\label{le0p}
   \hat{\delta} &<  \nu_{0}(\{x\}) - \nu_{1}(\mathbb{R}^4) = \nu_{0}(\{x\}) - \lim_{R\to\infty}\lim_{j\to\infty}\int_{B_{R r_{j}}(y_{j})}|\Delta u_{j}|^2 dx  \,,
\end{align}
where $y_j \to x$ and $r_j \to 0$ are given in \textbf{Step 2}. By \eqref{eqn:concentraed-mass} in Remark \ref{rmk:energy-eqa}, $\nu_{0}(\{x\}) = \lim_{s\to 0}\lim_{j\to\infty}\int_{B_{s}(y_{j})}|\Delta u_{j}|^2 dx$. Therefore:
\begin{align}\label{eqn:energy-limit-1}
   0<\hat{\delta} &<  \nu_{0}(\{x\}) - \nu_{1}(\mathbb{R}^4)\\
   &= \lim_{s\to 0}\lim_{j\to\infty}\int_{B_{s}(y_{j})}|\Delta u_{j}|^2 dx -\lim_{R\to\infty}\lim_{j\to\infty}\int_{B_{R r_j}(y_{j})}|\Delta u_{j}|^2 dx \notag \\
   &=  \lim_{R \to \infty} \lim_{s \to 0} \lim_{j \to \infty} \int_{B_s(y_j) \setminus B_{R r_j}(y_j)} |\Delta u_j|^2 dx \notag\\
   &:=  E_{neck}\,.\notag
\end{align}

Now, choose $k_0$ large enough that $1/k<\rho/2$ and
$\mathcal S_1\subset B_{ke^{2k}}(0)$ for every $k\geq k_0$ where $\mathcal{S}_1$ is from \textbf{Step 2}. For each fixed $k\geq k_0$, let
$$
 s_k:=\frac{e^{-2k}}k,\qquad R_k:=ke^{2k},
 \qquad
 A_{k,j}=B_{s_k}(y_j)\setminus B_{R_kr_j}(y_j).
$$
Since $y_j\to x$, we have
$B_{s_k/2}(x)\subset B_{s_k}(y_j)$ for all sufficiently
large $j$. By the weak convergence of the energy measures we have
$$
 \liminf_{j\to\infty}
 \int_{B_{s_k}(y_j)}|\Delta u_j|^2\,dx
 \geq \nu_0(B_{s_k/2}(x))
 \geq \nu_0(\{x\}).
$$
On the other hand, scaling invariance and
weak convergence of the rescaled energy measures give
$$
 \begin{aligned}
 \limsup_{j\to\infty}
 \int_{B_{R_kr_j}(y_j)}|\Delta u_j|^2\,dx
 &=\limsup_{j\to\infty}
   \int_{B_{R_k}(0)}|\Delta\tilde u_j|^2\,dz\\
 &\leq\nu_1(\overline B_{R_k}(0))
 \leq\nu_1(\mathbb R^4)\,.
 \end{aligned}
$$
Since for all sufficiently large $j$ so that
\begin{equation}\label{eqn:small-r-j}
    r_j<\frac{e^{-6k}}{k^2}\,,
\end{equation}
we have $R_kr_j<s_k$, it follows that
$$
 \liminf_{j\to\infty}
 \int_{A_{k,j}}|\Delta u_j|^2\,dx
 \geq \nu_0(\{x\})-\nu_1(\mathbb R^4)
 =E_{neck}>\hat\delta.
$$
Thus, for each fixed $k\geq k_0$, there exists
$N_k \in \mathbb{N}$ such that
$$
 \int_{A_{k,j}}|\Delta u_j|^2\,dx>\hat\delta
 \qquad\text{for every }j\geq N_k.
$$
Then we can choose a strictly increasing sequence of indices $j(k)> \max\{k, N_k\}$. We relabel the extracted subsequence as $u_n:=u_{j(n)}$,
with $y_n:=y_{j(n)}$ and $r_n:=r_{j(n)}$.
Define the annulus
$A_n:=B_{s_n}(y_n)\setminus B_{t_n}(y_n)$ by
$$
 s_n:=\frac{e^{-2n}}n,
 \qquad
 t_n:=ne^{2n}r_n.
$$
Then $r_n<t_n<s_n\to0$, $t_n/r_n\to\infty$, and
\begin{equation}\label{d1}
 \int_{A_n}|\Delta u_n|^2\,dx>\hat\delta.
\end{equation}
Moreover,
$$
 A_n\subset W_n:=B_{1/n}(y_n)\setminus B_{nr_n}(y_n)
 \subset B_\rho(x)\setminus B_{r_n}(y_n),
$$
so \eqref{yj} gives
\begin{equation}\label{d2}
 \int_{W_n}|\Delta u_n|^2\,dx\leq\epsilon_3.
\end{equation}

To analyze the neck region $A_n$, we center and dilate it by the geometric mean of its boundary radii,
$\tau_n:=\sqrt{s_nt_n}=\sqrt{r_n}$. Define
$$
 w_n(y):=u_n(y_n+\tau_n y),
 \qquad y\in\mathbb R^4.
$$
Respectively, the corresponding open Euclidean annuli of $W_n$ and $A_n$ are
$$
 D_n:=B_{1/(n\sqrt{r_n})}(0)
       \setminus\overline{B_{n\sqrt{r_n}}(0)}
$$
and
$$
 G_n:=B_{e^{K_n}}(0)
       \setminus\overline{B_{e^{-K_n}}(0)},
 \qquad
 K_n:=\frac12\log\frac{s_n}{t_n}
      =-\frac12\log r_n-\log n-2n>n\,,
$$
where we used \eqref{eqn:small-r-j} (i.e., $r_n < e^{-6n}/n^2$).
Thus
\begin{equation}\label{wn_lower_bound}
 \int_{G_n}|\Delta w_n|^2\,dy
 =\int_{A_n}|\Delta u_n|^2\,dx>\hat\delta.
\end{equation}
In cylindrical coordinates, the intervals corresponding to
$G_n$ and $D_n$ are respectively
$$
 I_n=[-K_n,K_n],
 \qquad
 \widetilde D_n=[-L_n,L_n],
 \qquad L_n=K_n+2n.
$$
Now set
$$
 J_n=[-K_n-n,K_n+n],
 \qquad m_n=n\to\infty\,,
$$
and hence we have
$$
 I_n\subset J_n\subset\widetilde D_n\,,
$$
which is precisely the setting required in
Corollary~\ref{cor:angular-no-neck} and
Theorem~\ref{pbnfh-updated}.

Translation and dilation preserve condition (A) in Theorem \ref{compactness_theorem}, so $w_n$ satisfies condition (A) with the same error $1/j(n)$ as $u_n$. By \eqref{e3}, \eqref{d2} and \eqref{wn_lower_bound},
$$
 \hat\delta<\int_{G_n}|\Delta w_n|^2\,dy
 \leq\int_{D_n}|\Delta w_n|^2\,dy
 \leq\epsilon_3<\min\{\epsilon_0,\epsilon_2\}.
$$
Set
$$
 \nu_n:=\frac{16}{j(n) \hat\delta}\longrightarrow0.
$$
For every finite collection $\mathcal B$ of pairwise disjoint
closed balls compactly contained in $D_n$, the energy of $w_n$ on
their union is less than $\epsilon_0$. Thus condition (A)
gives an $\mathcal E$-minimizing biharmonic map $v$ on
$\frac18\mathcal B$ satisfying
$$
 \int_{\frac18\mathcal B}|\Delta(w_n-v)|^2\,dy
 \leq 1/j(n)
 \leq\frac{\nu_n}{16}\int_{D_n}|\Delta w_n|^2\,dy.
$$
Hence $w_n$ is $\nu_n$-almost biharmonic on $D_n$ in the sense of Definition~\ref{mualm}.

Lemma~\ref{lem:ambient-conformal-energy}, \eqref{upbne} and scaling invariance
give
$$
 \int_{\mathbb R^4}
 \bigl(|\nabla^2w_n|^2+|\nabla w_n|^4\bigr)\,dy
 \leq2E_0.
$$
Moreover, condition (C) and translation and dilation
invariance imply
$$
 \mathfrak S(w_n)=\mathfrak S(u_n)\longrightarrow0\,,
$$
see also the proof of Proposition \ref{non-concentration-at-infinity}.
Therefore, Theorem~\ref{pbnfh-updated} applies to
$w_n$ on $D_n$, with $d_n=-K_n$, $a_n=K_n$, $m_n=n$, $I_n\subset J_n\subset\widetilde D_n$, the center $0 \in \mathbb{R}^4$ and $C_0=2E_0$. It follows that
$$
 T(w_n|_{I_n})
 =\int_{-K_n}^{K_n}\int_{\mathbb S^3}
 \sum_{1\leq p+q\leq2}
 |\partial_t^p\nabla_{\mathbb S^3}^q w_n|^2
 \,dv_{\mathbb S^3}\,dt
 \longrightarrow0\,,
$$
and
$$
 \int_{G_n}|\Delta w_n|^2\,dy \longrightarrow0,
$$
which contradicts \eqref{wn_lower_bound}.
Therefore our initial assumption \eqref{le0p} is false,
establishing \eqref{noloss}.

\textbf{Step 5: Iteration of the blow-up procedure.} We repeat the blow-up procedure from \textbf{Steps 2} through \textbf{4} at the remaining singular points in $\mathcal{S}_0$, as well as at the singular points in the subsequent sets $\mathcal{S}_1, \mathcal{S}_2, \dots$, yielding further limiting biharmonic maps and identifying new singular points. It follows from \eqref{res} that this inductive process must terminate after at most $\lceil3E_0/\epsilon_3\rceil$ steps. Each $\mathcal{S}_i$ has at most $\lfloor E_0/\epsilon_0\rfloor$ singular points, so only finitely many normalizations occur altogether.

\textbf{Step 6: Compactification and bubble convergence.} 
From the previous steps, there exist biharmonic maps $v_{k}\in C^{\infty} \cap W^{2,2}_{\mathrm{loc}} (\mathbb{R}^4,\mathbb{S}^{n})$ for $k=0, 1, \dots, m$, with $\int_{\mathbb{R}^4}|\nabla v_{k}|^4 dx \leq \int_{\mathbb{R}^4}|\Delta v_{k}|^2 dx < \infty$ (where we omitted constant rescaled limits and relabeled the remaining ones as $v_1,\dots,v_m$, retaining the original weak limit $v_0$ even if it is constant), such that
\begin{equation}\label{eqn:energy-id}
    \lim_{j\to\infty}\mathcal{F}(\gamma_{j})  = \lim_{j\to\infty}\mathcal{E}(u_{j}) = \sum^{m}_{k=0}\mathcal{E}(v_{k})\,.
\end{equation}
Moreover, Lemma~\ref{lem:ambient-conformal-energy}, scaling and translation
invariance, and weak lower semicontinuity on compact subsets,
followed by exhaustion of $\mathbb R^4$, give
$$
\int_{\mathbb R^4}|\nabla v_k|^4\,dx+  \int_{\mathbb R^4}|\nabla^2v_k|^2\,dx\leq 2E_0.
$$
Thus the removable singularity Proposition~\ref{removable-singularity} applies. The map $v^k:=v_k\circ\Pi$, initially defined on
$\mathbb S^4\setminus\{N\}$, extends across the stereographic
pole $N$ to a smooth quasi-biharmonic map on $\mathbb S^4$, satisfying
\begin{equation*}
    \mathcal{E}(v_{k}) = \mathcal{F}(v^k)\,.
\end{equation*}

Now, let $Y_{i,j} \in \mathbb{R}^4,R_{i,j}>0$ denote the centers and scales of the
composed Euclidean rescalings producing $v_i$ in \textbf{Step 2}. As in Definition \ref{def:bubble_convergence}, set
$$
 D_{i,j}
 :=\Pi^{-1}\circ(z\mapsto Y_{i,j}+R_{i,j}z)\circ\Pi
$$
to be the conformal dilation taking the
southern hemisphere to the spherical balls
$$
 B_{r_{i,j}}(y_{i,j})
 :=\Pi^{-1}\bigl(B_{R_{i,j}}(Y_{i,j})\bigr)\,,
$$
where the radii $r_{i,j}>0$ tend to zero, and the centers $y_{i,j} \in \mathbb{S}^4$ converge to the corresponding original concentration points. For each $i\geq1$, set
$$
 U_{i,j}(z):=u_j(Y_{i,j}+R_{i,j}z),
$$
and denote $U_{0,j}:=u_j$ and $D_{0,j}:=\mathrm{Id}$.
Let $\Sigma_i\subset\mathbb R^4$ denote the finite set of energy concentration points obtained for this sequence in the previous steps. Thus
$$
 U_{i,j}\rightharpoonup v_i
 \quad\text{in }W^{2,2}(\mathbb R^4),
 \qquad
 U_{i,j}\longrightarrow v_i
 \quad\text{strongly in }
 W^{2,2}_{\mathrm{loc}}(\mathbb R^4\setminus\Sigma_i).
$$
By construction,
\begin{equation}\label{eqn:equv-conv}
 (\gamma_j\circ D_{i,j})\circ\Pi^{-1}=U_{i,j}.
\end{equation}
Conformal invariance of $\mathcal F$, the uniform energy bound,
and the sphere-valued constraint give uniform
$W^{2,2}(\mathbb S^4)$ bounds for $\gamma_j\circ D_{i,j}$.
After passage to a further subsequence, let their weak limits
be $h^i$. Restricting to compact subsets of
$\mathbb S^4\setminus\{N\}$ and using \eqref{eqn:equv-conv},
we obtain $h^i\circ\Pi^{-1}=v_i$. Hence
$h^i=v^i$ almost everywhere on $\mathbb S^4$, and therefore
$$
 \gamma_j\circ D_{i,j}\rightharpoonup v^i
 \quad\text{in }W^{2,2}(\mathbb S^4).
$$

Set
$$
 \mathcal S_i:=\Pi^{-1}(\Sigma_i)\cup\{N\}.
$$
For every compact $K\subset\mathbb S^4\setminus\mathcal S_i$,
the set $\Pi(K)$ is a compact subset of
$\mathbb R^4\setminus\Sigma_i$. Strong local convergence of
$U_{i,j}$ as in \textbf{Step 2}, together with the smooth change of coordinates (i.e., on compact subsets avoiding $N$, stereographic projection and its inverse are smooth with bounded derivatives),
therefore gives strong $W^{2,2}$ convergence of
$\gamma_j\circ D_{i,j}$ to $v^i$ on $K$.
The north pole $N$ is included in $\mathcal S_i$ only as a possible energy concentration point.

For each $i\geq1$, the Euclidean centers satisfy
$Y_{i,j}\to q_i$ for some original concentration point
$q_i\in\Sigma_0$. The corresponding spherical centers
therefore converge to
$$
 x_0^{l_i}:=\Pi^{-1}(q_i)\in\mathcal S_0.
$$
This proves (B1) and (B2) of
Definition~\ref{def:bubble_convergence}.

Finally, we verify condition (B3) in
Definition~\ref{def:bubble_convergence}, which is standard in bubbling analysis. By the nature of the above iterative blow-up procedure, for two distinct bubbles $i_1\ne i_2$, either one is obtained
by successive normalizations of the sequence defining the
other, or their constructions first choose distinct singular
points in one common rescaled sequence. In the first case,
after interchanging the indices if necessary,
\begin{equation}\label{eqn:scales-ratio}
 \frac{R_{i_2,j}}{R_{i_1,j}}\longrightarrow0.
\end{equation}

In the second case, the two blow-up processes first choose
distinct singular points $a\ne b$ in one common rescaled
sequence. Write this sequence as
$$
 z\longmapsto u_j(C_j+\rho_j z),
$$
where $C_j$ and $\rho_j$ are its composed center and scale
in the original Euclidean coordinates. Thus $\rho_j$ is
the product of the successive normalization scales leading
to this common sequence; if it is the original sequence $u_j$,
we take $C_j=0$ and $\rho_j=1$. The subsequent normalizations producing the two bubbles
then satisfy
\begin{equation}\label{eqn:center-distance-1}
 \frac{Y_{i_1,j}-C_j}{\rho_j}\longrightarrow a,
 \quad
 \frac{Y_{i_2,j}-C_j}{\rho_j}\longrightarrow b,
 \quad
 \frac{R_{i_1,j}}{\rho_j}\longrightarrow0,
 \quad
 \frac{R_{i_2,j}}{\rho_j}\longrightarrow0.
\end{equation}
Consequently,
\begin{equation}\label{eqn:center-distance-2}
 \frac{|Y_{i_1,j}-Y_{i_2,j}|}{\rho_j}
 \longrightarrow |a-b|>0\,,
\end{equation}
and $$
 \frac{|Y_{i_1,j}-Y_{i_2,j}|^2}
      {R_{i_1,j}R_{i_2,j}}
 =
 \frac{\bigl(|Y_{i_1,j}-Y_{i_2,j}|/\rho_j\bigr)^2}
      {(R_{i_1,j}/\rho_j)(R_{i_2,j}/\rho_j)}
 \longrightarrow\infty.
$$

Since the centers $Y_{i,j} \in \mathbb{R}^4$ remain bounded
and $R_{i,j}\to0$, a straightforward calculation shows that the corresponding spherical balls on $\mathbb{S}^4$ satisfy
$$
 cR_{i,j}\leq r_{i,j}\leq CR_{i,j},
$$
$$
 \operatorname{dist}_{g_0}(\Pi^{-1}(Y_{i_1,j}),\Pi^{-1}(Y_{i_2,j}))
 \geq c_0|Y_{i_1,j}-Y_{i_2,j}|\,,
$$ and
\begin{equation}\label{eqn:center-distance-3}
 \operatorname{dist}_{g_0}
    \left(y_{i,j}, \Pi^{-1}(Y_{i,j})\right)
    \leq CR_{i,j}^2\,,
\end{equation}
for some $c, C,c_0>0$  independent of $j$.

In the first case, we have $\frac{r_{i_1,j}}{r_{i_2,j}}
 +\frac{r_{i_2,j}}{r_{i_1,j}} \to \infty$ by \eqref{eqn:scales-ratio}. In the second case, first note that for $k=1,2$, \eqref{eqn:center-distance-1} gives
$$
 \frac{R_{i_k,j}^2}{\rho_j}
 =R_{i_k,j}\frac{R_{i_k,j}}{\rho_j}\longrightarrow0.
$$ Then the triangle inequality and
\eqref{eqn:center-distance-3} imply
$$
 \operatorname{dist}_{g_0}(y_{i_1,j},y_{i_2,j})
 \geq c_0|Y_{i_1,j}-Y_{i_2,j}|
       -C(R_{i_1,j}^2+R_{i_2,j}^2).
$$
Dividing by $\rho_j$ and using
\eqref{eqn:center-distance-2}, we obtain
$$
 \liminf_{j\to\infty}
 \frac{\operatorname{dist}_{g_0}(y_{i_1,j},y_{i_2,j})}
      {\rho_j}
 \geq c_0|a-b|>0.
$$
Hence,
$$
 \operatorname{dist}_{g_0}(y_{i_1,j},y_{i_2,j})
 \geq c_1\rho_j
$$
for some $c_1>0$ independent of $j$ and all sufficiently large $j$. Hence
$$
 \frac{r_{i_1,j}}{r_{i_2,j}}
 +\frac{r_{i_2,j}}{r_{i_1,j}}
 +\frac{\operatorname{dist}_{g_0}
    (y_{i_1,j},y_{i_2,j})^2}
    {r_{i_1,j}r_{i_2,j}}
 \longrightarrow\infty.
$$
This proves (B3). Together with (B1)--(B2) and the energy identity (B4) (i.e., \eqref{eqn:energy-id}), it completes the proof of
Theorem~\ref{compactness_theorem}.

\bibliographystyle{amsplain}
\bibliography{QB}
\end{document}